\documentclass[a4paper,11pt,headings=small]{scrartcl}
\usepackage[utf8]{inputenc}
\usepackage[english]{babel}
\usepackage{microtype}
\usepackage{amsmath, amsthm, amsfonts, amssymb, mathtools, colonequals}
\usepackage{graphicx, xcolor}
\usepackage{accents}  % \underaccent in \lcl
\usepackage{esvect}   % \vv
\usepackage{hatvec}   % \hatvec
\usepackage{array}
\usepackage[authoryear,round]{natbib}
\usepackage{slashbox} % \backslashbox in table headers
\definecolor{linkblue}{RGB}{0, 65, 180}
\definecolor{urlblue}{RGB}{0, 90, 200}
\usepackage[
  bookmarksnumbered,
  colorlinks,
  plainpages,
  linkcolor=linkblue,
  citecolor=linkblue,
  urlcolor=urlblue
]{hyperref}
\usepackage{aliascnt}
\usepackage{placeins}
\usepackage[nameinlink,capitalise,noabbrev]{cleveref}
\usepackage[textwidth=155mm,top=28mm,bottom=32mm]{geometry}

\newcommand{\set}[1]{\left\{ #1 \right\}}
\newcommand{\lrkl}[1]{\left( #1 \right )}

\DeclarePairedDelimiter{\norm}{\lVert}{\rVert}
\DeclarePairedDelimiter{\abs}{\lvert}{\rvert}
\DeclarePairedDelimiterX{\sk}[2]{\langle}{\rangle}{#1 \,,\, #2}

\NewDocumentCommand{\restr}{s m m}{%
  \IfBooleanTF{#1}{\left. #2 \right\rvert_{#3}}{#2 \rvert_{#3}}}

\newcommand{\N}{\mathbb{N}}
\newcommand{\R}{\mathbb{R}}
\newcommand{\Pbb}{\mathbb{P}}

\newcommand{\Ccl}{\mathcal{C}}
\newcommand{\Hcl}{\mathcal{H}}
\newcommand{\Icl}{\mathcal{I}}
\newcommand{\Mcl}{\mathcal{M}}
\newcommand{\Ocl}{\mathcal{O}}
\newcommand{\Scl}{\mathcal{S}}
\newcommand{\Tcl}{\mathcal{T}}

\newcommand{\Lfk}{\mathfrak{L}}
\newcommand{\eps}{\varepsilon}

\newcommand{\hu}{\hat{u}}
\newcommand{\hv}{\hat{v}}
\newcommand{\hF}{\hat{F}}

\newcommand{\aV}{\vec{V}}
\newcommand{\aW}{\vec{W}}
\newcommand{\aF}{\vec{F}}
\newcommand{\aVh}{\vec{V}_h}
\newcommand{\aVI}{\vec{V}_I}

\newcommand{\lcl}[1]{\underaccent{\bar}{#1}}
\newcommand{\TP}{\mathsf{T}}

\newcommand*\diff{\mathop{}\!\mathrm{d}}
\newcommand*\Diff{\mathop{}\!\mathrm{D}}
\newcommand{\nab}{\nabla}
\newcommand{\dt}{\frac{\diff}{\diff t}}
\newcommand{\ddvv}[2]{\frac{\diff^2 }{\diff  #1 \diff #2}}

\newcommand{\intv}[3]{\int_{#1} #2 \,\mathrm{d}#3}
\newcommand{\intvv}[4]{\int_{#1}^{#2} #3 \,\mathrm{d}#4}

\newcommand{\dist}{\operatorname{dist}}
\newcommand{\inj}{\operatorname{inj}}
\newcommand{\Rm}{\operatorname{Rm}}
\newcommand{\Vbb}{\mathbb{V}}
\newcommand{\IVBdd}{V_{h,\kg;0}^{\ku}}
\newcommand{\argmin}[1]{\underset{#1}{\arg\min}\,}

\newcommand{\Find}{\text{Find }}

\newcommand{\descriptorindices}[3]{#1,#2\if\relax\detokenize{#3}\relax\else,#3\fi}

\newcommand{\hsmdisTheta}[4]{\dot\theta_{\descriptorindices{#1}{#2}{#3}}(#4)}
\newcommand{\smdisTheta}[4]{\theta_{\descriptorindices{#1}{#2}{#3}}(#4)}
\newcommand{\HsmdisTheta}[4]{\dot\Theta_{\descriptorindices{#1}{#2}{#3}}(#4)}
\newcommand{\SmdisTheta}[4]{\Theta_{\descriptorindices{#1}{#2}{#3}}(#4)}

\newcommand{\hsmdis}[4]{\hsmdisTheta{#1}{#2}{#3}{#4}}
\newcommand{\smdis}[4]{\smdisTheta{#1}{#2}{#3}{#4}}
\newcommand{\Hsmdis}[4]{\HsmdisTheta{#1}{#2}{#3}{#4}}
\newcommand{\Smdis}[4]{\SmdisTheta{#1}{#2}{#3}{#4}}

\newcommand{\ku}{k_u}
\newcommand{\kg}{k_g}
\newcommand{\lOrder}{{\ku}}
\newcommand{\aOrder}{{\kg}}
\newcommand{\width}{h}

\newcommand{\conDomain}{\Gamma}
\newcommand{\disDomain}{\conDomain_{h,\aOrder}}
\newcommand{\disChart}{\Phi_{h,\aOrder}}
\newcommand{\metricM}{\mathbf h}
\newcommand{\metricDomain}{\mathbf g}
\newcommand{\metricDisDomain}{\metricDomain_{h,\aOrder}}
\newcommand{\conElem}{\sqrt{\det \metricDomain}}
\newcommand{\disElem}{\sqrt{\det \metricDisDomain}}

\newcommand{\conEnergy}{J_{\conDomain}}
\newcommand{\disEnergy}{J_{\disDomain}}

\newcommand{\W}[2]{W^{#1,#2}}
\newcommand{\pw}{\mathrm{pw}}
\newcommand{\conSpace}{{H^1_\phi}}
\newcommand{\disSpace}{S_{h,\aOrder}^{\lOrder}}
\newcommand{\disSpaceBdd}{S_{h,\aOrder;\phi_h}^{\lOrder}}
\newcommand{\conBallSpace}{{H_{K,L;\phi}(u)}}
\newcommand{\disBallSpace}{{H_{h,K,L;\phi_h}(u)}}

\newcommand{\refT}{\hat T}
\newcommand{\refx}{\hat x}
\newcommand{\refInterp}[1]{\hat{\mathcal{I}}^{#1}}
\newcommand{\disInterp}[2]{\mathcal{I}_{#2,\aOrder}^{#1}}
\newcommand{\conInterp}[2]{\mathcal{I}_{#2}^{#1}}

\theoremstyle{plain}
\newtheorem{theorem}{Theorem}[section]
\newaliascnt{lemma}{theorem}
\newtheorem{lemma}[lemma]{Lemma}
\aliascntresetthe{lemma}
\newaliascnt{corollary}{theorem}
\newtheorem{corollary}[corollary]{Corollary}
\aliascntresetthe{corollary}
\newaliascnt{proposition}{theorem}
\newtheorem{proposition}[proposition]{Proposition}
\aliascntresetthe{proposition}
\newaliascnt{condition}{theorem}
\newtheorem{condition}[condition]{Condition}
\aliascntresetthe{condition}

\theoremstyle{definition}
\newaliascnt{definition}{theorem}
\newtheorem{definition}[definition]{Definition}
\aliascntresetthe{definition}
\newaliascnt{example}{theorem}

\aliascntresetthe{example}

\theoremstyle{remark}
\newaliascnt{revision}{theorem}

\aliascntresetthe{revision}
\newtheorem{remark}{Remark}

\crefname{theorem}{Theorem}{Theorems}
\crefname{lemma}{Lemma}{Lemmas}
\crefname{corollary}{Corollary}{Corollaries}
\crefname{proposition}{Proposition}{Propositions}
\crefname{condition}{Condition}{Conditions}
\crefname{definition}{Definition}{Definitions}
\crefname{example}{Example}{Examples}
\crefname{revision}{Revision}{Revisions}
\crefname{remark}{Remark}{Remarks}

\newcommand{\crefdefpart}[2]{%
    \hyperref[#2]{\namecref{#1}~\labelcref*{#1}~(\ref*{#2})}%
}

\numberwithin{equation}{section}
\setkomafont{author}{\large}

\setcitestyle{aysep={,},citesep={;}}
\AtBeginDocument{}
\renewcommand{\harvardurl}[1]{\url{#1}}
\AddToHook{env/thebibliography/begin}{}

\newcommand{\backmattersection}[1]{\section*{#1}}

\begin{document}

\title{Geometric Surface Finite Elements}
\date{}

\author{%
Valentin Vincent Neumann%
  \thanks{TUD Dresden University of Technology, %
  Institute of Scientific Computing and Institute of Numerical Mathematics, %
  01062 Dresden, Germany %
  (\url{valentin_vincent.neumann@tu-dresden.de}).}
\and
Hanne Hardering%
  \thanks{TUD Dresden University of Technology, %
  Institute of Numerical Mathematics, %
  01062 Dresden, Germany %
  (\url{hanne.hardering@tu-dresden.de}).}%
\and
Simon Praetorius%
  \thanks{TUD Dresden University of Technology, %
  Institute of Scientific Computing, %
  01062 Dresden, Germany %
  (\url{simon.praetorius@tu-dresden.de}). Corresponding author.}
}

\maketitle

\noindent\textbf{Abstract.}
We study finite element approximations of energy minimization problems for maps from a curved hypersurface with boundary into a Riemannian manifold, with harmonic maps and orientation fields on surfaces as typical examples.
Such problems involve two geometries: that of the curved domain and that of the target.
Surface finite elements account for the former, but they approximate functions with values in linear spaces. On surfaces, the manifold constraint is therefore usually enforced only at the Lagrange nodes or relaxed by penalization.
Geometric finite elements satisfy the constraint exactly, but their error analysis has so far been restricted to flat domains.
We combine the two, approximating the domain by a piecewise polynomial surface and the map values by geometric finite elements. The discrete maps thus take values in the target manifold at every point, while the energy is evaluated on the approximate surface.
A nonlinear Strang lemma separates the geometric consistency error caused by the surface approximation from the error of approximating manifold-valued maps.
For local minimizers of energies that are elliptic along geodesic homotopies, we prove a priori error estimates of order $\min\{k_u,k_g\}$ in $H^1$ and, given adjoint regularity, $\min\{k_u+1,k_g+1\}$ in $L^2$, where $k_u$ and $k_g$ denote the polynomial degrees of the geometric finite elements and of the surface approximation, respectively.
We verify these assumptions for the harmonic energy under a curvature condition on the target.
Numerical experiments for harmonic maps from graph surfaces into the sphere confirm these rates and show that a surface approximation of lower degree than the geometric finite elements limits the convergence.



\section{Introduction}
This paper is concerned with the numerical approximation of energy minimization problems for maps
\begin{equation*}
    u\colon \conDomain \to \Mcl
\end{equation*}
whose domain $\conDomain$ is a smooth hypersurface and whose values are constrained to lie in a Riemannian manifold $\Mcl$.
Examples are energy-minimizing orientation fields, order parameters, or harmonic maps on curved surfaces.
In such problems two geometries enter at once. The differential operators and measures are determined by the geometry of the surface $\conDomain$, while admissible values, variations, and interpolation have to respect the nonlinear geometry of the target manifold $\Mcl$.
We seek a discretization whose discrete maps remain manifold-valued pointwise and still have the approximation properties expected from finite element methods.

Problems of this type occur in models for liquid crystals \citep[e.g.,][]{Alouges1997StableConfiguration,BallZarnescu2011Orientability} and micromagnetics \citep[e.g.,][]{Melcher2014Chiral}, where the unknown may be constrained to a sphere or another configuration manifold. Related surface models describe director fields, orientational order and nematic films \citep{BartelsDolzmannNochettoRaisch2012DirectorFields,NestlerEtAl2018Orientational,NitschkeEtAl2018Nematic}.
Harmonic map energies between Riemannian manifolds also form a central model problem in geometric analysis and appear in the nonlinear $\sigma$-model of field theory \citep{JostEtAl2018Harmonic}.
Such applications motivate finite element spaces whose functions take values in the target manifold.
In this paper the harmonic energy serves mainly as the model energy and as the test case for the analysis and the experiments.

Curved domains are commonly discretized by surface finite element methods.
Curved finite elements go back to \citet{Nedelec1976Curved}. Surface finite element analysis includes geometric error estimates for polyhedral and higher-order approximations of smooth surfaces \citep{Demlow2009HigherOrder,DziukElliott2013FiniteElement}.
These methods describe how to approximate the domain geometry, define finite element spaces on discrete surfaces, and compare discrete and continuous quantities by suitable lifts.
In their classical form, however, they are designed for scalar- or vector-valued functions in linear spaces.
If the range is a nonlinear manifold, standard nodal interpolation by linear combinations is no longer compatible with the pointwise constraint $u(x)\in\Mcl$.

Many finite element methods have been proposed for geometrically constrained maps. For harmonic maps into spheres or surfaces, several schemes enforce the constraint only at Lagrange nodes, use projections during the iteration, introduce discrete Lagrange multipliers, or work with projection-free linearized constraints \citep[e.g.,][]{Bartels2005Stability,BartelsProhl2007Constraint,BartelsLubichProhl2009Convergent,Bartels2010HarmonicMaps,Bartels2015ProjectionFree,BartelsPalusWang2023QuasiOptimal,BartelsEtAl2024Benchmarking}.
On curved domains, \citet{Steinhilber2014NumericalAnalysis} proved first-order $H^1$ estimates for piecewise linear surface finite elements with nodal constraints, for maps into closed curves and into $\Scl^2$, and observed $L^2$ convergence numerically.
Another approach relaxes the unit-length constraint by adding a Ginzburg--Landau potential proportional to $(\abs{u}^2-1)^2$ to the energy and uses finite element functions with values in a linear space \citep{ChenStruwe1989Existence,Prohl2001Computational}. \citet{NestlerEtAl2018Orientational} combine such a normalization penalty with surface finite elements in a numerical study of orientational order on curved surfaces.

Geometric finite elements incorporate the nonlinear range into the approximation space, so their functions take values in $\Mcl$ at every point. Examples include geodesic finite elements, based on weighted Riemannian centers of mass \citep{Sander2012Geodesic,Sander2015GeodesicHigherOrder}, and projection-based finite elements, which project a Euclidean interpolant onto the manifold \citep{GrohsEtAl2019ProjectionBased}. Approximation and discretization error estimates for such spaces on flat domains are available \citep{GrohsHarderingSander2015Optimal,Hardering2015Thesis,Hardering2018L2DiscretizationExtended,GrohsEtAl2019ProjectionBased}.

We combine surface finite elements for $\conDomain$ with geometric finite elements for the values in $\Mcl$. The construction and its approximation estimates are carried out for geodesic interpolation, but the same surface construction also works with projection- or retraction-based interpolants, provided they satisfy the required interpolation and inverse estimates.
The surface is approximated by piecewise polynomial geometry, whereas the range remains the exact manifold.
Consequently, the discrete spaces are conforming with respect to the nonlinear pointwise constraint, but the energies are nonconforming because they are evaluated on an approximating surface.
We formulate the continuous problem as local minimization of an energy $\conEnergy\colon\conSpace(\conDomain;\Mcl)\to\R$ over the admissible maps,
\begin{equation}
    \label{eq:continuousMinimizationProblem}
    \Find u\in\conSpace:\quad \conEnergy(u)\leq\conEnergy(v)
    \quad\text{for all admissible }v\text{ sufficiently close to }u.
\end{equation}
Here $\conDomain$ is a curved domain with boundary and $\Mcl$ is a smooth, connected, complete Riemannian manifold without boundary and of bounded geometry. The admissible space $\conSpace$ imposes prescribed Dirichlet data, and a relative homotopy class may be specified for continuous maps. We assume that the selected solution exists and has the regularity and local stability required by the error estimates.

To approximate this solution, we replace $\conDomain$ by a piecewise polynomial surface $\disDomain$ and construct geometric surface finite element maps on it. Let $h$ denote the mesh size, $\aOrder$ the degree of the surface approximation and $\lOrder$ the degree of the geodesic interpolation. In this introduction, $S_h$ denotes the full discrete admissible space of these maps with interpolated Dirichlet data. The discrete energy $\disEnergy$ is evaluated on $\disDomain$. A lift from $\disDomain$ to $\conDomain$ associates each discrete map $v_h$ with a map $v_h^\Lfk$ on the original surface. We seek a local discrete minimizer,
\begin{equation}
   \label{eq:discreteMinimizationProblem}
   \Find u_h\in S_h:\quad \disEnergy(u_h)\leq\disEnergy(v_h)
   \quad\text{for all }v_h\in S_h\text{ sufficiently close to }u_h.
\end{equation}
For the error analysis, we minimize the discrete energy over maps whose lifts lie in a neighborhood of the selected continuous solution $u$. Assuming these restricted minima are attained, we show that their minimizers converge to $u$. For sufficiently fine meshes, the neighborhood constraints are inactive and the minimizers solve the local discrete problem above.

Our main result shows that the convergence rate depends on both the solution degree and the geometry degree. Under the regularity, ellipticity and consistency assumptions stated below, the $H^1$ error has order $\min\{\lOrder,\aOrder\}$. With the additional energy structure and adjoint regularity needed for a duality argument, the $L^2$ error gains one order. \cref{thm:errorEstimateH1,thm:errorEstimateL2} give these rates in the intrinsic error measures $D_{1,2}$ and $d_{L^2}$. They also yield the following estimates for every sufficiently regular isometric embedding $\jmath\colon\Mcl\hookrightarrow\R^Q$,
\begin{align*}
    \norm{\jmath\circ u-\jmath\circ u_h^\Lfk}_{H^1(\conDomain,\R^Q)}
    &\leq C(u,\jmath)h^{\min\{\lOrder,\aOrder\}}
    && \text{for } \jmath\in C^2,\\
    \norm{\jmath\circ u-\jmath\circ u_h^\Lfk}_{L^2(\conDomain,\R^Q)}
    &\leq C(u)h^{\min\{\lOrder+1,\aOrder+1\}}
    && \text{for } \jmath\in C^1,
\end{align*}
with constants independent of $h$. The $H^1$ bound may depend on the embedding through its second fundamental form near the image of $u$. To achieve the full approximation order, the surface approximation must have at least the solution degree. For scalar surface finite elements with a closest-point parametrization, \citet{Demlow2009HigherOrder} obtains the slightly better $H^1$ rate $\min\{\lOrder,\aOrder+1\}$. We do not obtain this improvement, but our rates are similar to those for tangential vector and tensor surface finite elements \citep{HansboLarsonLarsson2020Analysis,HarderingPraetorius2023Tangential}.

The proof first transfers interpolation and inverse estimates for geometric finite elements from flat reference and parameter domains to the curved mesh, using the surface parametrizations. Replacing the surface by its approximation changes the energy, which introduces a geometric consistency error. A nonlinear Strang lemma separates this consistency error from the error of approximating manifold-valued maps. Surface metric estimates control the former and geometric finite element interpolation controls the latter. This is why the geometry degree and the solution degree enter the convergence rates separately. For the $L^2$ estimate, a duality argument combines the flat-domain analysis with geometric consistency estimates for smoother test functions, using a technique from surface finite element analysis \citep{HansboLarsonLarsson2020Analysis}.

For the harmonic energy, curvature bounds give sufficient conditions for ellipticity, and estimates for the discrete surface metric control the geometric consistency terms. Numerical experiments for harmonic maps from graph surfaces into the unit sphere then examine the predicted rates by varying the solution degree and geometry degree independently.

\section{Mathematical Background}\label{sec:mathematicalBackground}
We consider a compact, connected, oriented hypersurface $\conDomain \subset \R^{d+1}$ of dimension $d \in \set{1,2,3}$ with nonempty Lipschitz boundary. We assume that the surface and its induced metric are smooth across patch interfaces. Polygonal corners are allowed in the boundary.
We assume that $\conDomain$ is partitioned into $I$ closed patches $\set{\conDomain_i}_{i=1}^I$ such that
\begin{equation*}
    \conDomain = \bigcup_{i=1}^I \conDomain_i, \qquad (\text{and }\conDomain_i \cap \conDomain_j,i \neq j,\text{ has zero }d\text{-dimensional measure}).
\end{equation*}
Let $\set{\Omega_i}_{i=1}^I$ be a set of flat, polygonal, compact, $d$-dimensional parameter domains. Each patch is parameterized by a map $\Phi_i\colon \Omega_i \to U_\delta(\conDomain)$ with $\Phi_i(\Omega_i)=\conDomain_i$, where $U_\delta(\conDomain)$ is a $\delta$-neighborhood of $\conDomain$. We assume that each $\Phi_i$ is sufficiently differentiable up to the patch boundary for the approximation orders used below, in particular $\Phi_i\in C^{\max\{\aOrder,\lOrder\}+1}(\Omega_i)$ for geometry degree $\aOrder$ and solution degree $\lOrder$.
Its Jacobian $\Diff\Phi_i$ has rank $d$ and a bounded inverse onto the tangent space of the patch. These assumptions allow smooth graph surfaces cut out by polygons, with corners in $\partial\conDomain$.
Further we assume that for $i \neq j$ the set $\Phi_i^{-1}(\conDomain_i \cap \conDomain_j)$ is empty or a union of faces of $\Omega_i$, and on each such face we have $\Phi_i = \Phi_j \circ \tau_{ij}$ for an affine bijection $\tau_{ij}$ onto a face of $\Omega_j$.
Gluing the $\Omega_i$ along these yields a polyhedral set with intrinsic distance $d_\Omega$. We assume that there is $c_\Phi > 0$ such that $c_\Phi\, d_\Omega(a,b) \leq \abs{\Phi_i(a) - \Phi_j(b)}$ for all $a \in \Omega_i$ and $b \in \Omega_j$, $i,j = 1, \ldots, I$, that lie in the same connected component of the polyhedral set.

In the coordinates of $\Phi_i$, the induced metric $\metricDomain$ has matrix $\metricDomain_i\colonequals\Diff\Phi_i^\TP\Diff\Phi_i$. Compactness of the finitely many patches and full rank of the chart Jacobians imply that the eigenvalues of the metric matrices and their inverses, as well as the area densities $\sqrt{\det\metricDomain_i}$, are bounded above and away from zero uniformly in $i$.

Since all computations in local coordinates below take place in one patch at a time, we suppress the patch index to increase readability: whenever a local-coordinate expression appears, some $i \in \set{1, \ldots, I}$ is fixed, and we write
\begin{equation*}
    \Omega \colonequals \Omega_i, \qquad \Phi \colonequals \Phi_i, \qquad \metricDomain \colonequals \metricDomain_i, \qquad \lcl v \colonequals v \circ \Phi_i
\end{equation*}
for a function $v$ on $\conDomain$. Quantities on all of $\conDomain$ are assembled patchwise. Since the parts $\conDomain_i$ overlap at most in sets of measure zero, integrals are understood as
\begin{equation*}
    \intv \conDomain {f} {x} = \sum_{i=1}^I \intv {\Omega_i} {(f \circ \Phi_i) \sqrt{\det \metricDomain_i}} {\lcl x}.
\end{equation*}
The uniform metric bounds allow a common choice of constants in the patchwise estimates.

\subsection{Manifold-valued Sobolev spaces and distances}
% -------------------------------------------------------

Let $(\Mcl,\metricM)$ be a smooth, connected, complete Riemannian manifold without boundary and of bounded geometry. Thus
\begin{equation*}
    \inj(\Mcl)\colonequals\inf_{q\in\Mcl}\inj_\Mcl(q)>0,
    \qquad
    \sup_{q\in\Mcl}\abs{\nab^j\Rm(q)}<\infty\quad\text{for every }j\geq0,
\end{equation*}
where $\inj_\Mcl(q)$ is the injectivity radius at $q$. We denote the curvature bound for $j=0$ by $\abs{\Rm}_\infty$.

We fix a smooth proper isometric embedding $\iota:\Mcl\hookrightarrow\R^N$ for the definitions of weak derivatives and traces. \citet{Mueller2009ClosedIsometric} prove that such an embedding exists.

We denote the intrinsic geodesic distance induced by $\metricM$ on $\Mcl$
by $d_\Mcl$. For $q\in\Mcl$ and $\rho>0$, let
$B_\rho(q)=\set{y\in\Mcl\mid d_\Mcl(q,y)<\rho}$ be the open geodesic ball.
The Riemannian logarithm
$\log_q\colon B_{\inj_\Mcl(q)}(q)\to T_q\Mcl$ is the inverse of the
exponential map $\exp_q\colon T_q\Mcl\to\Mcl$ restricted to the tangent ball
of radius $\inj_\Mcl(q)$ centered at the origin.

For measurable maps $u,v\colon \conDomain\to\Mcl$ and $1\leq p<\infty$, we set
\begin{align*}
    d_{L^p}(u,v)
        &\colonequals \left(\int_\conDomain d_\Mcl(u(x),v(x))^p\,\mathrm{d}x\right)^{1/p} && \text{and} &
    d_{L^\infty}(u,v)
        &\colonequals \operatorname*{ess\,sup}_{x\in\conDomain}d_\Mcl(u(x),v(x)).
\end{align*}
These quantities may be infinite. For continuous maps on
$\conDomain$, the essential supremum equals the maximum.

\begin{definition}[Embedded Sobolev spaces]
    For $k\geq1$ and $1\leq p\leq\infty$, define
    \begin{equation*}
        \W{k}{p}(\conDomain,\Mcl)
        \colonequals
        \set{u\colon\conDomain\to\Mcl\text{ measurable}
        \mid \iota\circ u\in\W{k}{p}(\conDomain,\R^N)}.
    \end{equation*}
\end{definition}
Maps are identified up to equality almost everywhere. If $kp>d$,
the Sobolev embedding theorem \citep{Adams2003Sobolev} gives a continuous representative.
Since $\iota(\Mcl)$ is closed, this representative takes values in
$\iota(\Mcl)$ everywhere, and we identify $u$ with the corresponding
continuous map into $\Mcl$.

For the first-order energy space, fix $q_0\in\Mcl$ and set
\begin{equation*}
    H^1(\conDomain,\Mcl)
    \colonequals
    \set{u\in\W{1}{2}(\conDomain,\Mcl)
    \mid d_\Mcl(u,q_0)\in L^2(\conDomain)}.
\end{equation*}
By the triangle inequality and the finite volume of $\conDomain$ the space is independent of choice of $q_0$ .
For $k\geq2$ we write $H^k\colonequals\W{k}{2}$.
For $k=0$ we write
\begin{equation*}
    \W{0}{p}(\conDomain,\Mcl)\colonequals L^p(\conDomain,\Mcl)\colonequals\set{u\colon\conDomain\to\Mcl\text{ measurable}\mid d_{L^p}(u,q_0)<\infty}.
\end{equation*}
\begin{definition}[Dirichlet data]
    Given $\phi\in H^1(\conDomain,\Mcl)\cap C(\conDomain,\Mcl)$, define
    \begin{equation*}
        \conSpace(\conDomain,\Mcl)
        \colonequals
        \set{v\in H^1(\conDomain,\Mcl)
        \mid \operatorname{Tr}(\iota\circ v)
        =\operatorname{Tr}(\iota\circ\phi)}.
    \end{equation*}
\end{definition}

Here $\operatorname{Tr}$ is the Euclidean Sobolev trace on the Lipschitz
boundary. For $kp>d$, define $\W{k}{p}_\phi$ by the same trace equality
in $\W{k}{p}$, and write $H^k_\phi=\W{k}{2}_\phi$ for $k\geq2$.
For continuous maps these conditions give pointwise equality with
$\phi$ on $\partial\conDomain$.

Classical relative homotopy will only be used for continuous maps.
If a relative homotopy class is prescribed, we additionally consider
\begin{equation*}
    \mathcal A_{[\phi]}
    \colonequals
    \set{v\in\conSpace\cap C(\conDomain,\Mcl)
    \mid v\simeq\phi\ \mathrm{rel}\,\partial\conDomain}.
\end{equation*}
Here the homotopy fixes the boundary values pointwise. The error analysis
selects a regular stationary solution. Its membership in
$\mathcal A_{[\phi]}$ may be imposed separately. We neither extend the
homotopy constraint to discontinuous $H^1$ maps nor assume existence in
every relative homotopy class. For continuous maps with equal boundary
values, the pointwise shortest geodesics give a relative homotopy if the
pointwise distance is below the injectivity radius at each initial point.

The spaces above describe manifold-valued maps. Energy variations and
test functions are instead tangent vector fields along such a map $u$.
We therefore introduce Sobolev spaces of sections of the pullback bundle
$u^{-1}T\Mcl$, using the same fixed embedding for weak regularity and the
induced connection for their norms. We omit the domain and codomain of
a function space whenever they are clear from context.

\begin{definition}[Sobolev sections]
    Let $u\in\W{k}{p}\cap C(\conDomain,\Mcl)$. A measurable tangent field
    $\aV(x)\in T_{u(x)}\Mcl$ belongs to
    $\W{k}{p}(\conDomain,u^{-1}T\Mcl)$ if
    $\diff\iota(u)\aV\in\W{k}{p}(\conDomain,\R^N)$ and its weak
    covariant derivatives through order $k$, defined in local coordinates
    below, are in $L^p$. Thus the fixed embedding also specifies weak
    regularity and traces of sections, without choosing an embedding of
    $T\Mcl$. We use the covariant norm
    \begin{equation*}
        \norm{\aV}_{\W{k}{p}}^p
        =\sum_{j=0}^k\norm{\nab^j\aV}_{L^p}^p,
        \qquad \nab^0\aV=\aV,
    \end{equation*}
    with the usual modification for $p=\infty$. Tensor-valued sections
    are defined analogously using the induced connections.
\end{definition}

For tangent fields the scalar product is $\sk{\aV}{\aW}_{\metricM(u)}$.
For sections of $T^*\conDomain\otimes u^{-1}T\Mcl$, such as $\diff u$,
we also contract the domain index with $\metricDomain^{-1}$:
\begin{equation*}
    \sk{\aV}{\aW}_{\metricDomain,\metricM(u)}
    =\metricDomain^{\alpha\beta}\metricM_{ij}(u)
      \aV_\alpha^i\aW_\beta^j.
\end{equation*}
Higher tensor orders use one inverse metric for each domain index.

For a map $u\in \W{1}{p} \cap C(\conDomain, \Mcl)$ we define its differential $\diff u\colon T \conDomain \to T \Mcl$ in local coordinates almost everywhere. Given a local frame $\set{\partial_\alpha}_{\alpha}$, we set $\diff u_\alpha(x)\colonequals \diff u(x,\partial_\alpha|_x) \in T_{u(x)}\Mcl$ for a.e. $x\in \conDomain$. Note that $\diff u_\alpha\in L^{p}(\conDomain, u^{-1}T\Mcl)$.
For a section $\aV \in \W{1}{p}(\conDomain, (T^*\conDomain)^{\otimes m} \otimes u^{-1}T\Mcl)$, $m \in \N_0$, we define for a.e. $x\in \conDomain$ its gradient by
\begin{align*}
    (\nab \aV)^k_{\alpha_1 \ldots \alpha_m \alpha}(x) &\colonequals \partial_\alpha \aV^k_{\alpha_1 \ldots \alpha_m}(x) + \eps_{\Mcl;ij}^{k}(u(x)) \aV^i_{\alpha_1 \ldots \alpha_m}(x)\diff u_{\alpha}^j(x) \\
    &\phantom{\colonequals}- \sum_{r=1}^{m} \eps_{\conDomain;\alpha\alpha_r}^{\gamma}(x) \aV^k_{\alpha_1 \ldots \alpha_{r-1} \gamma \alpha_{r+1} \ldots \alpha_m}(x),
\end{align*}
where $\eps_{\Mcl;ij}^k$ and $\eps_{\conDomain;\alpha\beta}^{\gamma}$ denote the Christoffel symbols of $\Mcl$ and $\conDomain$ in the local coordinates.
We denote by $\abs{\nab \aV}_{\metricDomain, \metricM(u)}$ the Hilbert--Schmidt norm.
We define the higher order derivatives of $u\in C^k(\conDomain,\Mcl)$ by
\begin{equation*}
    \nab^{\vec \beta} u \colonequals \big(\underbrace{\nab \cdots \nab}_{k-1} \diff u\big)_{\beta_1 \ldots \beta_k},
\end{equation*}
where $k\in\N$ and $\vec\beta\in\set{1,\ldots,d}^k$ is a multi-index. For $u\in\W{k}{p}\cap C(\conDomain,\Mcl)$ we use the same formula with weak derivatives in local coordinates. For shorter notation we set $[d] \colonequals \set{1,\ldots,d}$. For $m \geq 1$ we collect all derivatives of order $m$ in the array $\nab^m u \colonequals (\nab^{\vec \beta} u)_{\vec \beta \in [d]^m}$ and define its Hilbert--Schmidt norm by
\begin{equation*}
    \abs{\nab^m u}_{\metricDomain, \metricM(u)}^2 (x)\colonequals \metricDomain^{\alpha_1\gamma_1}(x)\cdots\metricDomain^{\alpha_m\gamma_m}(x)\, \metricM_{ij}(u(x))\, (\nab^{\vec \alpha} u)^i(x)\, (\nab^{\vec \gamma} u)^j(x),
\end{equation*}
where we sum over repeated indices.
The intrinsic quantity
\begin{equation*}
    \norm{\nab^k u}_{L^p(\conDomain)} \colonequals \lrkl{\sum_{\abs{\vec \beta} = k} \intv \conDomain {\abs{\nab^{\vec \beta}u}^p} x}^{\tfrac 1 p}, \qquad k \geq 1,
\end{equation*}
alone is not a suitable Sobolev seminorm, since by the chain rule the $k$-th derivative of the embedded map $\iota \circ u$ also contains products of lower-order derivatives of $u$.
Hence, we replace the Sobolev seminorm for maps in $\W{k}{p} \cap C(\conDomain, \Mcl)$ by a smoothness descriptor that accounts for all lower order terms. The resulting object should be intrinsic, equivalent to seminorms in embeddings under suitable conditions, and subhomogeneous under scaling of $\conDomain$.

\begin{definition}[Smoothness descriptor]
    \label{def:smoothnessDescriptor}
    Let $k \geq 1$, $p \in [1, \infty]$ and $u \in \W kp \cap C(\conDomain, \Mcl)$. Set
    \begin{equation*}
        A_0^{(p)}(u)\colonequals 1, \qquad A_k^{(p)}(u) \colonequals \sum_{m=1}^{k}\abs{\nab^m u}_{\metricDomain,\metricM(u)}^p A_{k-m}^{(p)}(u).
    \end{equation*}
    The homogeneous $k$-th order smoothness descriptor of a map $u$ is defined by
    \begin{equation*}
        \hsmdis{k}{p}{\conDomain}{u} \colonequals \lrkl{\intv{\conDomain}{A_k^{(p)}(u)}{x}}^{\frac 1 p},
    \end{equation*}
    with the usual modifications for $p = \infty$, using an essential supremum in place of the integral.

    For $k=0$ we set
    \begin{equation*}
    % \intertext{where on the right $v$ denotes the constant map, and moreover}
        \hsmdis{0}{p}{\conDomain}{u} \colonequals \min_{v\in \Mcl} \hsmdis{0}{p}{\conDomain;v}{u},\quad\text{with}\quad
        \hsmdis{0}{p}{\conDomain;v}{u} \colonequals d_{L^p}(u,x\mapsto v)\text{ for a fixed }v\in\Mcl.
    \end{equation*}
    The inhomogeneous smoothness descriptor is defined by
    \begin{equation*}
        \smdis{k}{p}{\conDomain}{u} \colonequals \lrkl{\sum_{i = 0}^k \hsmdis{i}{p}{\conDomain}{u}^{p}}^{\frac 1 p}.
    \end{equation*}
\end{definition}

The descriptors are finite on $\W{k}{p}\cap C(\conDomain,\Mcl)$. For $v=\iota\circ u$, composing $\iota^{-1}$ with a smooth tubular projection gives an extension with bounded derivatives through order $k$ near the compact image $v(\conDomain)$. The chain rule reduces the positive-order estimates to products of derivatives of $v$ of total order at most $k$. For $p<\infty$, Gagliardo--Nirenberg interpolation for the bounded map $v$ \citep[Theorem 1]{BrezisMironescu2018Gagliardo} and H\"older's inequality show that these products lie in $L^p$. For $p=\infty$ the products are bounded directly. The zeroth-order minimum is attained because $y\mapsto d_{L^p}(u,y)$ is continuous and coercive and closed balls in $\Mcl$ are compact.

For flat domains, this is a recursive formulation of \citet[Definition 1.9]{Hardering2018L2Discretization}. Since $\hsmdis{k}{p}{\conDomain}{u}$ depends neither on the partition $\set{\conDomain_i}$ nor on the charts $\Phi_i$, the definition is intrinsic.

Several later proofs use the following extension of the Poincar\'e inequality to vector fields along maps. We write $\W k p _0(\conDomain, u^{-1}T\Mcl)$ for the vector fields along $u\in \W{1}{p} \cap C(\conDomain, \Mcl)$ in $\W k p(\conDomain, u^{-1}T\Mcl)$ with $\restr{\aV}{\partial \conDomain} = 0$, where $\partial\conDomain$ denotes the boundary of the hypersurface.

\begin{lemma}[Poincar\'e inequality]
    \label{lem:poincareInequality}
    Let $1 \leq p < \infty$, $u \in \W{1}{p} \cap C(\conDomain, \Mcl)$ and $\aV \in \W{1}{p}_0(\conDomain, u^{-1}T\Mcl)$. Then we have
    \begin{equation*}
        \norm{\aV}_{L^p(\conDomain, u^{-1}T\Mcl)} \leq C_{\mathrm{P}} \norm{\nab \aV}_{L^p(\conDomain, u^{-1}T\Mcl)},
    \end{equation*}
    %
    % where the Poincar\'e constant $C_{\mathrm{P}}$ depends only on $\conDomain$ and $p$.
    where the Poincar\'e constant $C_{\mathrm{P}}$ is independent of $u$ and $\aV$.
\end{lemma}
\begin{proof}
    As in \citet[Lemma 1.20]{Hardering2015Thesis}, we reduce the statement to the scalar case by setting $f \colonequals \abs{\aV}_{\metricM(u)}$. The claim follows from the scalar Poincar\'e inequality for $f\in W^{1,p}_0(\conDomain,\R)$, using standard extension and compactness results, including the Kondrakov theorem \citep[Theorem 2.34]{Aubin1998Nonlinear}.
\end{proof}

Many of our proofs transfer statements to a flat parameter domain and apply existing flat-domain estimates there \citep{GrohsHarderingSander2015Optimal,Hardering2015Thesis,Hardering2018L2Discretization,Hardering2018L2DiscretizationExtended}. In this transfer, the construction of the smoothness descriptors and the Levi--Civita connection of $\conDomain$ produce additional lower-order terms. The next lemma controls them.

\begin{lemma}[Smoothness descriptors in charts]
    \label{lem:flatCurvedEquivalence}
    % Let $1 \leq p < \infty$. The following estimates hold with a constant $C > 0$ depending only on
    % $k$, $p$, $d$, $\metricDomain$ and $\max_i \norm{\Phi_i}_{C^{k}(\Omega_i)}$.
    Let $1 \leq p < \infty$. The following estimates hold with a constant $C > 0$ independent of $u$.
    \noindent For $k \geq 1$ and $u \in \W{k}{p} \cap C(\conDomain, \Mcl)$ one has
    \begin{equation}
        \label{eq:highOrderEquivalence}
        \hsmdis{k}{p}{\conDomain}{u}^{p} \leq C \sum_{\ell=1}^{k} \hsmdis{\ell}{p}{\Omega}{\lcl u}^{p}, \qquad
        \hsmdis{k}{p}{\Omega}{\lcl u}^{p} \leq C \sum_{\ell=1}^{k} \hsmdis{\ell}{p}{\conDomain}{u}^{p}.
    \end{equation}
    In particular, for any $k \in \N_0$ we have
    \begin{equation*}
        C^{-1} \smdis{k}{p}{\conDomain}{u} \leq \smdis{k}{p}{\Omega}{\lcl u} \leq C \smdis{k}{p}{\conDomain}{u}.
    \end{equation*}
\end{lemma}
\begin{proof}
    Under the change of coordinates $\lcl u = u \circ \Phi_i$, the covariant derivatives satisfy
    \begin{equation*}
        (\nab^m u) \circ \Phi_i = \nab^m \lcl u + \sum_{j=1}^{m-1} \Ccl_{m,j}\, \nab^j \lcl u, \qquad m \geq 1.
    \end{equation*}
    Here $\Ccl_{m,j}$ acts only on the domain indices and has coefficients polynomial in the domain Christoffel symbols and their derivatives up to order $m-j-1$. These coefficients are bounded by the chart and metric bounds. Thus uniform bounds on $\metricDomain^{-1}$ give
    \begin{align}
        \label{eq:derivativeBoundCurvedByFlat}
        \abs{\nab^m u}_{\metricDomain, \metricM} \circ \Phi_i &\leq C \sum_{j=1}^{m} \abs{\nab^j \lcl u}_{\metricM}, &
        %\label{eq:derivativeBoundFlatByCurved}
        \abs{\nab^m \lcl u}_{\metricM} &\leq C \sum_{j=1}^{m} \abs{\nab^j u}_{\metricDomain, \metricM} \circ \Phi_i.
    \end{align}
    \cref{def:smoothnessDescriptor} gives
    \begin{equation*}
        \abs{\nab^j u}^p_{\metricDomain, \metricM} A_n^{(p)}(u) \leq A_{j+n}^{(p)}(u), \qquad j \geq 1,\ n \geq 0,
    \end{equation*}
    and likewise for $\lcl u$. With~\eqref{eq:derivativeBoundCurvedByFlat} this implies
    \begin{equation}
        \label{eq:integrandEquivalence}
        A_k^{(p)}(u) \circ \Phi_i \leq C \sum_{n=1}^{k} A_n^{(p)}(\lcl u), \qquad A_k^{(p)}(\lcl u) \leq C \sum_{n=1}^{k} A_n^{(p)}(u) \circ \Phi_i
    \end{equation}
    by recursion, and hence \eqref{eq:highOrderEquivalence}.

    Lastly, the uniform bounds on the area densities and a change of variables give, for every measurable $f\geq0$ on $\conDomain_i$,
    \begin{equation}
        \label{eq:areaElementBound}
        C^{-1} \intv{\Omega_i}{f \circ \Phi_i}{\lcl x} \leq \intv{\conDomain_i}{f}{x} \leq C \intv{\Omega_i}{f \circ \Phi_i}{\lcl x},
    \end{equation}
    %
    % where $C$ depends on $\metricDomain$.
    where $C$ is independent of the patch and of $f$.
    Hence, integrating both terms from~\eqref{eq:integrandEquivalence} and summing over $i = 1, \ldots, I$ proves the claim.

    For $k = 0$ we apply~\eqref{eq:areaElementBound} to $f = d^p(u(\cdot), y)$, sum over $i$ and minimize over $y \in \Mcl$. Summing the estimates over all orders up to $k$ yields the equivalence of the inhomogeneous descriptors.
\end{proof}

To estimate test functions in the variations of the energies $\conEnergy$ and $\disEnergy$, we also need smoothness descriptors for vector fields. The following definition is a special case of the $k$-th order smoothness descriptor of \citet[Definition 1.16]{Hardering2018L2Discretization}.

\begin{definition}[Smoothness descriptors for vector fields up to $2$nd order]
    \label{def:smoothnessDescriptorVectorFields}
    Let $k \in \set{1,2}$, $1 \leq p < \infty$, $u \in \W{k}{p} \cap C(\conDomain, \Mcl)$ and $\aV \in \W{k}{p} \cap L^\infty(\conDomain, u^{-1}T\Mcl)$, where
    \begin{equation*}
        \norm{\aV}^p_{\W{k}{p}(\conDomain, u^{-1}T\Mcl)} \colonequals \sum_{m=0}^k \norm{\nab^m \aV}^p_{L^p(\conDomain)}, \qquad \nab^0 \aV \colonequals \aV.
    \end{equation*}
    With $A_k^{(p)}(u)$ from~\cref{def:smoothnessDescriptor} we define the homogeneous and the inhomogeneous smoothness descriptor of $\aV$ by
    \begin{align*}
        \Hsmdis{k}{p}{\conDomain}{\aV} &\colonequals \lrkl{\norm{\aV}^p_{L^\infty(\conDomain)} \intv{\conDomain}{A_k^{(p)}(u)}{x} + \sum_{m=1}^{k} \intv{\conDomain}{\abs{\nab^m \aV}^p A_{k-m}^{(p)}(u)}{x}}^{\frac 1 p}, \\
        \Smdis{k}{p}{\conDomain}{\aV} &\colonequals \lrkl{\sum_{j=0}^{k} \Hsmdis{j}{p}{\conDomain}{\aV}^{p}}^{\frac 1 p},
    \end{align*}
    with $\Hsmdis{0}{p}{\conDomain}{\aV} \colonequals \norm{\aV}_{L^p(\conDomain)}$.
\end{definition}

To compare solutions of the continuous problem with lifted solutions of the discrete problem, we need a distance between maps with values in $\Mcl$. We describe the difference of two maps by a vector field along one of them, obtained from the pointwise geodesics between their values. Distances between maps can then be estimated with the norms and smoothness descriptors of vector fields from above.

\begin{definition}[Geodesic homotopy]
    Let $u,v$ be measurable maps. Assume that for almost every $x\in\conDomain$, the distance from $u(x)$ to $v(x)$ is strictly below $\inj_\Mcl(u(x))$. For continuous maps we require this everywhere.
    The geodesic homotopy connecting $u$ to $v$ is $\gamma\colon \conDomain \times [0,1] \to \Mcl$ with $\gamma(x,t)\colonequals \exp_{u(x)}(t\log_{u(x)}v(x))$. For almost every $x$, the curve $\gamma(x,\cdot)$ is the unique shortest constant-speed geodesic connecting $u(x)$ and $v(x)$. We write $\gamma(t)\colonequals\gamma(\cdot,t)$, and analogously $\aV(t)$ for families of vector fields along $\gamma$.
\end{definition}

\begin{definition}[First-order Sobolev distance]
    \label{def:firstOrderSobolevDistance}
    Let $u,v \in \W{1}{p} \cap C(\conDomain, \Mcl)$ such that $d_{L^\infty}(u,v) < \inj_\Mcl(q)$ for all $q \in u(\conDomain) \cup v (\conDomain) \subset \Mcl$. We set
    \begin{align*}
        D_{1,p}(u,v) &\colonequals \lrkl{\sum_{\alpha = 1}^d \intv {\conDomain} {\norm{\nab_{\diff^\alpha u} \log_{u(x)} v(x)}^p_{\metricDomain, \metricM(u)}} {x}}^{\frac 1 p},\\
        d_{\W{1}{p}} (u,v) &\colonequals d_{L^p} (u,v) + D_{1,p}(u,v).
    \end{align*}
\end{definition}

For $K>0$, $kp>d$ and $\phi \in C(\conDomain, \Mcl)$ we define the sets with bounded homogeneous smoothness descriptor by
\begin{equation*}
    \W{k}{p}_{K,\phi} \colonequals \{v\in \W{k}{p}_{\phi}(\conDomain, \Mcl) \mid \hsmdis{k}{p}{\conDomain}{v} \leq K\}.
\end{equation*}
%
% The $\W{1}{p}$-norm equivalence constants depend only on $\Mcl$, $\conDomain$ and $L_0$.
The following lemma shows that parallel transport along the geodesic homotopy between two admissible maps in $\W{k}{p}_{K,\phi}$ preserves $L^p$-norms of vector fields exactly, and yields equivalence of $\W{1}{p}$- and $\W{2}{2}$-norms.

\begin{lemma}[Uniformity lemma]
    \label{lem:uniformity}
    Fix $0<L_0<\inj(\Mcl)$. Let $u,v\in C(\conDomain, \Mcl)$ with $d_{L^{\infty}}(u,v)\leq L$ for some $0<L\leq L_0$ and let $\gamma$ be the geodesic homotopy connecting $u$ and $v$. Let $\aV$ be a one-parameter family of vector fields with $\aV(t)\in L^p(\conDomain,\gamma(t)^{-1}T\Mcl)$ such that $\aV(t)$ is the pointwise parallel transport of $\aV(0)$.
    \begin{enumerate}
    	\item
        \label{lem:uniformityItem1}
        For all $p\in[1,+\infty]$ and for all $t\in [0,1]$
    	\begin{align}\label{eq:uniformityLebesgueNorm}
    		\norm{\aV(t)}_{L^{p}(\conDomain, \gamma(t)^{-1}T\Mcl)} = \norm{\aV(0)}_{L^{p}(\conDomain, u^{-1}T\Mcl)}.
    	\end{align}

    	\item
        \label{lem:uniformityItem2}
        % $C$ depends on $\Mcl$, $\conDomain$ and $L_0$.
        If additionally $u,v \in \W{1}{4}_{K,\phi}$ with $KL\abs{\Rm}_{\infty}\leq1$, and $1\leq p\leq 4$, then there exists a constant $C$, uniform in $u$, $v$ and $\aV(0)$, such that for all $t \in [0,1]$
    	\begin{align}\label{eq:uniformitySobolevNorm}
    		\frac{1}{C}\norm{\aV(0)}_{\W{1}{p}(\conDomain, u^{-1}T\Mcl)} \leq \norm{\aV(t)}_{\W{1}{p}(\conDomain, \gamma(t)^{-1}T\Mcl)}
    		\leq C \norm{\aV(0)}_{\W{1}{p}(\conDomain, u^{-1}T\Mcl)}.
    	\end{align}

        \item
    	\label{lem:uniformityItem3}
        % $C$ depends on $\Mcl$, $\conDomain$, $L_0$ and $K$.
        Assume additionally that $u,v\in H^{2}(\conDomain,\Mcl)$ and $\aV(0)\in H^{2}(\conDomain,u^{-1}T\Mcl)$. Then there exists a constant $C$, uniform in $u$, $v$ and $\aV(0)$, such that for all $t\in[0,1]$
        \begin{align}
            \norm{\nab^2 \aV(t)}_{L^2(\conDomain, \gamma(t)^{-1}T\Mcl)} \leq C \Big(\norm{\nab^2 \aV(0)}_{L^2(\conDomain, u^{-1}T\Mcl)} + \norm{\aV(0)}_{\W{1}{4}(\conDomain, u^{-1}T\Mcl)} \notag\\
            + \lrkl{\hsmdis{2}{2}{\conDomain}{u} + \hsmdis{2}{2}{\conDomain}{v}} \norm{\aV(0)}_{L^\infty(\conDomain, u^{-1}T\Mcl)}\Big). \label{eq:uniformitySecondOrderDescriptor}
        \end{align}
    \end{enumerate}
\end{lemma}
\begin{proof}
    The arguments of \citet[Lemma 1.24]{Hardering2018L2Discretization} give the first two estimates as in the flat-domain case. The third follows from the argument in Proposition 2.12 of the same work.
    Bounded geometry gives uniform derivative bounds for geodesic interpolation and parallel transport on endpoint pairs at distance at most $L_0<\inj(\Mcl)$.
    Since the metric of $\conDomain$ is independent of $t$, commuting covariant differentiation along the homotopy with spatial derivatives introduces only curvature terms of $\Mcl$.
    The uniform chart and metric bounds and the Sobolev inequalities on $\conDomain$ therefore give the same estimates.
\end{proof}

Using the uniformity lemma, we also obtain a triangle-type inequality for the smoothness descriptors $\smdis{1}{p}{\conDomain}{\cdot}$ and the quasi-distance $D_{1,p}$.

\begin{lemma}[Triangle-type inequality]
    \label{lem:triangleInequality}
    % $C$ depends on $\conDomain$, $\Mcl$, $L_0$ and $p$.
    Let $u,v\in\W{1}{4}_{K,\phi}$ satisfy the distance and curvature assumptions of~\cref{lem:uniformity}. Then for $1\leq p\leq 4$, there exists a constant $C>0$, uniform in $u$ and $v$, such that
    \begin{equation*}
        \hsmdis{1}{p}{\conDomain}{v} - \hsmdis{1}{p}{\conDomain}{u} \leq C D_{1,p}(u,v).
    \end{equation*}
\end{lemma}
\begin{proof}
    Let $\gamma$ denote the geodesic homotopy connecting $u$ to $v$. The properties of the Levi--Civita connection and the Cauchy--Schwarz inequality give $\abs[\big]{\partial_t \abs{\diff \gamma(x,t)}} \leq \abs{\nab_{\partial_t} \diff \gamma(x,t)}= \abs{(\nab_{\diff \gamma} \dot \gamma(t))(x)}$ for almost every $t$. Integrating in $t$ yields
    \begin{equation*}
        \abs{\diff v(x)} \leq \abs{\diff u(x)} + \intvv 0 1 {\abs{(\nab_{\diff \gamma} \dot \gamma(t))(x)}} t.
    \end{equation*}
    Taking $L^p$-norms in $x$, the triangle inequality, Minkowski's integral inequality, and the Poincar\'e inequality of~\cref{lem:poincareInequality} give
    \begin{equation*}
        \hsmdis{1}{p}{\conDomain}{v} - \hsmdis{1}{p}{\conDomain}{u} \leq \intvv 0 1 {\norm{\nab_{\diff \gamma} \dot \gamma(t)}_{L^p(\conDomain,\gamma(t)^{-1}T\Mcl)}} t \leq C D_{1,p}(u,v). \qedhere
    \end{equation*}
\end{proof}

\subsection{Surface finite elements}\label{sub:surfaceFiniteElements}
% ----------------------------------

Higher-order surface finite element methods can be constructed in several ways \citep[e.g.,][]{Nedelec1976Curved,Demlow2009HigherOrder,BurmanEtAl2019LaplaceBeltrami}. We follow the discrete chart approach of \citet{Nedelec1976Curved}, also described by \citet{DziukElliott2013FiniteElement}, and replace each chart $\Phi_i$ by a piecewise polynomial interpolant over a triangulation of its parameter domain $\Omega_i$.

\subsubsection{A discrete surface approximation}
% ..............................................

In the following, let $\refT$ be a $d$-dimensional reference simplex.
Let $\lcl \Tcl_{h;i}$ be a shape-regular, quasi-uniform triangulation of $\Omega_i$, with $h$ the maximal element diameter, such that for all $\lcl T \in \lcl \Tcl_{h;i}$ there exists an affine map $\hF_{\lcl T}\colon \refT \to \lcl T$ that scales with $h$, i.e., there are $A \in \R^{d\times d}$ and $b \in \R^d$ such that
\begin{equation}
    \label{eq:affineScaling}
    \hF_{\lcl T}(\refx) = A\refx +b,\quad\text{with}\quad\norm{A} \leq C_Ah\quad\text{and}\quad\abs{\det A } \geq c_Ah^d,
\end{equation}
with $c_A$ and $C_A$ independent of $h$.
%For such triangulations the maps $\hF_{\lcl T}$ exist by standard theory.
For $\lcl T \in \lcl \Tcl_{h;i}$ we define the $\aOrder$th-order interpolant $\Phi_{h,\aOrder;i} \colonequals \Icl_h^{\aOrder} \Phi_i$. The triangulated surface $\disDomain$ is defined by
\begin{equation*}
    \disDomain \colonequals \bigcup_{i=1}^I\bigcup_{\lcl T \in \lcl \Tcl_{h;i}} \Phi_{h,\aOrder;i}(\lcl T).
\end{equation*}
We assume that the triangulations match on the interfaces, i.e., the affine $\tau_{ij}$ maps the vertices of $\lcl\Tcl_{h;i}$ onto those of $\lcl\Tcl_{h;j}$. Then $\Phi_{h,\aOrder;i} = \Phi_{h,\aOrder;j} \circ \tau_{ij}$ on every interface face.
Finally, let
\begin{equation*}
    \Tcl_{h, \aOrder} \colonequals \set{T_h \subset \disDomain \mid T_h = \Phi_{h,\aOrder;i} (\lcl T),\; \lcl T \in \lcl \Tcl_{h;i},\; i = 1,\ldots,I}
\end{equation*}
be the set of all $\aOrder$th-order elements approximating the smooth surface $\conDomain$. By construction, $\disDomain$ is continuous and $\Tcl_{h,\aOrder}$ is conforming.
In the coordinates of $\Phi_{h,\aOrder;i}$, the metric of $\disDomain$ induced by the embedding in $\R^{d+1}$ has matrix $\metricDomain_{h,\aOrder;i}\colonequals\Diff\Phi_{h,\aOrder;i}^\TP\Diff\Phi_{h,\aOrder;i}$ on each $\lcl T\in\lcl\Tcl_{h;i}$.
The interpolated charts and their metrics satisfy the following estimates.

\begin{lemma}[Geometric approximation]
    \label{lem:geometryEstimates}
    % $h_*$ and $C$ depend on $d$, $\aOrder$, $C_A$, $c_A$, $\metricDomain$ and
    % $\max_i \norm{\Phi_i}_{C^{\aOrder+1}(\Omega_i)}$.
    There are $h_*>0$ and $C>0$, independent of $h$, such that for all $h<h_*$, $i=1,\ldots,I$ and $\lcl T\in\lcl\Tcl_{h;i}$ the following holds.
    \begin{enumerate}
        \item \label{enum:chartInterpolation}
        For $0\leq l\leq\aOrder+1$,
        \begin{equation*}
            \norm{\Diff^l\Phi_i-\Diff^l\Phi_{h,\aOrder;i}}_{L^\infty(\lcl T)}\leq Ch^{\aOrder+1-l}.
        \end{equation*}
        In particular, all derivatives of $\Phi_{h,\aOrder;i}$ are bounded on $\lcl T$ uniformly in $h$.

        \item \label{enum:metricEstimate}
        The eigenvalues of $\metricDomain_{h,\aOrder;i}$ are bounded above and away from zero uniformly in $h$ and $i$, and
        \begin{equation*}
            \norm{\metricDomain_i-\metricDomain_{h,\aOrder;i}}_{L^\infty(\lcl T)}
            + \norm{\metricDomain_i^{-1}-\metricDomain_{h,\aOrder;i}^{-1}}_{L^\infty(\lcl T)}
            + \norm{\sqrt{\det\metricDomain_i}-\sqrt{\det\metricDomain_{h,\aOrder;i}}}_{L^\infty(\lcl T)}
            \leq Ch^{\aOrder}.
        \end{equation*}
    \end{enumerate}
\end{lemma}
\begin{proof}
    The estimates follow from \citet[Lemmas 1--3]{Nedelec1976Curved} with standard arguments. Related estimates for surface Jacobians and area elements are given in \citet[Lemmas 2.3--2.4]{Hardering2026OddBehaviour}.
\end{proof}

As for $\conDomain$, we suppress the chart index in local coordinates for readability: whenever a local-coordinate expression on $\disDomain$ appears, some $i \in \set{1, \ldots, I}$ is fixed, and we write
\begin{equation*}
    \lcl \Tcl_h \colonequals \lcl \Tcl_{h;i}, \qquad \disChart \colonequals \Phi_{h,\aOrder;i}, \qquad \metricDisDomain \colonequals \metricDomain_{h,\aOrder;i}, \qquad \lcl v_h \colonequals v_h \circ \disChart
\end{equation*}
for a function $v_h$ on $\disDomain$. Here $\lcl \Tcl_h$ is the set of flat elements of the fixed chart, and the metric tensor $\metricDisDomain$ of $\disDomain$ is defined elementwise, since $\disChart$ is only piecewise smooth. As the parts $\Phi_{h,\aOrder;i}(\Omega_i)$ overlap at most in sets of measure zero, integrals over $\disDomain$ are again assembled chartwise,
\begin{equation*}
    \intv \disDomain {f} {X} = \sum_{i=1}^I \sum_{\lcl T \in \lcl \Tcl_{h;i}} \intv {\lcl T} {(f \circ \Phi_{h,\aOrder;i}) \sqrt{\det \metricDomain_{h,\aOrder;i}}} {\lcl x}.
\end{equation*}
By~\crefdefpart{lem:geometryEstimates}{enum:metricEstimate}, the eigenvalues of the discrete metric matrices are bounded above and away from zero uniformly in $i$ for sufficiently small $h$. Thus chartwise estimates on $\disDomain$ admit a common choice of constants.
Since $\disChart$ is only piecewise smooth, $\metricDisDomain$ jumps across element edges and $\disDomain$ has no global Levi--Civita connection. Hence $\nab$ and the descriptor can only be taken element by element, as in the next definition.

\begin{definition}[Smoothness descriptor on $\disDomain$]
    \label{def:smoothnessDescriptorOnDiscreteDomain}
    Let $k \geq 1$, $p \in [1, \infty]$ and $v_h \in C(\disDomain, \Mcl)$ with $\restr{v_h}{T_h} \in \W{k}{p}(T_h, \Mcl)$ for all $T_h \in \Tcl_{h,\aOrder}$. On each element the metric $\metricDisDomain$ is smooth up to the boundary, so $\hsmdis{k}{p}{T_h}{\cdot}$ is given by~\cref{def:smoothnessDescriptor} with $(\conDomain,\metricDomain)$ replaced by $(T_h,\metricDisDomain)$. We define the piecewise homogeneous smoothness descriptor by
    \begin{equation*}
        \hsmdis{k}{p}{\disDomain}{v_h} \colonequals \lrkl{\sum_{T_h \in \Tcl_{h,\aOrder}} \hsmdis{k}{p}{T_h}{\restr{v_h}{T_h}}^{p}}^{\frac 1 p},
    \end{equation*}
    with the usual modifications for $p = \infty$. For $k = 0$ no derivatives are involved, and we set
    \begin{equation*}
        \hsmdis{0}{p}{\disDomain}{v_h} \colonequals \min_{y \in \Mcl} \lrkl{\intv{\disDomain}{d^p(v_h(X), y)}{X}}^{\frac 1 p}.
    \end{equation*}
    The inhomogeneous descriptor $\smdis{k}{p}{\disDomain}{\cdot}$ is defined analogously to~\cref{def:smoothnessDescriptor}.
\end{definition}

\subsubsection{Lifting between the discrete and the exact surface}
%......................

Functions on $\disDomain$ are transferred to $\conDomain$ by composition with the map
\begin{equation}
    \label{eq:lifting}
    \Lfk\colon \conDomain \to \disDomain,\qquad {\Lfk(x) \colonequals \lrkl{\Phi_{h,\aOrder;i} \circ \Phi_i^{-1}} (x), \quad x \in \conDomain_i,\ i = 1, \ldots, I.}
\end{equation}
%
% The mesh-size threshold depends on $d$, $\aOrder$, $C_A$, $c_A$, $c_\Phi$ and $\max_i \norm{\Phi_i}_{C^{\aOrder+1}(\Omega_i)}$.
For sufficiently fine triangulations, the map $\Lfk$ is a well-defined bi-Lipschitz bijection with Lipschitz constants independent of the mesh size \citep{Nedelec1976Curved}. See also \citet[Lemma 2.1]{Hardering2026OddBehaviour}. We assume this throughout.

For a map or vector field $f$ on $\disDomain$ we call $f^\Lfk \colonequals f \circ \Lfk$ its lift, and for $f$ on $\conDomain$ we set $f^{-\Lfk} \colonequals f \circ \Lfk^{-1}$. If $\aVh$ is a vector field along $v_h$, then $\aVh^\Lfk$ is a vector field along $v_h^\Lfk$. Sets of maps are lifted map by map, $\Hcl^\Lfk \colonequals \set{v_h^\Lfk \mid v_h \in \Hcl}$, and one-parameter families in the spatial argument, $\gamma_h^\Lfk(t) \colonequals \gamma_h(t)^\Lfk$, with the analogous definitions for $-\Lfk$. Since the lift only reparametrizes the domain, $\gamma_h^\Lfk$ is the geodesic homotopy connecting the lifted endpoint maps. The lift of a function on $T_h = \disChart(\lcl T) \in \Tcl_{h,\aOrder}$ is defined on the lifted element $T_h^\Lfk \colonequals \Lfk^{-1}(T_h) = \Phi(\lcl T) \subset \conDomain$.

Discrete functions on $\disDomain$ are continuous, but in general they are smooth only on each element. Their second derivatives therefore exist only elementwise. The same holds for their lifts to $\conDomain$ with respect to the lifted elements $T_h^\Lfk$. For estimates that involve second derivatives of such functions, we introduce the following piecewise Sobolev spaces on $\disDomain$ and, via the lifting~\eqref{eq:lifting}, on $\conDomain$.

\begin{definition}[Piecewise Sobolev spaces]
    \label{def:piecewiseSobolevSpace}
    Let $k\in\N_0$ and $1\leq p<\infty$.
    We define
    \begin{align*}
        \W{k}{p}_{\pw}(\disDomain,\Mcl) &\colonequals\set{v_h\in C(\disDomain,\Mcl)\mid \restr{v_h}{T_h} \in \W{k}{p}(T_h, \Mcl),\quad \forall\,T_h \in \Tcl_{h,\aOrder}},\\
        \W{k}{p}_{\pw}(\conDomain,\Mcl) &\colonequals\set{v\in C(\conDomain,\Mcl)\mid \restr{v}{T_h^\Lfk} \in \W{k}{p}(T_h^\Lfk, \Mcl),\quad \forall\,T_h \in \Tcl_{h,\aOrder}}.
    \end{align*}
    We set $H_{\pw}^k \colonequals \W{k}{2}_{\pw}$.
\end{definition}

In general, $\W{k}{p} \cap C \subset \W{k}{p}_{\pw}$. However, for $k \in \set{0,1}$, we get $\W{k}{p}_{\pw} = \W{k}{p} \cap C$, since a continuous function that is piecewise $\W{1}{p}$ has no jumps across element interfaces.
For $v \in \W{k}{p}_{\pw}(\conDomain, \Mcl)$ and $k \geq 1$, the descriptor on $\conDomain$ is understood in the piecewise sense of~\cref{def:smoothnessDescriptorOnDiscreteDomain}, and for maps $\lcl v$ on the parameter domain with $\restr{\lcl v}{\lcl T} \in \W{k}{p}(\lcl T, \Mcl)$ for all $\lcl T \in \lcl \Tcl_{h;i}$, $i = 1, \ldots, I$, we use the flat piecewise descriptor,
\begin{equation*}
    \hsmdis{k}{p}{\conDomain}{v} \colonequals \lrkl{\sum_{T_h \in \Tcl_{h,\aOrder}} \hsmdis{k}{p}{T_h^\Lfk}{\restr{v}{T_h^\Lfk}}^{p}}^{\frac 1 p}, \qquad
    \hsmdis{k}{p}{\Omega}{\lcl v} \colonequals \lrkl{\sum_{i=1}^I \sum_{\lcl T \in \lcl \Tcl_{h;i}} \hsmdis{k}{p}{\lcl T}{\restr{\lcl v}{\lcl T}}^{p}}^{\frac 1 p}.
\end{equation*}
Here $T_h^\Lfk$ carries the metric $\metricDomain$ of $\conDomain$ and $\lcl T$ the Euclidean metric. For $v \in \W{k}{p} \cap C(\conDomain, \Mcl)$ the piecewise descriptor coincides with~\cref{def:smoothnessDescriptor}, since element boundaries are null sets. For $k = 0$ we set $\hsmdis{0}{p}{\Omega}{\lcl v} \colonequals \min_{y \in \Mcl} \lrkl{\sum_{i=1}^I \intv{\Omega_i}{d^p(\lcl v(\lcl x), y)}{\lcl x}}^{\frac 1 p}$.

\begin{remark}[Uniformity in broken spaces]
    \label{rem:brokenUniformity}
    The estimate~\eqref{eq:uniformitySecondOrderDescriptor} of the uniformity lemma also holds for $u,v\in H^2_{\pw}(\conDomain,\Mcl)\cap\W{1}{4}_K$ under the same distance and curvature assumptions, and for $\aV(0)\in\W{1}{4}(\conDomain,u^{-1}T\Mcl)$ that is $H^2$ on each lifted element. The Hessians and second-order descriptors are taken elementwise.
\end{remark}

Applying lemma applies~\cref{lem:flatCurvedEquivalence} elementwise to the continuous and discrete parametrizations shows that the smoothness descriptors for the parameter and surface domains stay equivalent under lifting.

\begin{lemma}[Equivalence on the parameter and surface domains]
    \label{lem:surfaceParameterEquivalence}
    Let $1 \leq p < \infty$, $k \in \N_0$, and $u_h \in \W{k}{p}_{\pw}(\disDomain,\Mcl)$. Set $\lcl u_h \colonequals u_h \circ \disChart$. For sufficiently small $h$, the lift $u_h^\Lfk$ belongs to $\W{k}{p}_{\pw}(\conDomain,\Mcl)$. Let $(S,w)$ and $(S',w')$ be any two pairs from
    \begin{equation*}
        \set{(\Omega,\lcl u_h),\ (\disDomain,u_h),\ (\conDomain,u_h^\Lfk)}.
    \end{equation*}
    The following estimates hold with constants independent of $h$ and the maps and fields.
    \begin{enumerate}
        \item \label{enum:equivalenceMaps}
        For $k \geq 1$,
        \begin{equation*}
            \hsmdis{k}{p}{S}{w}^{p} \leq C \sum_{\ell=1}^k \hsmdis{\ell}{p}{S'}{w'}^{p}.
        \end{equation*}

        \item \label{enum:equivalenceFields}
        For $k \in \set{0,1,2}$, let $\aVh$ be a vector field along $u_h$ with $\restr{\aVh}{T_h} \in \W{k}{p}(T_h,u_h^{-1}T\Mcl)$ on every element. Then $\aVh^\Lfk$ is a piecewise $\W{k}{p}$ field along $u_h^\Lfk$. Extend the three pairs above by $\lcl{\aV}_h \colonequals \aVh \circ \disChart$, $\aVh$, and $\aVh^\Lfk$, respectively. For any two resulting triples $(S,w,\mathcal V)$ and $(S',w',\mathcal V')$, we have
        \begin{align}
            \norm{\mathcal V'}_{\W{k}{p}(S')} &\leq C \norm{\mathcal V}_{\W{k}{p}(S)}, && k \in \set{0,1,2}, \label{eq:localEquivalenceVectorField}\\
            \Hsmdis{k}{p}{S'}{\mathcal V'} &\leq C \sum_{\ell=1}^k \Hsmdis{\ell}{p}{S}{\mathcal V}, && k \in \set{1,2}. \notag
        \end{align}
    \end{enumerate}
    The comparisons hold on each element and globally with piecewise descriptors and broken Sobolev norms $\norm{\mathcal V}_{\W{k}{p}(S)}$ along $w$. The same regularity and estimates hold starting from a map and, in part~\ref{enum:equivalenceFields}, a field on $\conDomain$ and transferring them by the inverse lift.
\end{lemma}
\begin{proof}
    On each $\lcl T$, the two surface maps have the same pullback $u_h^\Lfk \circ \Phi = u_h \circ \disChart = \lcl u_h$, and likewise $\aVh^\Lfk \circ \Phi = \aVh \circ \disChart = \lcl{\aV}_h$. Composition with the smooth element charts gives the Sobolev regularity in both directions. The metrics and area densities are uniformly comparable by~\crefdefpart{lem:geometryEstimates}{enum:metricEstimate}. The chart derivatives are uniformly bounded by~\crefdefpart{lem:geometryEstimates}{enum:chartInterpolation}. Applying~\eqref{eq:highOrderEquivalence} to each surface chart gives the map comparisons.

    Pullback preserves the $L^\infty$-norm of a field, and the first derivative arrays agree because they involve only the target connection. For a surface field $\mathcal V$ with chart $\Psi \in \set{\Phi,\disChart}$, the second-order correction is
    \begin{equation*}
        (\nab^2 \mathcal V)_{\alpha\beta} \circ \Psi
        = (\nab^2 \lcl{\aV}_h)_{\alpha\beta}
        - \eps^\gamma_{\Psi;\beta\alpha}(\nab \lcl{\aV}_h)_\gamma,
    \end{equation*}
    where the Christoffel symbols $\eps_\Psi$ are uniformly bounded by the metric and chart bounds. This gives the norm comparisons. By~\cref{def:smoothnessDescriptorVectorFields}, the first-order corrections to the field and map Hessians are controlled by the first-order descriptor. The comparisons through $\lcl T$ give the estimates between the surface elements. Summing over the elements yields the global estimates.
\end{proof}

The preceding comparisons use parametrizations whose metric and derivative bounds are uniform in $h$. We now compose them with the affine map $\hF_{\lcl T}$ from~\eqref{eq:affineScaling}. This separates the powers of $h$ from the lower-order terms caused by the curved domain.

\begin{lemma}[Reference-element scaling]
    \label{lem:referenceElementScaling}
    Let $1\leq p<\infty$, $\lcl T \in \lcl \Tcl_h$, and $T_h^\Lfk=\Phi(\lcl T)$. A hat denotes pullback by $\hF_{\lcl T}$ for data on $\lcl T$ and by $\Phi \circ \hF_{\lcl T}$ for data on $T_h^\Lfk$. The following estimates have constants independent of $h$ and the element.
    \begin{enumerate}
        \item \label{enum:scalingMaps}
        For $k \geq 1$ and $u \in \W{k}{p} \cap C(T_h^\Lfk,\Mcl)$, we have
        \begin{align*}
            \hsmdis{k}{p}{\refT}{\hu}
                &\leq C h^{k-\frac d p} \lrkl{\sum_{\ell=1}^k \hsmdis{\ell}{p}{T_h^\Lfk}{u}^p}^{\frac 1 p}
                \leq C h^{k-\frac d p} \smdis{k}{p}{T_h^\Lfk}{u}, \\
            \hsmdis{k}{p}{T_h^\Lfk}{u}
                &\leq C h^{-k+\frac d p} \lrkl{\sum_{\ell=1}^k h^{(k-\ell)p}\hsmdis{\ell}{p}{\refT}{\hu}^p}^{\frac 1 p}.
        \end{align*}

        \item \label{enum:scalingDistances}
        For $u,v \in \W{1}{p} \cap C(T_h^\Lfk,\Mcl)$ with $d_\Mcl(u(x),v(x))<\inj_\Mcl(u(x))$ on $T_h^\Lfk$,
        \begin{align*}
            d_{L^p}(u,v) &\leq C h^{\frac d p} d_{L^p}(\hu,\hv), &
            D_{1,p}(u,v) &\leq C h^{\frac d p-1} D_{1,p}(\hu,\hv),
        \end{align*}
        where the distances are taken over $T_h^\Lfk$ on the left and $\refT$ on the right.

        \item \label{enum:scalingFlatFields}
        For $j \in \set{0,1,2}$, let $\lcl u \in \W{j}{p} \cap C(\lcl T,\Mcl)$ and let $\lcl{\aW}$ be a $\W{j}{p}$ field along $\lcl u$, bounded for $j\geq1$, with finite smoothness descriptor. Then
        \begin{equation}
            \label{eq:vectorFieldScaling}
            C^{-1} h^{\frac d p-j}\Hsmdis{j}{p}{\refT}{\hatvec{W}}
            \leq \Hsmdis{j}{p}{\lcl T}{\lcl{\aW}}
            \leq C h^{\frac d p-j}\Hsmdis{j}{p}{\refT}{\hatvec{W}},
        \end{equation}
        and the same comparison holds for the $L^p$-norms of $\nab^j\lcl{\aW}$ and $\nab^j\hatvec{W}$.

        \item \label{enum:scalingCurvedFields}
        For $j \in \set{1,2}$, let $u \in \W{j}{p} \cap C(T_h^\Lfk,\Mcl)$ and let $\aW \in \W{j}{p} \cap L^\infty(T_h^\Lfk,u^{-1}T\Mcl)$ have finite smoothness descriptor. For sufficiently small $h\leq1$,
        \begin{align*}
            \Hsmdis{j}{p}{\refT}{\hatvec{W}} &\leq C h^{j-\frac d p}\Smdis{j}{p}{T_h^\Lfk}{\aW}, \\
            \norm{\aW}_{\W{1}{p}(T_h^\Lfk,u^{-1}T\Mcl)} &\leq C h^{\frac d p-1}\norm{\hatvec{W}}_{\W{1}{p}(\refT,\hu^{-1}T\Mcl)}.
        \end{align*}
    \end{enumerate}
    The vector field estimates are uniform in the maps and fields.
\end{lemma}
\begin{proof}
    By~\eqref{eq:affineScaling}, the singular values of $A$ are comparable to $h$ and $\abs{\det A}$ is comparable to $h^d$. Thus the $L^p$-norm of a covariant tensor of order $r$ on $\lcl T$ is comparable to $h^{d/p-r}$ times the norm of its pullback to $\refT$. On the two flat elements the affine chain rule gives the same scaling for products of derivatives of total order $r$. Since the field's $L^\infty$-norm is unchanged by pullback, this proves~\eqref{eq:vectorFieldScaling} and the derivative-norm comparison. For maps the same rule gives the factor $h^{d/p-\ell}$ at each homogeneous order $\ell$. Combining it with~\eqref{eq:highOrderEquivalence} on $\lcl T$ gives both descriptor estimates, including the weighted lower-order terms in the reverse estimate.

    Pointwise distances and the logarithm commute with pullback. The chart metric and area bounds compare the distance $d_{L^p}$ and the $L^p$-norm of the covariant derivative of the logarithm with their flat counterparts. Affine scaling at orders zero and one then gives the distance estimates.

    For the curved field estimates, apply~\crefdefpart{lem:surfaceParameterEquivalence}{enum:equivalenceFields} to the pullbacks $u\circ\Phi$ and $\aW\circ\Phi$ on $\lcl T$ and use the affine comparison. The inhomogeneous descriptor includes the first-order term from the curved chart. In the $\W{1}{p}$ estimate, $h\leq1$ gives $h^{d/p}\leq h^{d/p-1}$ for the zeroth-order term.
\end{proof}

\section{Geometric Surface Finite Elements}\label{sec:geometricSurfaceFiniteElements}
In this section we introduce the method formally. \citet{Sander2012Geodesic,Sander2015GeodesicHigherOrder} introduced geodesic finite elements (GFE), and \citet{GrohsHarderingSander2015Optimal} developed their error analysis. We combine these results with constructions from the surface finite element method and show that they carry over to the present setting.

\subsection{Geodesic finite elements on the discrete surface}
% -----------------------------------------------------------

We define geodesic polynomials and interpolation on the reference element $\refT$ and lift them to the discrete and the smooth surface, $\disDomain$ and $\conDomain$. First, we state when geodesic polynomials are well defined.

\begin{proposition}[Well-posedness of geodesic polynomials]
    \label{prop:geodesicPolynomialWellPosed}
    % The radii $\rho_0$ and $R$ depend on $d$, $m$, $\inj(\Mcl)$ and $\abs{\Rm}_\infty$.
    Let $\{\lambda_j\}_{j=1}^{J_m}$ be the $m$-th order scalar Lagrange shape functions on $\refT$ with nodes $\{\refx_j\}_{j=1}^{J_m}$. There are $0<\rho_0<R$ with $\rho_0+R<\inj(\Mcl)$, uniform in the nodal values and in $\refx$, such that the following holds. If $v_j\in B_{\rho_0}(v_1)$ for all $j$, then for every $\refx\in\refT$ the function
    \begin{equation*}
        f_{\refx}(q) \colonequals \sum_{j=1}^{J_m} \lambda_j(\refx) \dist(v_j, q)^2
    \end{equation*}
    is $C^\infty$ and strictly convex on $B_R(v_1)$, satisfies $f_{\refx} > f_{\refx}(v_1)$ on $\Mcl \setminus B_R(v_1)$, and has a unique minimizer in $B_R(v_1)$, at which its Hessian is positive definite.
\end{proposition}
\begin{proof}
    Apply \citet[Lemma 2.3]{Hardering2015Thesis} and \citet[Theorems 3.1 and 3.4]{Sander2015GeodesicHigherOrder}. The positive injectivity radius, the curvature bound $\abs{\Rm}_\infty$ and the bound on $\sum_j|\lambda_j|$ give radii uniform in $v_1$ and $\refx$.
\end{proof}

We call nodal values $v_1,\ldots,v_{J_m}\in\Mcl$ admissible if $v_j\in B_{\rho_0}(v_1)$ for all $j$, with $\rho_0$ from the proposition. This condition is open in the nodal values.

\begin{definition}[Geodesic polynomial]
    \label{def:geodesicPolynomial}
    Let $\{\lambda_j\}_{j=1}^{J_m}$ be a set of $m$-th order scalar Lagrange shape functions.
    For admissible nodal values $\set{v_j}_{j=1}^{J_m}$ we define the $m$-th order geodesic polynomial as a map $\hat{p}_m[v_1,\ldots,v_{J_m}]\colon \refT \to {\Mcl}$ with
    \begin{equation*}
        \hat{p}_m[v_1,\ldots,v_{J_m}](\refx) \colonequals \argmin{q\in\Mcl} \sum_{j=1}^{J_m} \lambda_j(\refx) \dist(v_j,q)^2,\qquad\refx\in\refT.
    \end{equation*}
    The set of all geodesic polynomials on $\refT$ is denoted by
    \begin{equation*}
        \Pbb_m(\refT, \Mcl) \colonequals \set{\hat{p}_m[v_1,\ldots,v_{J_m}] \mid v_j\in\Mcl {\text{ admissible}},j=1,\ldots,J_m}.
    \end{equation*}
\end{definition}

This definition closely follows \citet[Definition~2.1]{Sander2012Geodesic}.
By~\cref{prop:geodesicPolynomialWellPosed}, the minimum over $\Mcl$ is attained at the unique minimizer in $B_R(v_1)$, since outside this ball the objective exceeds its value at $v_1$.
On an element face the Lagrange weights of nodes off that face vanish, so the global minimizer depends only on the face nodal values.

\begin{definition}[Geodesic interpolation]
    \label{def:geodesicInterpolation}
    For a function $\hv\in C(\refT, \Mcl)$, we define the $m$-th order geodesic interpolation $\refInterp{m} \hv \in\Pbb_m(\refT, \Mcl)$ as
    \begin{equation*}
        (\refInterp{m} \hv)(\refx)\colonequals\hat{p}_m[\hv(\refx_1),\ldots,\hv(\refx_{J_m})](\refx), \qquad \refx \in \refT.
    \end{equation*}
    Further, for $T_h \in \Tcl_{h,\aOrder}$ let $x = \Phi(F_{\lcl T}(\refx))$ and $X = \disChart(F_{\lcl T}(\refx))$. For $v \in C(\conDomain, \Mcl)$ with admissible nodal values on every element, we define $\disInterp{m}{h} v\colon \disDomain \to \Mcl$ and $\conInterp{m}{h} v\colon \conDomain \to \Mcl$ elementwise by
    \begin{align}
        \label{eq:geodesicInterpolationDiscrete}
        (\disInterp{m}{h} v)(X) &\colonequals \lrkl{\refInterp{m} (v \circ \Phi \circ \hF_{\lcl T})}\lrkl{(\disChart \circ \hF_{\lcl T})^{-1}(X)},\\
        \label{eq:geodesicInterpolationContinuous}
        (\conInterp{m}{h} v)(x) &\colonequals \lrkl{\refInterp{m} (v \circ \Phi \circ \hF_{\lcl T})}\lrkl{(\Phi \circ \hF_{\lcl T})^{-1}(x)}.
    \end{align}
    The interpolants of neighboring elements coincide on shared faces, since there they depend only on the face nodal values. Hence both maps are continuous. As the definition is local, we use the same notation for $v \in C(T_h^\Lfk, \Mcl)$ on a single element.
\end{definition}

Note that $\lrkl{\conInterp{m}{h} v}^{-\Lfk} = \disInterp{m}{h} v$.
We define the set of all $m$th-order geodesic interpolation functions over a curved element $T_h \in  \Tcl_{h,\aOrder}$ by
\begin{equation*}
    \Pbb_m(T_h, \Mcl) \colonequals \set{u_h\colon T_h \to \Mcl \mid u_h = \hu \circ (\disChart \circ \hF_{\lcl T})^{-1}, \hu \in \Pbb_m(\refT, \Mcl) }.
\end{equation*}

\begin{remark}[Admissibility on elements]
    \label{rem:admissibility}
    If the element image is contained in a ball of radius $\rho\leq\rho_0/2$, the nodal values satisfy the radius condition. We may decrease the uniform threshold $\rho_0$ for the interpolation and inverse estimates. The actual element image radius $\rho$ may tend to zero with $h$.
\end{remark}

We use geodesic intepolation to define a discrete function space.

\begin{definition}[Geometric surface finite elements]
    \label{def:geometricSurfaceFiniteElements}
    Let $\disDomain$ be the $\aOrder$th-order discretization of $\conDomain$ with triangulation $\Tcl_{\width,\aOrder}$. We define the set of discrete approximation functions by
    \begin{equation*}
        \disSpace(\disDomain, \Mcl) \colonequals \set{v_h \in C(\disDomain, \Mcl) \mid \restr{v_h}{T_h} \in \Pbb_{\lOrder}(T_h,\Mcl), \quad \forall T_h \in \Tcl_{h,\aOrder}}.
    \end{equation*}
    Let $\phi_h \in \disSpace(\disDomain, \Mcl)$ be boundary data. We define
    \begin{equation*}
        \disSpaceBdd(\disDomain,\Mcl) \colonequals\set{v_h\in\disSpace(\disDomain,\Mcl) \mid v_h=\phi_h\text{ on }\partial\disDomain}.
    \end{equation*}
    A prescribed classical relative homotopy class may be imposed as
    an additional constraint on these continuous maps.
\end{definition}

Unless stated otherwise, we abbreviate $\disSpace \doteq \disSpace(\disDomain, \Mcl)$.
Geodesic interpolation is smooth in the reference coordinates and admissible nodal values \citep[Theorem 4.1]{Sander2015GeodesicHigherOrder}. This gives the following regularity on the curved mesh.

\begin{lemma}[Regularity of geometric surface finite elements]
    \label{lem:gsfeProperties}
    Let $m \in \N$. For every element $T_h \in \Tcl_{h,\aOrder}$ we have $\Pbb_m(T_h, \Mcl) \subset C^\infty(T_h, \Mcl)$, and globally
    \begin{equation*}
        \disSpace(\disDomain, \Mcl) \subset \W{1}{\infty}(\disDomain, \Mcl) \subset H^{1} \cap C(\disDomain, \Mcl).
    \end{equation*}
    The lifts of these functions have the same elementwise regularity.% up to the differentiability of the charts $\Phi_i$.
\end{lemma}
\begin{proof}
    Composing the smooth reference-element interpolation with $(\disChart \circ \hF_{\lcl T})^{-1}$ gives smoothness on $T_h$. The same argument with $(\Phi \circ \hF_{\lcl T})^{-1}$ gives the regularity of the lifted functions. For an isometric embedding $\iota$, the map $\iota \circ v_h$, $v_h \in \disSpace$, is continuous and elementwise Lipschitz on the conforming mesh, hence in $\W{1}{\infty}(\disDomain, \R^N)$.
\end{proof}

Since the functions in $\disSpace$ are defined by their nodal values in a nonlinear manifold, variations are obtained by moving the nodal values along geodesics, and their velocities in the nodal values define vector fields along $u_h$. The following operator produces these discrete test directions.

\begin{definition}[Geodesic interpolation of vector fields]
    \label{def:geodesicInterpolationVectorFields}
    For $\hv \in C(\refT, \Mcl)$ and a continuous vector field $\hatvec{V}$ along $\hv$, we define the $m$-th order geodesic interpolation of $\hatvec{V}$ as the vector field along $\refInterp{m} \hv$ given for $\refx \in \refT$ by
    \begin{align*}
        (\refInterp{m} \hatvec{V})(\refx) &\colonequals
        \restr*{\dt}{t = 0} \hat{p}_m\big[\exp_{\hv(\refx_1)}(t \hatvec{V}(\refx_1)),\ldots,\exp_{\hv(\refx_{J_m})}(t \hatvec{V}(\refx_{J_m}))\big](\refx).
    \end{align*}

    Further, let $T_h \in \Tcl_{h,\aOrder}$, $v \in C(T_h^\Lfk, \Mcl)$ and $\aV$ a continuous vector field along $v$. As in~\eqref{eq:geodesicInterpolationDiscrete} and~\eqref{eq:geodesicInterpolationContinuous}, we define the following operators at $x = \Phi(F_{\lcl T}(\refx))$ and $X = \disChart(F_{\lcl T}(\refx))$
    \begin{align}
        (\disInterp{m}{h} \aV)(X) &\colonequals \lrkl{\refInterp{m} (\aV \circ \Phi \circ \hF_{\lcl T})}\lrkl{(\disChart \circ \hF_{\lcl T})^{-1}(X)}, \label{eq:geodesicInterpolationVectorFieldDiscrete}\\
        (\conInterp{m}{h} \aV)(x) &\colonequals \lrkl{\refInterp{m} (\aV \circ \Phi \circ \hF_{\lcl T})}\lrkl{(\Phi \circ \hF_{\lcl T})^{-1}(x)}, \notag
    \end{align}
    which are vector fields along $\disInterp{m}{h} v$ and $\conInterp{m}{h} v$, respectively. For $v_h \in \Pbb_m(T_h, \Mcl)$ we denote the space of all interpolating vector fields along $v_h$ by
    \begin{equation*}
        \Vbb_m(T_h, v_h^{-1}T\Mcl) \colonequals \set{\disInterp{m}{h} \aV\colon T_h \to v_h^{-1}T\Mcl \mid \aV \in C(T_h^\Lfk, (v_h^\Lfk)^{-1}T\Mcl)}.
    \end{equation*}
    The space $\Vbb_m(\refT, \hv^{-1}T\Mcl)$ for $\hv \in \Pbb_m(\refT, \Mcl)$ is defined analogously with $\refInterp{m}$.
\end{definition}

By~\cref{rem:admissibility}, small variations of admissible nodal values remain admissible. The smooth dependence of geodesic interpolation on the nodal values and reference coordinates \citep[Theorem 4.1]{Sander2015GeodesicHigherOrder} therefore ensures that $\refInterp{m} \hatvec{V}$ is well defined and smooth on $\refT$.
We use these interpolated vector fields to define the discrete test-function space.

\begin{definition}[Discrete test vector fields]
    \label{def:discreteTestVectorFields}
    Let $u_h \in \disSpace$, and let $C_0$ denote continuous vector fields vanishing on $\partial\disDomain$. We define the discrete test-function space by
    \begin{equation*}
        \IVBdd(\disDomain, u_h^{-1}T\Mcl) \colonequals \set{\aVh \in C_0(\disDomain, u_h^{-1}T\Mcl) \mid \restr{\aVh}{T_h} \in \Vbb_{\ku}(T_h,u_h^{-1}T\Mcl), \forall T_h \in \Tcl_{h,\aOrder}}.
    \end{equation*}
\end{definition}

\subsection{Interpolation- and inverse estimates}
% -----------------------------------------------

The following lemma transfers the reference-element interpolation estimates to the lifted mesh. The inhomogeneous descriptor of the original map accounts for the lower-order terms introduced by the change of coordinates.

\begin{lemma}[Interpolation estimates for maps]
    \label{lem:mapInterpolationEstimates}
    Let $k,m\geq1$ and $1\leq p<\infty$ with $kp>d$ and $m\geq k-1$. For $u\in\W{k}{p}(\conDomain,\Mcl)$ there is $0<h_0\leq1$, possibly depending on $u$, such that for $h\leq h_0$ the interpolant $u_I\colonequals\conInterp{m}{h}u$ is well defined and $u_I^{-\Lfk}=\disInterp{m}{h}u\in S_{h,\aOrder}^m$. Then,
    \begin{align}
        d_{L^p}(u,u_I) &\leq C h^k \smdis{k}{p}{\conDomain}{u}, \notag\\
        D_{1,p}(u,u_I) &\leq C h^{k-1} \smdis{k}{p}{\conDomain}{u}. \label{eq:interpolationErrorH1}
    \end{align}
    If moreover $p\geq2$ or $k=1$, then
    \begin{equation}
        \label{eq:continuousInterpolationStability}
        \hsmdis{k}{p}{\conDomain}{u_I}\leq C\smdis{k}{p}{\conDomain}{u},
    \end{equation}
    where the descriptor of $u_I$ is taken in the piecewise sense. The same estimates hold on a single lifted element $T_h^\Lfk$ for $u\in\W{k}{p}(T_h^\Lfk,\Mcl)$ with $u(T_h^\Lfk)\subset B_{\rho_0/2}(q_T)$ for some $q_T\in\Mcl$. In this case $h_0$ can be chosen independently of $u$ and $T_h$. The constants in the estimates are independent of $h$, $T_h$, and $u$.
\end{lemma}
\begin{proof}
    For $u$ defined on all of $\conDomain$, the Sobolev embedding for $kp>d$ and compactness of $\conDomain$ give uniform continuity. For sufficiently small $h$, its image on each $T_h^\Lfk$ lies in a ball $B_{\rho_0/2}(q_T)$. Thus the interpolant is well defined by~\cref{rem:admissibility}. Its inverse lift is the discrete interpolant by~\cref{def:geodesicInterpolation}, and $u_I$ has the required elementwise regularity by~\cref{lem:gsfeProperties}. The elementwise argument below uses only the image condition and the uniform chart and mesh bounds.

    On a fixed element, set $\hu\colonequals u\circ\Phi\circ\hF_{\lcl T}$ and $\hu_I\colonequals u_I\circ\Phi\circ\hF_{\lcl T}=\refInterp{m}\hu$. If $v_1$ is the first nodal value, then $u(T_h^\Lfk)\subset B_{\rho_0}(v_1)$ and $u_I(T_h^\Lfk)\subset B_R(v_1)$ by~\cref{prop:geodesicPolynomialWellPosed}. Hence $d_{L^\infty}(u,u_I)\leq\rho_0+R<\inj(\Mcl)$. Applying~\cref{lem:referenceElementScaling} and the reference-element error estimate of \citet[Lemma 3.8]{Hardering2018L2DiscretizationExtended}, whose target bounds are uniform by bounded geometry, gives
    \begin{align*}
        d_{L^p}(u,u_I)+hD_{1,p}(u,u_I)
        &\leq C h^{d/p}\lrkl{d_{L^p}(\hu,\hu_I)+D_{1,p}(\hu,\hu_I)}\\
        &\leq C h^{d/p}\hsmdis{k}{p}{\refT}{\hu}
        \leq C h^k\smdis{k}{p}{T_h^\Lfk}{u}.
    \end{align*}
    For $\ell p > d$,  the reference stability estimate of \citet[Proposition 3.7]{Hardering2018L2DiscretizationExtended} and~\crefdefpart{lem:referenceElementScaling}{enum:scalingMaps} give
    \begin{equation*}
        h^{d-\ell p}\hsmdis{\ell}{p}{\refT}{\hu_I}^{p}
        \leq C h^{d-\ell p}\hsmdis{\ell}{p}{\refT}{\hu}^{p}
        \leq C\sum_{j=1}^{\ell}\hsmdis{j}{p}{T_h^\Lfk}{u}^{p}.
    \end{equation*}
    The condition $\ell p>d$ is only violated for $\ell=1$ and $p\leq d$. Then $kp>d$ implies $k\geq2$. Since $2p>d$, the Sobolev embedding $W^{1,p}(\refT)\hookrightarrow L^{2p}(\refT)$ holds and the first-order reference estimate applies with exponent $2p$. By the weak chain rule and metric compatibility, $\abs{\diff\hu}\in W^{1,p}(\refT)$ with $\abs[\big]{\diff\abs{\diff\hu}}\leq\abs{\nab^2\hu}$ almost everywhere. In particular, $\hu\in\W{1}{2p}(\refT,\Mcl)$ by the isometric embedding. H\"older's inequality and the reference estimate give
    \begin{equation*}
    	\hsmdis{1}{p}{\refT}{\hu_I}
    	\leq C\hsmdis{1}{2p}{\refT}{\hu_I}
    	\leq C\hsmdis{1}{2p}{\refT}{\hu}
    	\leq C\lrkl{\hsmdis{1}{p}{\refT}{\hu}+\hsmdis{2}{p}{\refT}{\hu}},
    \end{equation*}
	where the last step uses the Sobolev embedding for $\abs{\diff\hu}$.
    The reverse scaling estimate at order $k$ bounds $\hsmdis{k}{p}{T_h^\Lfk}{u_I}^{p}$ by the sum of the reference terms weighted by $h^{d-\ell p}$. Together the bounds prove the elementwise stability estimate.

    The global estimates follow by summing the $p$-th powers of the elementwise bounds and using $\sum_{T_h}\smdis{k}{p}{T_h^\Lfk}{u}^p\leq\smdis{k}{p}{\conDomain}{u}^p$. For order zero this inequality follows by using the same fixed target point on every element, and the positive-order terms add exactly.
\end{proof}

Analogously, we have interpolation error and stability estimates for interpolating vector fields.

\begin{lemma}[Interpolation estimates for vector fields]
    \label{lem:vectorFieldInterpolationEstimates}
    % $C$ depends on $p$, $d$, $m$, $\Mcl$, $\rho_0$, $\aOrder$, $C_A$, $c_A$, $\metricDomain$ and
    % $\max_i \norm{\Phi_i}_{C^{\max\{2,\aOrder+1\}}(\Omega_i)}$.
    Let $T_h \in \Tcl_{h,\aOrder}$, let $m \geq 1$, and let $u_h \in \Pbb_m(T_h, \Mcl)$ with $u_h(T_h) \subset B_\rho(q_T)$ for some $q_T\in\Mcl$ and $\rho \leq \rho_0/2$, so that the interpolation of vector fields along $u_h$ is well defined by~\cref{rem:admissibility}. Let $\aV \in H^{2}(T_h^\Lfk, (u_h^\Lfk)^{-1}T\Mcl)$ and let $\aVI \colonequals \disInterp{m}{h} \aV \in \Vbb_m(T_h, u_h^{-1}T\Mcl)$ be its interpolation. Then, for sufficiently small $h$, there exists a constant $C$, independent of $h$, $T_h$, $u_h$ and $\aV$, such that
    \begin{equation}
        \label{eq:vectorFieldInterpolationErrorH1}
        \norm{\aV - \aVI^\Lfk}_{H^{1}(T_h^\Lfk, (u_h^\Lfk)^{-1}T\Mcl)} \leq C h \Smdis{2}{2}{T_h^\Lfk}{\aV}.
    \end{equation}
    If moreover $\aV \in \W{1}{p}(T_h^\Lfk, (u_h^\Lfk)^{-1}T\Mcl)$ for some $d < p < \infty$, then
    \begin{equation}
        \label{eq:vectorFieldInterpolationSobolevBound}
        \norm{\aVI^\Lfk}_{\W{1}{p}(T_h^\Lfk, (u_h^\Lfk)^{-1}T\Mcl)} \leq C \Smdis{1}{p}{T_h^\Lfk}{\aV}.
    \end{equation}
\end{lemma}
\begin{proof}
    Since $d\leq3$, the $H^2$-field $\aV$ has a continuous representative, so its nodal interpolation is well defined. Set
    \begin{align*}
        \hu &\colonequals u_h \circ \disChart \circ \hF_{\lcl T}
            = u_h^\Lfk \circ \Phi \circ \hF_{\lcl T}, &
        \hatvec{V} &\colonequals \aV \circ \Phi \circ \hF_{\lcl T}, && \text{and} &
        \hatvec{V}_I \colonequals \refInterp{m}\hatvec{V}
            = \aVI^\Lfk \circ \Phi \circ \hF_{\lcl T}.
    \end{align*}
    On the reference element, \citet[Corollary 2.28]{Hardering2015Thesis} gives, for $k\in\set{1,2}$, $kp>d$ and $m\geq k-1$,
    \begin{equation*}
        \norm{\hatvec{V}-\hatvec{V}_I}_{\W{1}{p}(\refT,\hu^{-1}T\Mcl)}
        \leq C\Hsmdis{k}{p}{\refT}{\hatvec{V}}.
    \end{equation*}
    Indeed, $\refInterp{m}\hu=\hu$, so differentiating the logarithm at coincident base points gives the difference $\hatvec{V}-\hatvec{V}_I$. The additional term $\norm{\hatvec{V}}_{L^\infty}\hsmdis{k}{p}{\refT}{\hu}$ is included in the vector-field descriptor.

    For $k=p=2$,~\crefdefpart{lem:referenceElementScaling}{enum:scalingCurvedFields} yields
    \begin{equation*}
        \norm{\aV-\aVI^\Lfk}_{H^1(T_h^\Lfk,(u_h^\Lfk)^{-1}T\Mcl)}
        \leq C h^{\frac d2-1}\norm{\hatvec{V}-\hatvec{V}_I}_{H^1(\refT,\hu^{-1}T\Mcl)}
        \leq C h^{\frac d2-1}\Hsmdis{2}{2}{\refT}{\hatvec{V}}
        \leq C h\Smdis{2}{2}{T_h^\Lfk}{\aV},
    \end{equation*}
    which proves~\eqref{eq:vectorFieldInterpolationErrorH1}.
    For $k=1$ and $p>d$, the same argument gives
    \begin{equation*}
        \norm{\aV-\aVI^\Lfk}_{\W{1}{p}(T_h^\Lfk,(u_h^\Lfk)^{-1}T\Mcl)}
        \leq C h^{\frac dp-1}\Hsmdis{1}{p}{\refT}{\hatvec{V}}
        \leq C\Smdis{1}{p}{T_h^\Lfk}{\aV}.
    \end{equation*}
    The triangle inequality and $\norm{\aV}_{\W{1}{p}}\leq\Smdis{1}{p}{T_h^\Lfk}{\aV}$ prove~\eqref{eq:vectorFieldInterpolationSobolevBound}.
\end{proof}

%The scaling and interpolation estimates above relate a smooth function to its interpolant and trace powers of $h$ back to the reference element. The discrete minimizer is only controlled in $H^{1}$, but the analysis below also needs higher integrability exponents of its derivatives. Inverse estimates provide them.
In addition to interpolation and stability estimates, we have the following inverse estimates for the discrete functions.

\begin{lemma}[Inverse estimates]
    \label{lem:inverseEstimates}
    Let $1 \leq p_2 \leq p_1 < \infty$ and $v_h \in \disSpace(\disDomain, \Mcl)$ with $v_h(T_h) \subset B_\rho(q_T)$, $q_T\in\Mcl$, for all $T_h \in \Tcl_{h,\aOrder}$. Then
    \begin{equation*}
        \hsmdis{1}{p_1}{\disDomain}{v_h} \leq C h^{-d\lrkl{\frac 1 {p_2} - \frac 1 {p_1}}}\hsmdis{1}{p_2}{\disDomain}{v_h}.
    \end{equation*}
    %
    % The constant $C$ depends only on $p_1$, $p_2$, $d$, $m$, $\Mcl$, $\rho_0$, $\aOrder$, $C_A$,
    % $c_A$, $\metricDomain$ and $\max_i \norm{\Phi_i}_{C^{\aOrder+1}(\Omega_i)}$. It is independent
    % of $h$, $T_h$ and $v_h$.
    The constant $C$ is independent of $h$ and $v_h$.
\end{lemma}
\begin{proof}
    On $\refT$ we apply \citet[Proposition 2.13]{Hardering2015Thesis}. Its radius condition holds after decreasing $\rho_0$, as in~\cref{rem:admissibility}. Rescaling with~\crefdefpart{lem:referenceElementScaling}{enum:scalingMaps} and~\crefdefpart{lem:surfaceParameterEquivalence}{enum:equivalenceMaps} gives the elementwise estimate, and summing over all elements with the embedding $\ell^{p_2} \hookrightarrow \ell^{p_1}$ for $p_2 \leq p_1$ gives the global result.
\end{proof}

As differences of two discrete functions $v_h$ and $w_h$ are not discrete vector fields in the sense of \cref{def:discreteTestVectorFields}, we need to discuss inverse estimates for vector fields $\log_{v_h} w_h$ and its derivatives separately.

\begin{lemma}[Inverse estimates for logarithms]
	\label{lem:logarithmInverseEstimates}
	% $C$ depends on $q$, $d$, $m$, $\Mcl$, $\rho_0$, $\aOrder$, $C_A$, $c_A$, $\metricDomain$ and
	% $\max_i \norm{\Phi_i}_{C^{\max\{2,\aOrder+1\}}(\Omega_i)}$.
	Let $T_h \in \Tcl_{h,\aOrder}$, let $1 \leq q < \infty$, and let $v_h, w_h \in \Pbb_m(T_h, \Mcl)$ with $v_h(T_h), w_h(T_h) \subset B_\rho(q_T)$ for some $q_T\in\Mcl$ and $\rho \leq \rho_0/2$, cf.~\cref{rem:admissibility}. Then there exist constants $C$, independent of $h$, $T_h$, $v_h$, $w_h$ and $\rho$, such that
	\begin{align}
		\norm{\log_{v_h} w_h}_{L^\infty(T_h, v_h^{-1}T\Mcl)} &\leq C h^{-\frac d q} \norm{\log_{v_h} w_h}_{L^q(T_h, v_h^{-1}T\Mcl)}, \label{eq:logarithmInverseEstimateSupremum}\\
        \abs{\log_{v_h} w_h}_{\W{2}{2}(T_h, v_h^{-1}T\Mcl)} &\leq C \lrkl{\smdis{2}{2}{T_h}{v_h} + \hsmdis{1}{4}{T_h}{w_h}^{2}} \notag \\
        &\phantom{\leq}+ C h^{-1}(\smdis{2}{2}{T_h}{v_h}^2 +1)  \norm{\log_{v_h} w_h}_{\W{1}{2}(T_h, v_h^{-1}T\Mcl)} \notag\\
        &\phantom{\leq}+ C h^{-2-\frac{d}{3}} \norm{\log_{v_h} w_h}_{\W{1}{2}(T_h, v_h^{-1}T\Mcl)}^3. \label{eq:logarithmInverseEstimateSecondOrder}
	\end{align}
	The same estimates hold on $T_h^\Lfk$ for $v_h^\Lfk$ and $w_h^\Lfk$.
\end{lemma}
\begin{proof}
	Set $\lcl v_h \colonequals v_h \circ \disChart$, $\lcl w_h \colonequals w_h \circ \disChart$ and $\lcl{\aW} \colonequals \log_{\lcl v_h} \lcl w_h = \lrkl{\log_{v_h} w_h} \circ \disChart$ on $\lcl T$. Since $\hF_{\lcl T}$ is affine and scales with $h$, the flat element $\lcl T$ with $\lcl v_h, \lcl w_h \in \Pbb_m(\lcl T, \Mcl)$ is the setting of \citet[Lemma 3.26]{Hardering2018L2DiscretizationExtended}. With $D_{1,2}(\lcl v_h, \lcl w_h) = \norm{\nab \lcl{\aW}}_{L^2}$ and $d_{L^2}(\lcl v_h, \lcl w_h) = \norm{\lcl{\aW}}_{L^2}$ that lemma gives
	\begin{equation*}
		\norm{\nab^2 \lcl{\aW}}_{L^2(\lcl T)} \leq C \hsmdis{2}{2}{\lcl T}{\lcl v_h} + C \hsmdis{1}{4}{\lcl T}{\lcl w_h}^{2} + C h^{-1} \norm{\nab \lcl{\aW}}_{L^2(\lcl T)} + C \rho^2_h h^{-2} \norm{\lcl{\aW}}_{L^2(\lcl T)},
	\end{equation*}
	where
	\begin{equation*}
	    \rho_h= \max \{ \mathrm{diam} (\lcl v_h (\lcl T)),\mathrm{diam}(\lcl w_h(\lcl T)), d_{\infty}(\lcl v_h,\lcl w_h)\}.
	\end{equation*}
	Applying \citet[Lemma 3.24]{Hardering2018L2DiscretizationExtended} on $\lcl T$ gives~\eqref{eq:logarithmInverseEstimateSupremum} for $\lcl{\aW}$,
	and it transfers to $T_h$ and $T_h^\Lfk$, since the $L^\infty$-norms coincide and the $L^q$-norms are equivalent by~\eqref{eq:localEquivalenceVectorField}.
	This also implies
	 \begin{equation*}
	 	d_{\infty}(\lcl v_h,\lcl w_h)\leq C h^{-\frac{d}{6}}d_{L^6}(\lcl v_h,\lcl w_h) \leq C h^{-\frac{d}{6}}\norm{\lcl{\aW}}_{W^{1,2}}
	 \end{equation*}
	 by the Sobolev embedding theorem. This theorem also implies
	\begin{equation*}
		\mathrm{diam} (\lcl v_h (\lcl T)) \leq C  \smdis{2}{2}{\lcl T}{\lcl v_h}h^{\frac{1}{2}},
	\end{equation*}
	and by triangle inequality
	\begin{equation*}
	    \rho_h \leq \mathrm{diam} (\lcl v_h (\lcl T)) + 2 d_{\infty}(\lcl v_h,\lcl w_h) \leq C \smdis{2}{2}{\lcl T}{\lcl v_h}h^{\frac{1}{2}} + C h^{-\frac{d}{6}}\norm{\lcl{\aW}}_{W^{1,2}}.
	\end{equation*}
	Thus, we obtain
	\begin{align*}
		\norm{\nab^2 \lcl{\aW}}_{L^2(\lcl T)}
		& \leq C \hsmdis{2}{2}{\lcl T}{\lcl v_h} + C \hsmdis{1}{4}{\lcl T}{\lcl w_h}^{2} + C h^{-1} (1+ \smdis{2}{2}{\lcl T}{\lcl v_h}^2) \norm{\lcl{\aW}}_{W^{1,2}} + C h^{-2-\frac{d}{3}}\norm{\lcl{\aW}}_{W^{1,2}}^3.
	\end{align*}
	It remains to compare $\lcl T$ with $T_h$. The $\W{2}{p}$-norm equivalence of~\crefdefpart{lem:surfaceParameterEquivalence}{enum:equivalenceFields} gives
	\begin{equation*}
		\abs{\log_{v_h} w_h}_{\W{2}{2}(T_h)} \leq C \lrkl{\norm{\nab^2 \lcl{\aW}}_{L^2(\lcl T)} + \norm{\lcl{\aW}}_{\W{1}{2}(\lcl T)}},
	\end{equation*}
	and~\eqref{eq:localEquivalenceVectorField} bounds $\norm{\lcl{\aW}}_{\W{1}{2}(\lcl T)}$ by $C \norm{\log_{v_h} w_h}_{\W{1}{2}(T_h)}$, which is absorbed into the $h^{-1}$-term as $h \leq 1$. Further,~\crefdefpart{lem:surfaceParameterEquivalence}{enum:equivalenceMaps} yields $\smdis{2}{2}{\lcl T}{\lcl v_h} \leq C \smdis{2}{2}{T_h}{v_h}$ and $\hsmdis{1}{4}{\lcl T}{\lcl w_h} \leq C \hsmdis{1}{4}{T_h}{w_h}$, both applied element by element. This proves~\eqref{eq:logarithmInverseEstimateSecondOrder}.

	For $T_h^\Lfk$ the same argument applies with $\Phi$ in place of $\disChart$. We use \cref{lem:flatCurvedEquivalence} instead of \crefdefpart{lem:surfaceParameterEquivalence}{enum:equivalenceMaps}, since $\log_{v_h^\Lfk} w_h^\Lfk \circ \Phi = \lcl{\aW}$.
\end{proof}

\begin{remark}[Other geometric finite elements]
    The surface construction also applies to geometric finite elements, in the sense of \citet{HarderingSander2020Geometric}. Their flat-domain estimates can be transferred to the curved mesh by the same parametrizations and scaling arguments. For projection-based elements, approximation estimates for maps and test fields are given by \citet{GrohsEtAl2019ProjectionBased}. We expect the subsequent error analysis to extend to these methods. This requires their flat-domain interpolation, stability and inverse estimates to hold uniformly under the stated admissibility, boundary compatibility and energy assumptions. In that case, the domain lifting and geometric consistency arguments give the same surface contributions to the error bounds.
\end{remark}

\section{Discretization of the problem and error estimates}
% ------------------------------------------------------------

To compute a numerical solution of \eqref{eq:continuousMinimizationProblem}, we triangulate the domain and seek the solution in the set $\disSpace$ defined above. The error analysis requires some assumptions on the energy. We first define variations of the energies.

\begin{definition}[Variations of the energy]
    \label{def:energyFunctionals}
    Let $\conEnergy\colon H^{1}(\conDomain, \Mcl) \to \R$ and $\disEnergy\colon H^1(\disDomain, \Mcl) \to \R$ be energy functionals that are twice continuously differentiable along geodesic homotopies. We define the first and second variation along geodesic homotopies by
    \begin{align*}
        \delta \conEnergy(v) (\aV) &\colonequals \restr*{\dt}{t = 0} \conEnergy \lrkl{\exp_v (t\aV)},\\
        \delta^2 \conEnergy(v) (\aV, \aW) &\colonequals \restr*{\ddvv r s}{(r,s) = (0,0)} \conEnergy \lrkl{\exp_v(s\aV+r\aW)},
    \end{align*}
    for $v \in H^{1} \cap C(\conDomain, \Mcl)$ and $\aV,\aW \in H_0^{1}\cap L^\infty(\conDomain, v^{-1}T\Mcl)$. For a field $\vec{Z}\in H_0^1\cap C(\conDomain,v^{-1}T\Mcl)$, let $\gamma(t)=\exp_v(t\vec{Z})$ and let $\Pi_\gamma(t)$ denote pointwise parallel transport from $v$ to $\gamma(t)$. When the derivative exists, define the third variation by
    \begin{equation*}
        \delta^3\conEnergy(v)(\aV,\aW,\vec{Z})
        \colonequals \left.\frac{\mathrm d}{\mathrm dt}
        \delta^2\conEnergy(\gamma(t))(\Pi_\gamma(t)\aV,\Pi_\gamma(t)\aW)\right|_{t=0}.
    \end{equation*}
    The variations of $\disEnergy$ are defined analogously on $\disDomain$.
\end{definition}

Following the ellipticity framework of \citet{GrohsHarderingSander2015Optimal}, we formulate $H^1$-ellipticity along geodesic homotopies for energies on $\conDomain$.

\begin{definition}[Ellipticity along geodesic homotopies]
    \label{def:ellipticity}
    Let $J\colon H^{1}(\conDomain, \Mcl) \to \R$ be twice continuously differentiable along geodesic homotopies, let $u \in H^{1} \cap C(\conDomain, \Mcl)$, and let $N(u)$ be a set of maps $w \in H^{1} \cap C(\conDomain, \Mcl)$ with $d_\Mcl(u(x),w(x))<\inj_\Mcl(u(x))$ for all $x\in\conDomain$. For $w \in N(u)$ let $\gamma_w$ be the geodesic homotopy connecting $u$ and $w$. We say that $J$ is
    \begin{enumerate}
        \item
        \label{enum:coercive}
        $H^{1}$-strongly convex along geodesic homotopies from $u$ to $N(u)$, if there is a constant $\lambda > 0$ such that for all $w \in N(u)$, $t \in [0,1]$ and $\aV \in H^{1}_{0} \cap L^\infty(\conDomain, \gamma_w(t)^{-1}T\Mcl)$ we have
        \begin{equation*}
            \lambda \norm{\aV}^2_{H^{1}(\conDomain, \gamma_w(t)^{-1}T\Mcl)} \leq \delta^2 J(\gamma_w(t))(\aV, \aV),
        \end{equation*}

        \item
        \label{enum:bounded}
        $H^{1}$-bounded along geodesic homotopies from $u$ to $N(u)$, if there is a constant $\Lambda > 0$ such that for all $w \in N(u)$, $t \in [0,1]$ and $\aV, \aW \in H^{1}_{0} \cap L^\infty(\conDomain, \gamma_w(t)^{-1}T\Mcl)$ we have
        \begin{equation*}
            \abs{\delta^2 J(\gamma_w(t))(\aV, \aW)} \leq \Lambda \norm{\aV}_{H^{1}(\conDomain, \gamma_w(t)^{-1}T\Mcl)} \norm{\aW}_{H^{1}(\conDomain, \gamma_w(t)^{-1}T\Mcl)},
        \end{equation*}

        \item $H^{1}$-elliptic along geodesic homotopies from $u$ to $N(u)$, if~\eqref{enum:coercive} and~\eqref{enum:bounded} hold.
    \end{enumerate}
    Ellipticity of a discrete energy $\disEnergy$ along geodesic homotopies in $H^{1}(\disDomain, \Mcl)$ is defined analogously.
\end{definition}

To apply the Poincar\'e inequality, to keep the comparison paths admissible and to obtain a zero trace of $\log_u u_h^\Lfk$, we impose the following assumption on the boundary data.

\begin{condition}[Exactly interpolated boundary data]
    \label{con:boundaryTrace}
    Let $\phi \in H^1\cap C(\conDomain, \Mcl)$ such that $\conInterp{\lOrder}{h} \phi= \phi$ on $\partial\conDomain$ for all sufficiently small $h$.
\end{condition}

We further restrict comparison maps to a neighborhood of a fixed solution $u\in\conSpace\cap\W{1}{4}(\conDomain,\Mcl)$ as follows. Fix $0<L_0<\inj(\Mcl)$ and let $0<L\leq L_0$. We set
\begin{equation*}
    \conBallSpace \colonequals \conSpace \cap \{v\in \W{1}{4}_K\;\mid\; d_{L^{\infty}}(u,v)\leq L\}.
\end{equation*}
The corresponding discrete neighborhood is
\begin{equation*}
    \disBallSpace \colonequals \{v_h\in\disSpaceBdd\;\mid\; v_h^\Lfk\in\conBallSpace\},
\end{equation*}
where $\phi_h \colonequals \disInterp{\lOrder}{h} \phi$ is the interpolated boundary data on $\disDomain$, which satisfies $\phi_h^\Lfk = \phi$ on $\partial \conDomain$ under~\cref{con:boundaryTrace}.

For continuous maps, equal traces give pointwise equality on the boundary.
Thus every lifted map in $\disBallSpace$ has the boundary values of $u$.
Since its uniform distance from $u$ is at most $L<\inj(\Mcl)$, the
shortest-geodesic homotopy fixes the boundary. Consequently all maps in
this neighborhood belong to the relative homotopy class of $u$, whether
or not a homotopy constraint is imposed on the full admissible space.
We assume that $\disEnergy$ attains its minimum on $\disBallSpace$ for
the mesh sizes under consideration. The estimates below concern such
restricted minimizers. They do not assert convergence of arbitrary
local discrete minimizers. Stationarity of $u$ and ellipticity along
the comparison paths suffice on the continuous side, without global
minimality over $\conSpace$.

\begin{remark}[Bounds along geodesic homotopies]
    \label{rem:homotopyBounds}
    % The homotopy bound $C_\gamma$ depends on $\Mcl$ and $L_0$.
    Let $\gamma$ be the geodesic homotopy from $u$ to $w\in\conBallSpace$. It fixes the boundary. The chain rule and the uniform bounds for geodesic interpolation at distances at most $L_0$ give $\hsmdis{1}{4}{\conDomain}{\gamma(t)}\leq C_\gamma K$ uniformly in $t$, with a constant $C_\gamma\geq1$ uniform in $w$. Thus $\gamma(t)\in\W{1}{4}_{C_\gamma K,\phi}$. We use this bound in the assumptions on the energy variations along the homotopy.
\end{remark}

The following lemma extends the proof of the C\'ea-type estimate of \citet[Theorem 3.3]{GrohsHarderingSander2015Optimal} to account for the domain approximation. The method is nonconforming through the energy, since $\disEnergy$ is evaluated on $\disDomain$ instead of $\conDomain$. As in Strang's first lemma, this adds to the C\'ea-type approximation term two consistency terms comparing the first variations of $\disEnergy$ and $\conEnergy$ along geodesic homotopies.

\begin{lemma}[General Strang lemma]
    \label{lem:generalStrang}
    {Let $\phi$ satisfy~\cref{con:boundaryTrace}.} Let $u\in\conSpace\cap\W{1}{4}(\conDomain,\Mcl)$ be stationary for $\conEnergy$ under continuous $H^1$ geodesic variations with fixed boundary values.
    For $K>\hsmdis{1}{4}{\conDomain}{u}$ and $L$ as above with $KL\abs{\Rm}_\infty\leq1$, let $\W{1}{4}_K$, $\conBallSpace$ and $\disBallSpace$ be defined as above, and let $\conEnergy$ be elliptic along geodesic homotopies from $u$ to $\conBallSpace$.
    Consider $u_h \in \disBallSpace$ such that
    \begin{equation*}
        u_h = \argmin {v_h \in \disBallSpace} \disEnergy(v_h).
    \end{equation*}
    Then, for any $v_h\in \disBallSpace$, and lifts $u_h^\Lfk$ and $v_h^\Lfk$, one has
    \begin{align*}
        \lambda D_{1,2}^2(u,u_h^\Lfk)
        \leq C \Big(\, \Lambda\, D_{1,2}^2(u,v_h^\Lfk)
            &+ \intvv 0 1 {\left|\delta\disEnergy(\gamma_{u_h^\Lfk}^{-\Lfk}(t))(\dot{\gamma}_{u_h^\Lfk}^{-\Lfk}(t)) - \delta\conEnergy(\gamma_{u_h^\Lfk}(t))(\dot{\gamma}_{u_h^\Lfk}(t)) \right|} t \\
            &+ \intvv 0 1 {\left|\delta\disEnergy(\gamma_{v_h^\Lfk}^{-\Lfk}(t))(\dot{\gamma}_{v_h^\Lfk}^{-\Lfk}(t)) - \delta\conEnergy(\gamma_{v_h^\Lfk}(t))(\dot{\gamma}_{v_h^\Lfk}(t)) \right|} t\Big)
    \end{align*}
    %
    % The constant $C$ depends only on $\conDomain$, $\Mcl$ and $L_0$.
    with a constant $C$ independent of $h$, $u_h$ and $v_h$, where $\gamma_{w_h^\Lfk}$ denotes the geodesic homotopy connecting $u$ and a $w_h^\Lfk\in (\disBallSpace)^{\Lfk}$.
\end{lemma}
\begin{proof}
    For any $w_h^\Lfk \in \conBallSpace$, define $f_{w_h^\Lfk}(t) \colonequals \conEnergy(\gamma_{w_h^\Lfk}(t))$. Since $f^\prime_{w_h^\Lfk} (0) = 0$, we have
    \begin{equation*}
        \conEnergy(w_h^\Lfk) - \conEnergy(u) = \intvv 0 1 {f^\prime_{w_h^\Lfk} (t)} t - \intvv 0 1 {f^\prime_{w_h^\Lfk} (0)} t = \intvv 0 1 {(1-t)f^{\prime\prime}_{w_h^\Lfk} (t)} t.
    \end{equation*}
    As $\conEnergy{}$ is elliptic along geodesic homotopies from $u$ to $\conBallSpace$,
 %   we can bound the second variation,
    %
 %   \begin{equation*}
 %       \lambda \intvv 0 1 {(1-t)\norm{\dot \gamma_{w_h^\Lfk}(t)}^2_{H^1(\conDomain, \gamma^{-1}T\Mcl)}} t \leq \conEnergy(w_h^\Lfk) - \conEnergy(u) \leq \Lambda \intvv 0 1 {(1-t)\norm{\dot \gamma_{w_h^\Lfk}(t)}^2_{H^1(\conDomain, \gamma^{-1}T\Mcl)}} t,
 %   \end{equation*}
    %
  %  Thus, with
    we can estimate the energy difference using~\cref{lem:uniformity} and \cref{lem:poincareInequality} of $u$ and any $w_h^\Lfk\in \conBallSpace$ from above and below by
    \begin{equation*}
        \frac \lambda C D_{1,2}^2(u,w_h^\Lfk) \leq \conEnergy(w_h^\Lfk) - \conEnergy(u) \leq C \Lambda D_{1,2}^2(u,w_h^\Lfk),
    \end{equation*}
    with a constant $C=C(\conDomain,\Mcl,L_0)$.

    Using that $\disEnergy(u_h) \leq \disEnergy(v_h)$ for all $v_h\in\disBallSpace$, we estimate
    \begin{align*}
        \frac{\lambda}{C} D_{1,2}^2(u, u_h^\Lfk)
    %        &\leq \conEnergy(u_h^\Lfk) - \conEnergy(u) + \disEnergy(u_h) - \disEnergy(u_h) \notag \\
            &\leq \disEnergy(v_h) - \conEnergy(u) - \disEnergy(u_h) + \conEnergy(u_h^\Lfk) \notag \\
            &= \conEnergy(v_h^\Lfk) - \conEnergy(u) + \disEnergy(v_h) - \conEnergy(v_h^\Lfk) - \disEnergy(u_h) + \conEnergy(u_h^\Lfk) \notag \\
            &\leq C\Lambda D_{1,2}^2(u, v_h^\Lfk) +
                \big(\disEnergy(v_h) - \conEnergy(v_h^\Lfk)\big) -
                \big(\disEnergy(u_h) - \conEnergy(u_h^\Lfk)\big). %\label{eq:strangEstimateFirstStep}
    \end{align*}
    By adding and substracting $\disEnergy(u^{-\Lfk}) - \conEnergy(u)$, and using the fundamental theorem of calculus, we obtain the assertion.
    % Adding another zero, we write
    % %
    % \begin{align}
    %     \big(\disEnergy(v_h) - \conEnergy(v_h^\Lfk)\big) &- \big(\disEnergy(u_h) - \conEnergy(u_h^\Lfk)\big) \notag \\
    %     &= \big(\disEnergy(v_h) - \conEnergy(v_h^\Lfk)\big)
    %      - \big(\disEnergy(u^{-\Lfk}) - \conEnergy(u)\big) \notag \\
    %     &\quad + \big(\disEnergy(u^{-\Lfk}) - \conEnergy(u)\big)
    %      - \big(\disEnergy(u_h) - \conEnergy(u_h^\Lfk)\big)\label{eq:energyDifferencesDecomposition}
    % \end{align}
    % %
    % By the fundamental theorem of calculus, it follows for $w_h=u_h$ or $w_h=v_h$
    % %
    % \begin{align*}
    %     \big(\disEnergy(w_h) - \conEnergy(w_h^\Lfk)\big) &- \big(\disEnergy(u^{-\Lfk}) -  \conEnergy(u)\big) \\
    %     &= \intvv 0 1 {\dt\left(\disEnergy(\gamma_{w_h^\Lfk}^{-\Lfk}(t)) - \conEnergy(\gamma_{w_h^\Lfk}(t))\right)} t \\
    %     &\leq \intvv 0 1 {\left|\delta\disEnergy(\gamma_{w_h^\Lfk}^{-\Lfk}(t))(\dot\gamma_{w_h^\Lfk}^{-\Lfk}(t)) - \delta\conEnergy(\gamma_{w_h^\Lfk}(t))(\dot{\gamma}_{w_h^\Lfk}(t)) \right|} t.
    % \end{align*}
    % %
    % Combining this with~\eqref{eq:strangEstimateFirstStep} and~\eqref{eq:energyDifferencesDecomposition} gives the assertion.
\end{proof}

When we apply the Strang lemma, we bound the first term on the right-hand side by choosing $v_h^\Lfk$ as an approximation of $u$. The other terms are geometric errors, and their estimates depend on the particular form of the energy and its approximation. We state them as conditions, which we verify for the harmonic energy in~\cref{lem:harmonicGeometricEstimates}.

\begin{condition}[Geometric estimates on the variation]
    \label{con:geometricVariationEstimates}
    Let $\conEnergy$ and $\disEnergy$ be energy functionals as in~\cref{def:energyFunctionals}. Assume the following estimates along the geodesic homotopies from $u$ to $\conBallSpace$, including their endpoints. For $v\in\conSpace\cap C(\conDomain,\Mcl)$ and $\aV \in H_0^{1}\cap L^\infty(\conDomain, v^{-1}T\Mcl)$ one has
    \begin{equation}
        \label{eq:firstVariationEstimateH1}
        \abs{\delta \conEnergy(v)(\aV) - \delta \disEnergy (v^{-\Lfk}) (\aV^{-\Lfk})} \leq C_{\mathrm{geo},1} h^{\aOrder}\norm{\aV}_{H^{1}(\conDomain, v^{-1}T\Mcl)}\, \hsmdis{1}{2}{\conDomain}{v}.
    \end{equation}
    Moreover, for $v \in H^{2}_{\phi}(\conDomain, \Mcl)$ and $\aV \in H_0^1\cap H^{2}(\conDomain, v^{-1}T\Mcl)$ one has
    \begin{equation}
        \label{eq:firstVariationEstimateH2}
        \abs{\delta \conEnergy(v)(\aV) - \delta \disEnergy (v^{-\Lfk}) (\aV^{-\Lfk})} \leq C_{\mathrm{geo},2} h^{\aOrder + 1} \norm{\aV}_{H^{2}(\conDomain, v^{-1}T\Mcl)}\smdis{2}{2}{\conDomain}{v},
    \end{equation}
    Finally, for $v \in \W{1}{4}_{K,\phi}$ and $\aV, \aW \in  H_0^{1}\cap L^\infty(\conDomain, v^{-1}T\Mcl)$ we get
    \begin{equation}
        \label{eq:secondVariationEstimate}
        \abs{\delta^2 \conEnergy(v)(\aV, \aW) - \delta^2 \disEnergy (v^{-\Lfk}) (\aV^{-\Lfk}, \aW^{-\Lfk})} \leq C_{\mathrm{geo},3} h^{\aOrder} \norm{\aV}_{H^{1}(\conDomain, v^{-1}T\Mcl)} \norm{\aW}_{H^{1}(\conDomain, v^{-1}T\Mcl)},
    \end{equation}
    The three estimates have respective bounds $C_{\mathrm{geo},1}$, $C_{\mathrm{geo},2}$ and $C_{\mathrm{geo},3}$, each uniform in $h$, $v$, $\aV$ and $\aW$.
\end{condition}

Only the first estimate~\eqref{eq:firstVariationEstimateH1} is needed for the $H^1$-estimate in~\cref{thm:errorEstimateH1,lem:localDiscreteMinimizer}, while~\eqref{eq:firstVariationEstimateH2} and~\eqref{eq:secondVariationEstimate} are used for the $L^2$-estimate in~\cref{thm:errorEstimateL2}.

\subsection{Estimate on the \texorpdfstring{$H^{1}$}{H1}-distance error}
% ....................................................

We first estimate the error in the $H^{1}$-distance $D_{1,2}$. \citet{GrohsHarderingSander2015Optimal} proved this estimate in a conforming setting. The following theorem, one of the two main results of this paper, extends it to a discretized domain.

\begin{theorem}[First-order error estimate]
    \label{thm:errorEstimateH1}
    Let $\phi$ satisfy~\cref{con:boundaryTrace}, let $\lOrder\geq1$, and let $u\in\conSpace\cap H^{\lOrder+1}(\conDomain,\Mcl)$ be stationary for $\conEnergy$ under continuous $H^1$ geodesic variations with fixed boundary values. Choose $h_*>0$ sufficiently small that the interpolants $u_I \colonequals \conInterp{\lOrder}{h} u$ are well defined for $0<h\leq h_*$.
    For the fixed $L_0$ above, choose $K$ and $L$ such that
    \begin{equation}
        \label{eq:uniformKBound}
        K>\max\set{\hsmdis{1}{4}{\conDomain}{u},\ \sup_{0<h\leq h_*}\hsmdis{1}{4}{\conDomain}{u_I}},
        \qquad 0<L\leq L_0,
        \qquad KL\abs{\Rm}_\infty\leq1.
    \end{equation}
    %
    % The threshold $h_0$ for the admissibility of $u_I^{-\Lfk}$ depends on $u$, $K$, $L$ and $h_*$.
    Let $\conEnergy$ be elliptic along geodesic homotopies from $u$ to $\conBallSpace$, and let $\conEnergy$ and $\disEnergy$ satisfy~\eqref{eq:firstVariationEstimateH1}. Then there is $0<h_0\leq h_*$ such that $u_I^{-\Lfk}\in\disBallSpace$ for all $h\leq h_0$. For any minimizer
    \begin{equation*}
        u_h=\argmin{v_h\in\disBallSpace}\disEnergy(v_h),
    \end{equation*}
    there is a constant $C$ such that
    \begin{equation}
        \label{eq:errorEstimateH1}
        D_{1,2}(u,u_h^\Lfk) \leq Ch^{\min\{\lOrder, \aOrder\}}\lrkl{\smdis{\lOrder+1}{2}{\conDomain}{u} + 1}.
    \end{equation}
    For a fixed $C^2$ isometric embedding $\jmath\colon\Mcl\hookrightarrow\R^Q$, we have
    \begin{equation*}
        \norm{\jmath\circ u-\jmath\circ u_h^\Lfk}_{H^1(\conDomain,\R^Q)}
        \leq C_{\jmath}(u) h^{\min\{\lOrder, \aOrder\}}.
    \end{equation*}
    %
    % Both $C$ and $C_{\jmath}(u)$ may depend on $K$, $\lambda$,
    % $\Lambda$, $C_{\mathrm{geo},1}$, $L_0$, $\conDomain$, $\Mcl$, $d$, $\lOrder$, $\rho_0$, $C_A$,
    % $c_A$, $\metricDomain$ and $\max_i \norm{\Phi_i}_{C^{\lOrder+1}(\Omega_i)}$.
    % The constant $C_{\jmath}(u)$ may additionally depend on $u$ and on the bound for the second
    % fundamental form of $\jmath$ within distance $L_0$ of $u(\conDomain)$.
    The constants $C$ and $C_{\jmath}(u)$ are independent of $h$, and $C_{\jmath}(u)$ may depend on $u$.
\end{theorem}
\begin{proof}
    Since $\lOrder\geq1$ and $d\leq3$, the Sobolev embedding theorem \citep[\S 5.6.3]{Evans2010Partial} gives $u\in\W{1}{4}(\conDomain,\Mcl)$. After decreasing $h_*$ if necessary,~\eqref{eq:continuousInterpolationStability} with $k=1$, $p=4$ gives
    \begin{equation*}
        \sup_{0<h\leq h_*}\hsmdis{1}{4}{\conDomain}{u_I}
        \leq C\smdis{1}{4}{\conDomain}{u}<\infty.
    \end{equation*}
    By uniform continuity of $u$, $\varrho_h\colonequals\max_{T_h\in\Tcl_{h,\aOrder}} \operatorname{diam}(u(T_h))\longrightarrow0$.
    %
    % \begin{equation*}
    %     \varrho_h\colonequals\max_{T_h\in\Tcl_{h,\aOrder}}\max_{x,y\in T_h^\Lfk}d(u(x),u(y))\longrightarrow0,
    % \end{equation*}
    %
    Thus, by definition $d_{L^\infty}(u,u_I)\leq C\varrho_h<L$ for $h$ sufficiently small \citep[cf.][Lemma 2.3]{Hardering2015Thesis}.
    Boundary interpolation and~\cref{con:boundaryTrace} give $u_I=\phi_h^\Lfk=\phi=u$ on $\partial\conDomain$. The geodesic homotopy between $u$ and $u_I$ therefore fixes the boundary, and the boundary equality implies $u_I^{-\Lfk}\in\disSpaceBdd$. Together with~\eqref{eq:uniformKBound}, this proves $u_I^{-\Lfk}\in\disBallSpace$ for $h\leq h_0$.

    Let $\gamma_1$ and $\gamma_2$ be the geodesic homotopies from $u$ to $u_h^\Lfk$ and $u_I$, respectively. Applying~\cref{lem:generalStrang} with $v_h=u_I^{-\Lfk}$ gives
    \begin{align}
        \lambda D_{1,2}^2(u,u_h^\Lfk) \leq C \Big(\, \Lambda\, D_{1,2}^2(u,u_I)
        &+ \intvv 0 1 {\left|\delta\disEnergy(\gamma_1^{-\Lfk}(t))(\dot{\gamma}_1^{-\Lfk}(t)) - \delta\conEnergy(\gamma_1(t))(\dot{\gamma}_1(t)) \right|} t \notag \\
        &+ \intvv 0 1 {\left|\delta\disEnergy(\gamma_2^{-\Lfk}(t))(\dot{\gamma}_2^{-\Lfk}(t)) - \delta\conEnergy(\gamma_2(t))(\dot{\gamma}_2(t)) \right|} t\Big). \label{eq:strangEstimateInterpolant}
    \end{align}
    Using~\eqref{eq:firstVariationEstimateH1} from~\cref{con:geometricVariationEstimates} and \cref{lem:uniformity}, applied to the parallel vector fields $\dot \gamma_i$ along $\gamma_i$, the Poincar\'e inequality for $\dot \gamma_i(0)$, and $\hsmdis{1}{2}{\conDomain}{\gamma_i(t)} \leq C \hsmdis{1}{4}{\conDomain}{\gamma_i(t)} \leq C C_\gamma K$, cf.~\cref{rem:homotopyBounds}, we have
    \begin{align*}
        \MoveEqLeft[4]
        \intvv 0 1 {\left|\delta\disEnergy(\gamma_1^{-\Lfk})(\dot{\gamma}_1^{-\Lfk}) - \delta\conEnergy(\gamma_1)(\dot{\gamma}_1) \right|} t + \intvv 0 1 {\left|\delta\disEnergy(\gamma_2^{-\Lfk})(\dot{\gamma}_2^{-\Lfk}) - \delta\conEnergy(\gamma_2)(\dot{\gamma}_2) \right|} t \\
        &\leq C h^\aOrder \Big(\intvv 0 1 {\hsmdis{1}{2}{\conDomain}{\gamma_1} \norm{\dot \gamma_1}_{H^{1}(\conDomain, (\gamma_1)^{-1}T\Mcl)}} t + \intvv 0 1 {\hsmdis{1}{2}{\conDomain}{\gamma_2} \norm{\dot \gamma_2}_{H^{1}(\conDomain, (\gamma_2)^{-1}T\Mcl)}} t\Big) \\
        &\leq Ch^{\aOrder}\lrkl{D_{1,2}(u,u_h^\Lfk) + D_{1,2}(u,u_I) },
    \end{align*}
    %
    % where $C$ depends on $K$.
    where $C$ is independent of $h$.
    Inserting this into~\eqref{eq:strangEstimateInterpolant} gives
    \begin{equation}
        \label{eq:squaredDistanceEstimate}
        D_{1,2}^2(u, u_h^\Lfk) \leq  C \lrkl{D_{1,2}^2(u,u_I) + Ch^{\aOrder} \lrkl{D_{1,2}(u,u_h^\Lfk) + D_{1,2}(u,u_I) }}.
    \end{equation}
    Applying Young's inequality to the two terms with factor $h^{\aOrder}$ in~\eqref{eq:squaredDistanceEstimate}, absorbing the term containing $D_{1,2}^2(u,u_h^\Lfk)$, and applying \eqref{eq:interpolationErrorH1} gives
    \begin{equation*}
    %    \label{eq:youngEstimate}
        D_{1,2}^2(u,u_h^\Lfk)\leq C\lrkl{D_{1,2}^2(u,u_I)+h^{2\aOrder}}\leq
         C\lrkl{h^{2\lOrder} \smdis{\lOrder+1}{2}{\conDomain}{u}^2+h^{2\aOrder}},
    \end{equation*}
    and hence~\eqref{eq:errorEstimateH1}.

    The comparison with the distance in an isometric embedding and a Sobolev inequality gives the embedded estimate
    \begin{equation*}
        \norm{\jmath\circ u-\jmath\circ u_h^\Lfk}_{H^1(\conDomain,\R^Q)}
        \leq C(\jmath,K, L_0) d_{W^{1,2}}(u,u_h^\Lfk).
    \end{equation*}
    %
    % The factor $C(\jmath,K,L_0)$ is controlled by $K$, $L_0$ and up to second covariant derivatives
    % of $\jmath$ on the $L$-neighborhood of $u(\conDomain)$.
    The Poincar\'e inequality and~\eqref{eq:errorEstimateH1} then give the final estimate.
\end{proof}

\cref{thm:errorEstimateH1} controls the error of a minimizer in $\disBallSpace$. For small $h$, this minimizer satisfies both neighborhood constraints strictly and is therefore a local minimizer in $\disSpaceBdd$, as in the conforming case \citep[Theorem 6.2]{GrohsHarderingSander2015Optimal}. We also bound $\smdis{2}{2}{\disDomain}{u_h}$ for the $L^2$-estimate, following \citet[Proposition 2.14]{Hardering2018L2Discretization}.

\begin{lemma}[Local minimality of the discrete minimizer]
    \label{lem:localDiscreteMinimizer}
    Let the assumptions of~\cref{thm:errorEstimateH1} hold, with $L\leq\rho_0/4$. For sufficiently small $h$, the minimizer $u_h$ of~\cref{thm:errorEstimateH1} is a local minimizer in $\disSpaceBdd$, since it satisfies
	\begin{equation*}
		\hsmdis{1}{4}{\conDomain}{u_h^\Lfk} < K \quad \text{and} \quad d_{L^\infty}(u,u_h^\Lfk)< L.
	\end{equation*}
	Moreover,
	\begin{equation}\label{eq:discreteSecondOrderBound}
		\smdis{2}{2}{\disDomain}{u_h} \leq K_2,
	\end{equation}
    %
	% where $K_2$ is independent of $h$ and depends only on $u$, $K$, $\lambda$, $\Lambda$,
	% $C_{\mathrm{geo},1}$, $L_0$, $\conDomain$, $\Mcl$, $d$, $\lOrder$, $\aOrder$, $\rho_0$, $C_A$,
	% $c_A$, the metric $\metricDomain$ and the chart bound $\max_i
	% \norm{\Phi_i}_{C^{\max\{\lOrder,\aOrder\}+1}(\Omega_i)}$.
	where $K_2$ is independent of $h$.
\end{lemma}
\begin{proof}
    First note that by~\cref{lem:triangleInequality} we have
    \begin{align*}
        \hsmdis{1}{4}{\conDomain}{u_h^\Lfk} &\leq \hsmdis{1}{4}{\conDomain}{u} + C D_{1,4}(u,u_h^\Lfk), &
        d_{L^\infty}(u,u_h^\Lfk) &\leq C D_{1,4}(u,u_h^\Lfk),
    \end{align*}
    where the second estimate follows by the Sobolev embedding and the Poincar\'e inequality.
    Since $K>\hsmdis{1}{4}{\conDomain}{u}$ and $L>0$, both strict inequalities follow for small $h$ once $D_{1,4}(u,u_h^\Lfk) \leq Ch^\delta$ for some $\delta >0$.

    Let $m\colonequals\min\{\lOrder,\aOrder\}$. By $L^p$-interpolation, Young's inequality and~\eqref{eq:errorEstimateH1},
    \begin{equation*}
        D_{1,4}(u,u_h^\Lfk)
        \leq Ch^\delta\lrkl{\smdis{\lOrder+1}{2}{\conDomain}{u}+1}
        +Ch^{(m-\delta)/3}\lrkl{\hsmdis{1}{6}{\conDomain}{u_h^\Lfk}+\hsmdis{1}{6}{\conDomain}{u}},
    \end{equation*}
    where we used the chain rule for the logarithm.

    For every $T_h$ we have $\operatorname{diam}(u_h(T_h)) \leq C K h^{1-d/4} < \rho_0/2$ for $h$ small enough. So, \cref{lem:inverseEstimates} and~\crefdefpart{lem:surfaceParameterEquivalence}{enum:equivalenceMaps} with $k=1$ give
    \begin{equation*}
        \hsmdis{1}{6}{\conDomain}{u_h^\Lfk} \leq C h^{d\lrkl{\frac 1 6 - \frac 1 4}} \hsmdis{1}{4}{\conDomain}{u_h^\Lfk} \leq C h^{-\frac{d}{12}} K.
    \end{equation*}
    The remaining term $\hsmdis{1}{6}{\conDomain}{u}$ is bounded by $H^2\hookrightarrow W^{1,6}$ for $d\leq3$. Choosing $\delta\colonequals (m-d/4)/4>0$ gives $D_{1,4}(u,u_h^\Lfk) \leq Ch^\delta$.
    %For each fixed $h$, geodesic interpolation depends smoothly on the admissible nodal values~\cite[Theorem 4.1]{Sander2015GeodesicHigherOrder}.
    %Hence these two quantities are continuous in the nodal values. The strict inequalities therefore hold throughout a neighborhood of $u_h$ in $\disSpaceBdd$, with its topology of nodal values. Every map in this neighborhood belongs to $\disBallSpace$, where $u_h$ minimizes $\disEnergy$. Thus $u_h$ is a local minimizer in $\disSpaceBdd$.

    Let $u_I = \conInterp{\lOrder}{h} u$ be the interpolant from~\cref{thm:errorEstimateH1}. Its definition gives $d_{L^\infty}(u,u_I)\leq C\varrho_h\to0$. Together with the above bound for $d_{L^\infty}(u,u_h^\Lfk)$, this gives $\varepsilon_h\colonequals d_{L^\infty}(u_I,u_h^\Lfk)\to0$.
	Let $\gamma$ be the geodesic homotopy connecting $u_I$ and $u_h^\Lfk$.
	Then, with $\hsmdis{2}{2}{\conDomain}{\cdot}$ and $\nab^2$ taken elementwise,
	\begin{align*}
		\hsmdis{2}{2}{\conDomain}{u_h^\Lfk} &\leq C \hsmdis{1}{4}{\conDomain}{u_h^\Lfk}^{2} + C \hsmdis{2}{2}{\conDomain}{u_I} + C \intvv 0 1 {\dt \norm{\nab^2 \gamma(t)}_{L^2(\conDomain, \gamma(t)^{-1}T\Mcl)}} t \\
		&\leq C K^{2} + C \hsmdis{2}{2}{\conDomain}{u_I} + C \intvv 0 1 { \norm{\nab^2 \dot \gamma}_{L^2(\conDomain, \gamma^{-1}T\Mcl)} +\varepsilon_h \hsmdis{1}{4}{\conDomain}{\gamma}^{2}} t.
	\end{align*}
	One has
	\begin{equation*}
		\hsmdis{1}{4}{\conDomain}{\gamma(t)}^{2} \leq C \max \set{\hsmdis{1}{4}{\conDomain}{u_h^\Lfk}^{2}, \hsmdis{1}{4}{\conDomain}{u_I}^{2}} \leq C K^2
	\end{equation*}
	by the chain rule, since $\varepsilon_h\leq L$ for sufficiently small $h$.
    The initial velocity has $\norm{\dot\gamma(0)}_{L^\infty}=\varepsilon_h$ and $\norm{\dot\gamma(0)}_{\W{1}{4}}\leq C(K+1)$ by the chain rule for $\log_{u_I} u_h^\Lfk$ and \citet[Proposition 1.19]{Hardering2018L2Discretization}. Applying~\eqref{eq:uniformitySecondOrderDescriptor} in the broken sense of~\cref{rem:brokenUniformity} to $\dot\gamma$ gives
    \begin{equation*}
        \intvv 0 1 {\norm{\nab^2\dot\gamma(t)}_{L^2}} t
        \leq C\norm{\nab^2\dot\gamma(0)}_{L^2(\conDomain,u_I^{-1}T\Mcl)}
        + C + C\varepsilon_h\lrkl{\hsmdis{2}{2}{\conDomain}{u_h^\Lfk}+\hsmdis{2}{2}{\conDomain}{u_I}}.
    \end{equation*}
	For sufficiently small $h$ we can absorb $C\varepsilon_h\hsmdis{2}{2}{\conDomain}{u_h^\Lfk}$ into the left-hand side to obtain
	\begin{equation*}
	    \hsmdis{2}{2}{\conDomain}{u_h^\Lfk} \leq C + C \hsmdis{2}{2}{\conDomain}{u_I} + C \abs{\nab^2 \log_{u_I} u_h^\Lfk}_{L^2(\conDomain, u_I^{-1}T\Mcl)}.
	\end{equation*}
    For small $h$, the images of $u_I$ and $u_h^\Lfk$ on each lifted element lie in a common ball of radius at most $\rho_0/2$, by their uniform convergence to $u$. Applying~\eqref{eq:logarithmInverseEstimateSecondOrder} elementwise and summing gives
    \begin{multline*}
        \hsmdis{2}{2}{\conDomain}{u_h^\Lfk} \leq C + C \smdis{2}{2}{\conDomain}{u_I} + C h^{-1}(\smdis{2}{2}{\conDomain}{u_I}^2 +1)  \norm{\log_{u_I} u_h^{\Lfk}}_{\W{1}{2}(\conDomain, u_I^{-1}T\Mcl)}\\
        + C h^{-2-\frac{d}{3}} \norm{\log_{u_I} u_h^{\Lfk}}_{\W{1}{2}(\conDomain, u_I^{-1}T\Mcl)}^3.
    \end{multline*}

    The Poincar\'e inequality and the quasi-triangle inequality of $D_{1,2}$ on $H_{K,L;\phi}(u)$ \citep[cf.][Proposition 1.27]{Hardering2018L2DiscretizationExtended} give, together with~\eqref{eq:errorEstimateH1} and~\eqref{eq:interpolationErrorH1},
    \begin{align*}
        \norm{\log_{u_I} u_h^{\Lfk}}_{\W{1}{2}(\conDomain, u_I^{-1}T\Mcl)} \leq C D_{1,2}(u_I, u_h^{\Lfk})\leq C (D_{1,2}(u, u_I) + D_{1,2}(u, u_h^{\Lfk}))\leq Ch^{m}.
    \end{align*}
    Applying~\eqref{eq:continuousInterpolationStability} with $k=p=2$ and using the interpolation error and~\eqref{eq:uniformKBound} gives
    \begin{align*}
        \hsmdis{0}{2}{\conDomain}{u_I} & \leq 2d_{L^2}(u,u_I) + \abs{\conDomain}^{\frac12}\operatorname{diam}(u(\conDomain)), &
        \hsmdis{1}{2}{\conDomain}{u_I} & \leq \abs{\conDomain}^{\frac14}K, &
        \hsmdis{2}{2}{\conDomain}{u_I}
        & \leq C\smdis{2}{2}{\conDomain}{u},
    \end{align*}
    and thus $\smdis{2}{2}{\conDomain}{u_I}\leq C$.
    This implies
    \begin{equation*}
        \hsmdis{2}{2}{\conDomain}{u_h^\Lfk} \leq C + C h^{m-1}	+ C h^{3m-2-\frac{d}{3}}.
    \end{equation*}
    Since $m\geq1$ and $d\leq3$, both exponents are nonnegative. Applying~\crefdefpart{lem:surfaceParameterEquivalence}{enum:equivalenceMaps} with $k=1,2$ transfers the first- and second-order bounds to $\disDomain$, which together with the zeroth-order bound proves~\eqref{eq:discreteSecondOrderBound}.
\end{proof}

\subsubsection{Estimate of the \texorpdfstring{$L^2$}{L2}-error}
% .........................................

We now estimate the $L^2$ distance between the discrete and continuous solution. For quadratic problems and standard finite elements, the Aubin--Nitsche lemma combines interpolation estimates, Galerkin orthogonality and $H^2$-regularity of the adjoint problem to show that the $L^2$-discretization error is of order $\Ocl(h^{\min \set{\lOrder+1,\aOrder+1}})$. For flat domains, \citet{Hardering2018L2DiscretizationExtended} shows that this approach carries over to geodesic finite elements if the energy is predominantly quadratic in the following sense.

\begin{definition}[Predominantly quadratic]
    \label{def:predominantlyQuadratic}
    Let $\conEnergy$ be an energy functional as in~\cref{def:energyFunctionals}. We say that $\conEnergy$ is predominantly quadratic along the comparison homotopies if its third variation exists there and, for any $v\in\W{1}{4}_{K,\phi}$ on these homotopies and admissible fields $\aV,\aW$ along $v$ with $\aV\in\W{1}{4}$ and $\aW$ continuous, one has
    \begin{equation*}
        \abs{\delta^3 \conEnergy(v)(\aV, \aW,\aW)} \leq C_{\mathrm{pq}}\norm{\aV}_{\W{1}{4}(\conDomain, v^{-1}T\Mcl)} \norm{\aW}_{H^{1}(\conDomain, v^{-1}T\Mcl)}^2,
    \end{equation*}
    where $C_{\mathrm{pq}}$ is uniform over these maps and fields.
\end{definition}

We use the adjoint problem for manifold-valued maps introduced by \citet{Hardering2015Thesis}. Let $u$ be a solution to~\eqref{eq:continuousMinimizationProblem} and $u_h$ be a solution to~\eqref{eq:discreteMinimizationProblem}. The adjoint problem fixes the Hessian of $\conEnergy$ at the solution $u$ and uses the error $\log_u u_h^\Lfk$ as right-hand side: Find $\aV \in H^{1}_{0}(\conDomain, u^{-1}T\Mcl)$ such that
\begin{equation}
    \label{eq:deformationProblem}
    \delta^2 \conEnergy(u)(\aV,\aW) = - ( \aW, \log_u u_h^\Lfk)_{L^2(\conDomain, u^{-1}T\Mcl)},
\end{equation}
for all $\aW \in H^{1}_{0}(\conDomain, u^{-1}T\Mcl)$.

\begin{condition}[$H^2$ regularity of the adjoint problem]\label{cond:H2regAdjointProblem}
	For the fixed continuous solution $u$, there are $h_{\mathrm{reg}}>0$ and $C_{\mathrm{reg}}>0$ such that, for every $0<h\leq h_{\mathrm{reg}}$ and every discrete minimizer $u_h$ satisfying the assumptions of~\cref{lem:localDiscreteMinimizer}, the adjoint problem~\eqref{eq:deformationProblem} has a solution $\aV \in H^{2}(\conDomain, u^{-1}T\Mcl)\cap H^1_0(\conDomain,u^{-1}T\Mcl)$ satisfying
	 \begin{equation}
		\label{eq:regularityH2}
		\norm{\aV}_{H^{2} (\conDomain, u^ {-1}T\Mcl)} \leq C_{\mathrm{reg}} \norm{\log_u u_h^\Lfk}_{L^2 (\conDomain, u^ {-1}T\Mcl)}.
	\end{equation}
    The bound $C_{\mathrm{reg}}$ is assumed for the adjoint problem on $\conDomain$ along $u$ with Hessian $\delta^2\conEnergy(u)$. It is uniform in $h$ and the choice of $u_h$.
\end{condition}

The conforming analysis uses Galerkin orthogonality, which does not hold here. The following lemma provides a perturbed version.

\begin{lemma}[Perturbed Galerkin orthogonality]
    \label{lem:perturbedGalerkinOrthogonality}
    Let $u$ be stationary for $\conEnergy$ with fixed boundary values and let $u_h$ be a local minimizer of $\disEnergy$ in $\disSpaceBdd$, in the topology of nodal values. Let $\gamma$ be a geodesic homotopy connecting $u$ and $u_h^\Lfk$. Furthermore let $\aVh \in \IVBdd (\disDomain, u_h^{-1}T\Mcl)$ and $\Pi_\gamma \aV\colon [0,1] \to H^{1}_{0} (\conDomain, \gamma(t)^{-1} T\Mcl)$ be a parallel transport along $\gamma$ such that $\Pi_\gamma \aV(1) = \aVh^\Lfk$. Then
    \begin{equation}
        \label{eq:perturbedGalerkinOrthogonality}
        \intvv 0 1 {\delta^2 \conEnergy (\gamma(t)) (\Pi_\gamma \aV(t), \dot \gamma(t)) } t + \delta \disEnergy (u_h) (\aVh) - \delta \conEnergy (u_h^\Lfk) (\aVh^\Lfk) = 0.
    \end{equation}
\end{lemma}
\begin{proof}
    By stationarity of $u$ and local minimality of $u_h$ under discrete nodal variations we have
    \begin{align*}
        0 &= \delta \disEnergy(u_h)(\aVh) - \delta \conEnergy(u)(\Pi_\gamma \aV(0)) \\
        &= \delta \conEnergy(u_h^\Lfk)(\Pi_\gamma \aV(1)) - \delta \conEnergy(u)(\Pi_\gamma \aV(0)) +\delta \disEnergy(u_h)(\aVh) - \delta \conEnergy(u_h^\Lfk)(\Pi_\gamma \aV(1))\\
        &= \intvv 0 1 {\dt \delta \conEnergy (\gamma(t)) (\Pi_\gamma \aV(t))} t + \delta \disEnergy (u_h) (\aVh) - \delta \conEnergy (u_h^\Lfk) (\aVh^\Lfk) \\
        &= \intvv 0 1 {\delta^2 \conEnergy (\gamma(t)) (\Pi_\gamma \aV(t), \dot \gamma(t)) + \delta\conEnergy (\gamma(t)) (\nabla_t (\Pi_\gamma \aV)(t))} t + \delta \disEnergy (u_h) (\aVh) - \delta \conEnergy (u_h^\Lfk) (\aVh^\Lfk).
    \end{align*}
    Since $\Pi_\gamma \aV$ is a parallel transport we have $\nab_t (\Pi_\gamma \aV)(t) = 0$ which yields the assertion.
\end{proof}

We now prove the $L^2$-estimate, the second main theorem of this paper. It extends the flat-domain estimate of \citet{Hardering2018L2Discretization} to curved domains using the same duality argument. As in \citet[Lemma 5.5]{HansboLarsonLarsson2020Analysis}, the geometric consistency error in the first variation gains one order when tested with $H^2$-regular functions, as shown in~\eqref{eq:firstVariationEstimateH2}. \citet{HarderingPraetorius2023Tangential} used the same technique for tangential tensor fields, and \citet{Hardering2026OddBehaviour} used it to improve geometric consistency estimates. For the harmonic energy, we verify the assumptions of the theorem in~\cref{sec:numericalExamples}, except for the adjoint regularity, which we assume.

\begin{theorem}[$L^2$ error estimate]
    \label{thm:errorEstimateL2}
    Let the assumptions of~\cref{lem:localDiscreteMinimizer} hold, let $\conEnergy$ and $\disEnergy$ satisfy the bounds~\eqref{eq:firstVariationEstimateH2} and~\eqref{eq:secondVariationEstimate} in~\cref{con:geometricVariationEstimates}, and let $\conEnergy$ be predominantly quadratic along the comparison homotopies at the bound $C_\gamma K$, and assume \cref{cond:H2regAdjointProblem}.
    Let $u_h$ be a minimizer of $\disEnergy$ in $\disBallSpace$.

    % The constants $C$ and $C(u)$ both depend on $u$, $K$, $\lambda$,
    % $\Lambda$, $C_{\mathrm{geo},1}$, $L_0$, $\conDomain$, $\Mcl$, $d$, $\lOrder$, $\aOrder$,
    % $\rho_0$, $C_A$, $c_A$, $\metricDomain$, $C_{\mathrm{geo},2}$, $C_{\mathrm{geo},3}$,
    % $C_{\mathrm{pq}}$, $C_{\mathrm{reg}}$ and $\max_i
    % \norm{\Phi_i}_{C^{\max\{\lOrder,\aOrder\}+1}(\Omega_i)}$.
    Then there exists a constant $C$, independent of $h$, such that, for $h$ small enough,
    \begin{equation*}
        d_{L^2}(u,u_h^\Lfk) \leq C h^{\min\{\aOrder+1,\lOrder+1\}}{\lrkl{\smdis{\lOrder+1}{2}{\conDomain}{u} + 1}^2}.
    \end{equation*}
    For a fixed $C^1$ isometric embedding $\jmath\colon\Mcl\hookrightarrow\R^Q$, we have
    \begin{equation*}
        \norm{\jmath\circ u-\jmath\circ u_h^\Lfk}_{L^2(\conDomain,\R^Q)}
        \leq C(u) h^{\min\{\aOrder+1,\lOrder+1\}},
    \end{equation*}
    where $C(u)$ may depend on the solution $u$ and is independent of $h$.
\end{theorem}
\begin{proof}
    Inserting $\aW = \log_u u_h^\Lfk$ as test function into~\eqref{eq:deformationProblem}, which is admissible since $\aW \in H^{1}_{0}(\conDomain, u^{-1}T\Mcl)$,
    we get
    \begin{equation*}
        d_{L^2}^2 (u,u_h^\Lfk) = \lrkl{\log_u u_h^\Lfk, \log_u u_h^\Lfk}_{L^2(\conDomain, u^{-1}T\Mcl)} = -  \delta^2 \conEnergy(u)(\aV, \log_u u_h^\Lfk).
    \end{equation*}
    Let $\gamma$ be a geodesic homotopy connecting $u$ and $u_h^\Lfk$, and let $\gamma_h$ be a geodesic homotopy connecting $u^{-\Lfk}$ and $u_h$ such that $\gamma = \gamma_h^\Lfk$. Moreover, let $\Pi_{\gamma}\aV$ be the parallel transport of $\aV$ along $\gamma$. Let $\aVI \colonequals \disInterp{\lOrder}{h}(\Pi_\gamma \aV(1))$ be the interpolation of $\Pi_\gamma\aV(1)$ by~\eqref{eq:geodesicInterpolationVectorFieldDiscrete}, taken elementwise, and $\Pi_{\gamma}\aVI^\Lfk$ the parallel transport of $\aVI^\Lfk$ along $\gamma$. Since $\disInterp{\lOrder}{h}(u_h^\Lfk) = u_h$ by~\eqref{eq:geodesicInterpolationDiscrete}, $\aVI$ is a vector field along $u_h$. As $\aV$ vanishes on $\partial \conDomain$, so does $\Pi_\gamma \aV(1)$. The interpolation on a boundary face only depends on the nodal values on this face, so $\aVI \in \IVBdd(\disDomain, u_h^{-1}T\Mcl)$. Using~\eqref{eq:perturbedGalerkinOrthogonality} with $\aVh = \aVI$, which applies as $u_h$ is a local minimizer in $\disSpaceBdd$ by~\cref{lem:localDiscreteMinimizer}, we compute
    \begin{align}
        d_{L^2}^2(u, u_h^\Lfk)
        &= \intvv 0 1 {\intvv 0 t {\delta^3 \conEnergy(\gamma(s)) \lrkl{\frac s t \Pi_\gamma \aVI^\Lfk(s) + \lrkl{1 - \frac s t}\Pi_\gamma \aV(s), \dot \gamma (s), \dot \gamma (s)}} s} t \notag \\
        &\phantom{=}+ \intvv 0 1 {\intvv 0 t {\frac 1 t \delta^2 \conEnergy(\gamma(s)) \lrkl{\Pi_\gamma\aVI^\Lfk(s) -\Pi_\gamma \aV(s), \dot \gamma(s)}} s} t \notag \\
        &\phantom{=}+ \delta \disEnergy (u_h) (\aVI) - \delta \conEnergy (u_h^\Lfk) (\aVI^\Lfk). \label{eq:l2ErrorDecomposition}
    \end{align}
	By \cref{lem:vectorFieldInterpolationEstimates},~\cref{lem:uniformity} and the Sobolev embedding $H^{2} \hookrightarrow \W{1}{4} \hookrightarrow L^\infty$, we have
	\begin{align*}
		\norm{\Pi_\gamma \aVI^\Lfk(s)}_{\W{1}{4}(\conDomain,\gamma(s)^{-1}T\Mcl)} + \norm{\Pi_\gamma \aV(s)}_{\W{1}{4}(\conDomain,\gamma(s)^{-1}T\Mcl)} & \leq C \norm{\aV}_{H^{2}(\conDomain, u^{-1}T\Mcl)},\\
	\intertext{and}
		\norm{\Pi_\gamma \aV_I^\Lfk(s) - \Pi_\gamma \aV(s)}_{H^{1}(\conDomain, {\gamma(s)^{-1}T\Mcl)}}& \leq Ch \norm{\aV}_{H^{2}(\conDomain, {u}^{-1}T\Mcl)}.
	\end{align*}
	Applying \cref{lem:uniformity}, the Poincar\'e inequality and \cref{thm:errorEstimateH1}, we obtain $\norm{\dot \gamma (s)}_{H^{1}(\conDomain,  \gamma(s)^{-1}T\Mcl)}\leq Ch^{\min\{\lOrder, \aOrder\}} \lrkl{\smdis{\lOrder +1}{2}{\conDomain}{u} + 1}$.
	As $\conEnergy$ is elliptic and predominantly quadratic, and $\min\{\lOrder,\aOrder\}\geq 1$ the first two terms of \eqref{eq:l2ErrorDecomposition} can be estimated yielding
	\begin{equation*}
		d_{L^2}^2(u, u_h^\Lfk)\leq Ch^{\min\{\lOrder,\aOrder\}+1}\lrkl{\smdis{\lOrder +1}{2}{\conDomain}{u} + 1}^2\norm{\aV}_{H^{2}(\conDomain, {u}^{-1}T\Mcl)} + \delta \disEnergy (u_h) (\aVI) - \delta \conEnergy (u_h^\Lfk) (\aVI^\Lfk).
	\end{equation*}
    To estimate the last term in~\eqref{eq:l2ErrorDecomposition}, we add and subtract terms to write
    \begin{align*}
        \MoveEqLeft[10]\delta \disEnergy (u_h) (\aVI) - \delta \conEnergy (u_h^\Lfk) (\aVI^\Lfk)\\
        &= \delta \disEnergy (u^{-\Lfk})(\aV^{-\Lfk}) - \delta \conEnergy(u)(\aV) \\
        &\phantom{=}+ \delta \disEnergy(u_h)(\aVI - \Pi_\gamma \aV(1)^{-\Lfk}) - \delta \conEnergy (u_h^\Lfk)(\aVI^\Lfk - \Pi_\gamma \aV(1)) \\
        &\phantom{=}+ \intvv 0 1 {\delta^2 \disEnergy(\gamma_h (t))(\Pi_{\gamma} \aV^{-\Lfk}(t), \dot \gamma_h(t))- \delta^2 \conEnergy(\gamma(t))(\Pi_\gamma \aV(t),\dot{\gamma}(t))} t.
    \end{align*}
    For the first term we use~\eqref{eq:firstVariationEstimateH2} from~\cref{con:geometricVariationEstimates} and get
    \begin{equation*}
        \abs{\delta \disEnergy (u^{-\Lfk})(\aV^{-\Lfk}) - \delta \conEnergy(u)(\aV) } \leq Ch^{\aOrder+1} \norm{\aV}_{H^{2}(\conDomain, u^{-1}T\Mcl)} \smdis{2}{2}{\conDomain}{u}.
    \end{equation*}
    Moreover, we use~\eqref{eq:firstVariationEstimateH1} from~\cref{con:geometricVariationEstimates}, which applies as $u_h^\Lfk = \phi$ on $\partial \conDomain$, and~\eqref{eq:vectorFieldInterpolationErrorH1} summed over all elements to estimate
    \begin{align*}
        \MoveEqLeft[18] \abs{\delta \disEnergy(u_h)(\aVI -  \Pi_\gamma \aV(1)^{-\Lfk}) - \delta \conEnergy (u_h^\Lfk)(\aVI^\Lfk - \Pi_\gamma\aV(1))} \\
        &\leq C h^{\aOrder} \hsmdis{1}{2}{\conDomain}{u_h^\Lfk} \norm{\aVI^\Lfk - \Pi_\gamma \aV(1)}_{H^{1}(\conDomain, (u_h^\Lfk)^{-1}T\Mcl)} \\
     %   &\leq C h^{\aOrder +1} \hsmdis{1}{2}{\conDomain}{u_h^\Lfk} \Smdis{2}{2}{\conDomain}{\Pi_\gamma \aV(1)} \\
        &\leq C h^{\aOrder +1} \norm{\aV}_{H^{2}(\conDomain, u^{-1}T\Mcl)},
    \end{align*}
    %
    % The bound on $\hsmdis{1}{2}{\conDomain}{u_h^\Lfk}$ depends on $K$.
    for the second term, using the uniform bound $\hsmdis{1}{2}{\conDomain}{u_h^\Lfk} \leq C$ and the preceding estimate for the transported field.
    By~\cref{rem:homotopyBounds}, $\gamma(t) \in \W{1}{4}_{C_\gamma K,\phi}$, so~\eqref{eq:secondVariationEstimate},~\cref{lem:uniformity}, the Poincar\'e inequality and~\cref{thm:errorEstimateH1} give
    \begin{align*}
        \MoveEqLeft[16]\left|\intvv 0 1 {\delta^2 \disEnergy(\gamma_h (t))(\Pi_{\gamma} \aV^{-\Lfk}(t), \dot \gamma_h(t))- \delta^2 \conEnergy(\gamma(t))(\Pi_\gamma \aV(t),\dot{\gamma}(t) )} t\right| \\
        &\leq Ch^{\aOrder}\norm{\aV}_{H^{1}(\conDomain, u^{-1}T\Mcl)} \norm{\dot \gamma(0)}_{H^{1}(\conDomain, u^{-1}T\Mcl)}\\
        &\leq Ch^{\min\{\lOrder+\aOrder, 2\aOrder\}}\norm{\aV}_{H^{2}(\conDomain, u^{-1}T\Mcl)}\lrkl{\smdis{\lOrder+1}{2}{\conDomain}{u} + 1}.
    \end{align*}
    Thus, we have shown
    \begin{align*}
        \abs{\delta \disEnergy (u_h)(\aVI) - \delta \conEnergy(u_h^\Lfk)(\aVI^\Lfk)}
        &\leq  Ch^{\aOrder +1}{\lrkl{\smdis{\lOrder+1}{2}{\conDomain}{u} + 1}}\norm{\aV}_{H^{2}(\conDomain, u^{-1}T\Mcl)},
    \end{align*}
    where we used $\smdis{2}{2}{\conDomain}{u} \leq \smdis{\lOrder+1}{2}{\conDomain}{u}$.
    Adding the estimates for the three terms in~\eqref{eq:l2ErrorDecomposition}, using \cref{cond:H2regAdjointProblem} gives the intrinsic estimate after dividing by $d_{L^2}(u,u_h^\Lfk)$ when this distance is positive.
    Since $\jmath$ preserves curve lengths, $\norm{\jmath\circ u-\jmath\circ u_h^\Lfk}_{L^2(\conDomain,\R^Q)} \leq d_{L^2}(u,u_h^\Lfk)$, and the embedded estimate follows from the intrinsic one.
\end{proof}

\section{Numerical Examples}\label{sec:numericalExamples}
We apply the error estimates to the harmonic energy and examine their predictions in numerical convergence studies. We first formulate the harmonic-map problem, state the existence and regularity assumptions, and verify stability conditions for a selected solution.

\subsection{The harmonic problem}\label{sec:harmonicProblem}
% -------------------------------

The harmonic-map problem is to extend prescribed boundary values on $\partial\conDomain$ to a map from $\conDomain$ into $\Mcl$ by minimizing the Dirichlet energy. On a surface $S$ with induced metric $g_S$ and volume measure $\mu_S$, this energy is
\begin{equation}
    \label{eq:harmonicEnergy}
    J_S(w)\colonequals\frac12\int_S\abs{\diff w}_{g_S,\metricM(w)}^2\,\mathrm{d}\mu_S,
    \qquad w\in H^1(S,\Mcl).
\end{equation}
The norm of $\diff w(x)$ uses the surface metric at $x$ and the target metric at $w(x)$.

Let $\phi\in H^1(\conDomain,\Mcl)\cap C(\conDomain,\Mcl)$ prescribe the Dirichlet data through the embedded trace condition defining $\conSpace$. We select a continuous weak harmonic map with these data. If a relative homotopy class is prescribed, membership of this selected solution in $\mathcal A_{[\phi]}$ is an additional assumption.

\begin{condition}[Selected harmonic solution]
    \label{con:harmonicSolution}
    For the solution degree $\lOrder\geq1$, there exists
    $u\in\conSpace\cap H^{\lOrder+1}(\conDomain,\Mcl)$ such that
    \begin{equation*}
        \delta\conEnergy(u)(\aV)=0
        \qquad\text{for all }\aV\in H^1_0\cap L^\infty(\conDomain,u^{-1}T\Mcl).
    \end{equation*}
    The neighborhood ellipticity hypothesis is stated separately in
    \cref{con:targetManifold}. For the $L^2$-estimate we additionally
    assume the adjoint regularity of~\cref{cond:H2regAdjointProblem}.
\end{condition}

For the discrete problem, we interpolate the boundary data on $\disDomain$ and assume that the discrete harmonic energy attains its minimum on the neighborhood $\disBallSpace$ of $u$. The analysis shows that these restricted minimizers are local minimizers in the full discrete Dirichlet space for small $h$.

\begin{remark}[Existence and boundary regularity]
    \label{rem:harmonicRegularity}
    Existence and the stated regularity of the selected solution are hypotheses of the present analysis. Classical results provide sufficient conditions in particular settings. \citet[Parts I and IV]{Hamilton1975Harmonic} treats compact targets of nonpositive sectional curvature on smooth sources with smooth boundary. \citet{Hildebrandt1977Existence} treat harmonic maps with range in suitable small geodesic balls. These results motivate the choice of a solution branch but are not used here to deduce higher-order boundary regularity on polygonal source domains.

    Corners can limit global Sobolev regularity even for linear elliptic problems with smooth coefficients and data \citep[Chapters 3 and 4]{Grisvard1985Elliptic}. Accordingly, primal regularity and the uniform adjoint estimate are assumed explicitly. We impose no range constraint in the variational problem. Constraining the range to a closed target ball would require a further argument to ensure that the constrained minimizer is stationary for unrestricted target variations.
\end{remark}

The following condition ensures ellipticity of the harmonic energy near the selected solution.

\begin{condition}[Curvature bound for ellipticity]
    \label{con:targetManifold}
    Let $\kappa_+$ be the maximum of zero and the supremum of the sectional curvatures of $\Mcl$. Assume
    \begin{equation*}
        1-(C_\gamma K)^2\kappa_+ C_{\mathrm S}>0,
    \end{equation*}
    where $C_{\mathrm S}$ is the best constant in $\norm{f}_{L^4(\conDomain)}^2\leq C_{\mathrm S}\norm{\nabla f}_{L^2(\conDomain)}^2$ for $f\in H^1_0(\conDomain,\R)$, and $C_\gamma$ is from~\cref{rem:homotopyBounds}. The condition holds automatically for targets of nonpositive sectional curvature.
\end{condition}

\begin{lemma}[Ellipticity of the harmonic energy]
    \label{lem:harmonicElliptic}
    Let $u\in\W{1}{4}_{K,\phi}$ and let $\conBallSpace$ be defined as in the convergence analysis. Under~\cref{con:targetManifold}, the harmonic energy $\conEnergy$ is elliptic in the sense of~\cref{def:ellipticity} along the geodesic homotopies from $u$ to $\conBallSpace$.
\end{lemma}
\begin{proof}
    Let $\gamma$ be such a geodesic homotopy and set $v\colonequals\gamma(t)$ for $t\in[0,1]$. For $\aV,\aW\in H^1_0\cap L^\infty(\conDomain,v^{-1}T\Mcl)$ the second variation of the harmonic energy is
    \begin{equation*}
        \delta^2\conEnergy(v)(\aV,\aW)
        =\intv{\conDomain}{\sk{\nab\aV}{\nab\aW}_{\metricDomain,\metricM(v)}
        -\sk{\Rm(\aV,\diff v)\diff v}{\aW}_{\metricM(v)}}{x},
    \end{equation*}
    where the curvature term is contracted with $\metricDomain^{-1}$. The sectional-curvature bound, H\"older's inequality, Kato's inequality and $\norm{\diff v}_{L^4}\leq C_\gamma K$ from~\cref{rem:homotopyBounds} give
    \begin{align*}
        \delta^2\conEnergy(v)(\aV,\aV)
        &\geq \norm{\nab\aV}_{L^2}^2 - \kappa_+\int_\Gamma \abs{\diff v}^2\abs{\aV}^2\,\mathrm{d}x \geq \bigl(1-(C_\gamma K)^2\kappa_+ C_{\mathrm S}\bigr)\norm{\nab\aV}_{L^2}^2.
    \end{align*}
    Positivity and~\cref{lem:poincareInequality} give the coercivity in~\crefdefpart{def:ellipticity}{enum:coercive} with $\lambda = (1-(C_\gamma K)^2\kappa_+ C_{\mathrm S})/(1+C_{\mathrm P}^2)$. For the boundedness in~\crefdefpart{def:ellipticity}{enum:bounded}, the curvature term is at most $\abs{\Rm}_\infty\abs{\diff v}^2\abs{\aV}\abs{\aW}$. H\"older's inequality, $\norm{\diff v}_{L^4}\leq C_\gamma K$, and $\norm{\aV}_{L^4}^2\leq C_{\mathrm S}\norm{\nab\aV}_{L^2}^2$ by Kato's inequality, together with the same bound for $\aW$, give the bound with $\Lambda=1+(C_\gamma K)^2\abs{\Rm}_\infty C_{\mathrm S}$.
\end{proof}

For the $L^2$-estimate we also need that the harmonic energy is predominantly quadratic.

\begin{lemma}[Harmonic energy is predominantly quadratic]
    \label{lem:harmonicPredominantlyQuadratic}
    Let $\conEnergy$ be the harmonic energy defined in~\eqref{eq:harmonicEnergy}, and let $d \leq 3$. Then $\conEnergy$ is predominantly quadratic along the comparison homotopies in the sense of~\cref{def:predominantlyQuadratic}.
\end{lemma}
\begin{proof}
    Differentiating the Hessian with parallel fields as in~\cref{def:energyFunctionals}, the pointwise computation of \citet[Lemma 4.4]{Hardering2018L2DiscretizationExtended} gives
    \begin{equation*}
        \abs{\delta^3 \conEnergy(v)(\aV, \aW, \aW)} \leq C \intv{\conDomain}{\lrkl{\abs{\diff v}^2 \abs{\aV} \abs{\aW}^2 + \abs{\diff v} \abs{\nab \aV} \abs{\aW}^2 + \abs{\diff v} \abs{\nab \aW} \abs{\aV} \abs{\aW}}}{x},
    \end{equation*}
    %
    % with $C$ depending on the bounds of $\Rm$ and $\nab \Rm$ on $\Mcl$.
    with $C$ uniform in $v$, $\aV$ and $\aW$.
    Hölder's inequality and the bounds $\norm{\diff v}_{L^4(\conDomain)} \leq K$ and $\norm{\aW}_{L^4} \leq C\norm{\aW}_{H^{1}}$ give
    \begin{equation*}
        \abs{\delta^3 \conEnergy(v)(\aV, \aW, \aW)} \leq C(K^2+K)\lrkl{\norm{\aV}_{L^\infty} + \norm{\nab \aV}_{L^4}}\norm{\aW}_{H^{1}}^2.
    \end{equation*}
    This step is valid since $d\leq 3$ and hence with Kato's inequality $\abs[\big]{\diff \abs{\aV}} \leq \abs{\nab \aV}$  we get $\W{1}{4}(\conDomain) \subset L^\infty(\conDomain)$ and $H^{1}(\conDomain) \subset L^4(\conDomain)$.
\end{proof}

Finally, we verify the variation estimates for the harmonic energies on $\conDomain$ and $\disDomain$. The proof works in local coordinates and uses the geometric estimates of the discretization.

\begin{lemma}[Variation estimates for the harmonic energy]
    \label{lem:harmonicGeometricEstimates}
    % The first-variation constants depend only on
    % $\conDomain$, $d$, $\refT$, $\aOrder$, $C_A$, $c_A$, $\metricDomain$ and $\max_i
    % \norm{\Phi_i}_{C^{\max\{2,\aOrder+1\}}(\Omega_i)}$. The second-variation constant also depends
    % on $K$ and $\abs{\Rm}_\infty$.
    The harmonic energies on $\conDomain$ and $\disDomain$ defined by~\eqref{eq:harmonicEnergy} satisfy~\cref{con:geometricVariationEstimates}. The constants are independent of $h$, the map $v$ and the vector fields $\aV$ and $\aW$.
\end{lemma}
\begin{proof}
	In local coordinates with $\lcl v \colonequals v \circ \Phi = v^{-\Lfk}\circ\disChart$ and $\lcl {\aV} \colonequals {\aV} \circ \Phi = \aV^{-\Lfk}\circ\disChart$, where Greek indices refer to coordinates on $\Omega$ and Latin indices to coordinates on $\Mcl$, the difference in the first variations of $\conEnergy$ and $\disEnergy$ is
    \begin{equation}
		\label{eq:variationDifferenceSimplified}
		\delta \conEnergy (v) (\aV) - \delta \disEnergy (v^{-\Lfk}) (\aV^{-\Lfk}) = \intv{\Omega}{\Delta w_{h,\aOrder}^{\alpha\beta} \metricM(\nab_\alpha \lcl \aV, \partial_\beta \lcl v)}{\lcl x},
	\end{equation}
	where
	\begin{equation}
		\label{eq:defectDefinition}
		\Delta w_{h,\aOrder}^{\alpha\beta} \colonequals \metricDomain^{\alpha\beta} \conElem - \metricDisDomain^{\alpha\beta} \disElem.
	\end{equation}
	By~\crefdefpart{lem:geometryEstimates}{enum:metricEstimate} we have $\abs{\Delta w_{h,\aOrder}^{\alpha\beta}} \leq Ch^\aOrder$.
	Thus, the Cauchy--Schwarz inequality,~\cref{lem:flatCurvedEquivalence} and \crefdefpart{lem:surfaceParameterEquivalence}{enum:equivalenceFields} imply~\eqref{eq:firstVariationEstimateH1}.

    Following \citet{Nedelec1976Curved} and \citet{Hardering2026OddBehaviour}, set
    $F(X) \colonequals \sqrt{\det(X^{\TP} X)}\,(X^{\TP}X)^{-1}$
    for full-column-rank matrices $X \in \R^{(d+1)\times d}$. For sufficiently small $h$, the uniform metric bound and~\crefdefpart{lem:geometryEstimates}{enum:chartInterpolation} ensure that the matrices on the segment between $\Diff\Phi$ and $\Diff\disChart$ have uniformly positive smallest singular values.
    We set $X(s)\colonequals \Diff \disChart + s(\Diff \Phi - \Diff \disChart) $ for $s \in [0,1]$. We then have
	\begin{equation*}
		\Delta w_{h,\aOrder}^{\alpha\beta} = F_{\alpha\beta}(\Diff \Phi) - F_{\alpha\beta}(\Diff \disChart)
		= W_{\mu A}^{\alpha\beta} \partial_\mu \lrkl{\Phi - \disChart}_A,
	\end{equation*}
    where $W_{\mu A}^{\alpha\beta} \colonequals \intvv 0 1 {(\Diff F_{\alpha\beta})_{\mu A}(\Diff \disChart + s(\Diff \Phi - \Diff \disChart))} s$, with $A$ running over the coordinates of the ambient space $\R^{d+1}$. Note that $W_{\mu A}^{\alpha\beta}$ is uniformly bounded on each element $T$ for small enough $h$ by bounds on $\Diff \Phi$ and $\Diff \disChart$. Integration by parts in~\eqref{eq:variationDifferenceSimplified} exploits the higher regularity of $v$ and $\aV$ and gives
    \begin{align*}
        \delta \conEnergy (v) (\aV) - \delta \disEnergy (v^{-\Lfk}) (\aV^{-\Lfk})
        &= - \sum_{\lcl T \in \lcl  \Tcl_h} \intv{\lcl T}{\lrkl{\Phi - \disChart}_A \partial_\mu \lrkl{W_{\mu A}^{\alpha\beta} \metricM(\nab_\alpha \lcl \aV, \partial_\beta \lcl v)}}{\lcl x} \\
        &\phantom{={}} + \sum_{\lcl T \in \lcl  \Tcl_h} \intv{\partial \lcl T}{\lrkl{\Phi - \disChart}_A W_{\mu A}^{\alpha\beta} \metricM(\nab_\alpha \lcl \aV, \partial_\beta \lcl v) \nu_\mu}{s},
    \end{align*}
    where $\nu$ is the outer normal of $\lcl T$.
    We have $\partial_\mu \metricM(\nab_\alpha \lcl \aV, \partial_\beta \lcl v) = \metricM(\nab_\mu \nab_\alpha \lcl \aV, \partial_\beta \lcl v) + \metricM(\nab_\alpha \lcl \aV, \nab_\mu \partial_\beta \lcl v)$, so that with $W_{\mu A}^{\alpha\beta} \in \W{1}{\infty}(\lcl T)$ only
    $\abs{\nab^2 \lcl \aV} \abs{\diff \lcl v} + \abs{\nab \lcl \aV} \lrkl{\abs{\nab^2 \lcl v} + \abs{\diff \lcl v}}$
    appears in the elements, and only $\abs{\nab \lcl \aV} \abs{\diff \lcl v}$ on the faces. For the elements,~\crefdefpart{lem:geometryEstimates}{enum:chartInterpolation}, Hölder and Sobolev inequalities, ~\crefdefpart{lem:surfaceParameterEquivalence}{enum:equivalenceFields} and~\cref{lem:flatCurvedEquivalence} yield
    \begin{equation*}
        \sum_{\lcl T} \intv{\lcl T}{\abs{\lrkl{\Phi - \disChart}_A \partial_\mu \lrkl{W_{\mu A}^{\alpha\beta} \metricM(\nab_\alpha \lcl \aV, \partial_\beta \lcl v)}}}{\lcl x} \leq C h^{\aOrder + 1} \norm{\aV}_{H^{2}(\conDomain, v^{-1}T\Mcl)}\, \smdis{2}{2}{\conDomain}{v}.
    \end{equation*}
    On interior faces $e$ the jumps of the normals give a factor $Ch^{\aOrder}$, so that with $\norm{\Phi - \disChart}_{L^\infty} \leq C h^{\aOrder+1}$ we obtain a factor of $Ch^{2\aOrder+1}$. Further, we use a trace inequality to estimate
    \begin{equation*}
        \sum_e \intv{e}{\abs{\nab \lcl \aV} \abs{\diff \lcl v}}{s}
        \leq C h^{-1} \norm{\aV}_{H^{2}(\conDomain, v^{-1}T\Mcl)}\, \smdis{2}{2}{\conDomain}{v}.
    \end{equation*}
    Faces on $\partial \Omega$ carry no jump of the normaly, only the factor $\norm{\Phi - \disChart}_{L^\infty} \leq C h^{\aOrder+1}$.

    For these faces, the trace theorem on the polygonal domain $\Omega$ \citep[Theorem 1.6.6]{BrennerScott2008MathematicalTheory}, applied to $f = \abs{\aF}_{\metricM}^2$ for $\aF \in \set{\nab \lcl \aV, \diff \lcl v}$, gives
    \begin{equation*}
        \intv{\partial \Omega}{\abs{\nab \lcl \aV} \abs{\diff \lcl v}}{s} \leq C \norm{\aV}_{H^{2}(\conDomain, v^{-1}T\Mcl)}\, \smdis{2}{2}{\conDomain}{v}.
    \end{equation*}
    Collecting the three contributions and using $h^{2\aOrder} \leq h^{\aOrder+1}$ for $\aOrder \geq 1$, we obtain
    \begin{equation*}
        \abs{\delta \conEnergy(v)(\aV) - \delta \disEnergy (v^{-\Lfk}) (\aV^{-\Lfk})} \leq C h^{\aOrder+1} \norm{\aV}_{H^{2}(\conDomain, v^{-1}T\Mcl)}\, \smdis{2}{2}{\conDomain}{v},
    \end{equation*}
    which is~\eqref{eq:firstVariationEstimateH2}.

    To prove~\eqref{eq:secondVariationEstimate}, compare the two second variations in local coordinates.
    The integrands of $\delta^2 \conEnergy(v)(\aV, \aW)$ and $\delta^2 \disEnergy(v^{-\Lfk})(\aV^{-\Lfk}, \aW^{-\Lfk})$ are $\metricDomain^{\alpha\beta} \conElem\, b_{\alpha\beta}$ and $\metricDisDomain^{\alpha\beta} \disElem\, b_{\alpha\beta}$, respectively, with
    \begin{equation*}
        b_{\alpha\beta} = \metricM(\nab_\alpha \lcl \aV, \nab_\beta \lcl \aW) + r_{\alpha\beta}, \qquad \abs{r_{\alpha\beta}} \leq \abs{\Rm}_\infty \abs{\lcl \aV} \abs{\lcl \aW} \abs{\partial_\alpha \lcl v} \abs{\partial_\beta \lcl v},
    \end{equation*}
    where $r_{\alpha\beta}$ is the curvature term of the second variation. With~\eqref{eq:defectDefinition}, Hölder's inequality, $\hsmdis{1}{4}{\conDomain}{v} \leq K$ for $v \in \W{1}{4}_{K,\phi}$,~\eqref{eq:localEquivalenceVectorField} and~\cref{lem:flatCurvedEquivalence} we get
    \begin{align*}
        \MoveEqLeft[8] \abs{\delta^2 \conEnergy(v)(\aV, \aW) - \delta^2 \disEnergy (v^{-\Lfk}) (\aV^{-\Lfk}, \aW^{-\Lfk})} \\
        &\leq C h^{\aOrder} \lrkl{\norm{\nab \lcl \aV}_{L^2(\Omega)} \norm{\nab \lcl \aW}_{L^2(\Omega)} + \abs{\Rm}_\infty \norm{\lcl \aV}_{L^4(\Omega)} \norm{\lcl \aW}_{L^4(\Omega)} \hsmdis{1}{4}{\Omega}{\lcl v}^{2}} \\
        &\leq C h^{\aOrder} (1 + K^2) \norm{\aV}_{H^{1}(\conDomain, v^{-1}T\Mcl)} \norm{\aW}_{H^{1}(\conDomain, v^{-1}T\Mcl)},
    \end{align*}
    %
    % The second-variation bound also depends on $K$ and $\abs{\Rm}_\infty$.
    where the last step uses, as in the proof of~\cref{lem:harmonicPredominantlyQuadratic}, Kato's inequality $\abs[\big]{\diff \abs{\aV}} \leq \abs{\nab \aV}$ and the Sobolev embedding $H^{1} \hookrightarrow L^4$ for $d \leq 3$. This is~\eqref{eq:secondVariationEstimate}.
\end{proof}

\begin{corollary}[Convergence rates for the harmonic energy]
    \label{cor:harmonicConvergence}
    Let $\lOrder\geq1$ and let $u$ satisfy~\cref{con:harmonicSolution}. Assume~\cref{con:boundaryTrace,con:targetManifold} and choose $h_*$, $K$, $L_0$ and $L$ as in~\cref{thm:errorEstimateH1}, with the additional bounds on $L$ in~\cref{lem:localDiscreteMinimizer}. For sufficiently small $h$, any minimizer $u_h$ of $\disEnergy$ in $\disBallSpace$ is a local minimizer in $\disSpaceBdd$ and satisfies
    \begin{equation*}
        D_{1,2}(u,u_h^\Lfk) \leq C h^{\min\{\lOrder,\aOrder\}}.
    \end{equation*}
    If~\cref{cond:H2regAdjointProblem} also holds, then
    \begin{equation*}
        d_{L^2}(u,u_h^\Lfk) \leq C h^{\min\{\lOrder+1,\aOrder+1\}}.
    \end{equation*}
    The same rates hold for the embedded errors under the respective embedding regularity assumptions of~\cref{thm:errorEstimateH1,thm:errorEstimateL2}. The constants are independent of $h$.
\end{corollary}
\begin{proof}
    By~\cref{lem:harmonicElliptic,lem:harmonicGeometricEstimates}, the first estimate follows from~\cref{thm:errorEstimateH1} and local minimality from~\cref{lem:localDiscreteMinimizer}. With predominant quadraticity from~\cref{lem:harmonicPredominantlyQuadratic} and the adjoint regularity, \cref{thm:errorEstimateL2} gives the second estimate.
\end{proof}

\subsection{Numerical testcases}
% ------------------------------

We consider the harmonic-map problem of \cref{sec:harmonicProblem} with target $\Scl^2\subset\R^3$ on two-dimensional graph surfaces, as a curved-domain counterpart to the experiment of \citet{Sander2012Geodesic}. We vary the solution degree $\lOrder$ and geometry degree $\aOrder$ independently to distinguish approximation and geometric consistency errors.

Our main example is the graph over $\Omega=[-1,1]^2$ given by
\begin{equation*}
    \Phi_1(\lcl x)=\bigl(\lcl x_1,\lcl x_2,\eta_1(\lcl x)\bigr)^{\TP},
    \qquad \eta_1(\lcl x)=\cos\frac{\pi\lcl x_1}{2}\cos\frac{\pi\lcl x_2}{2}.
\end{equation*}
The Dirichlet data map the boundary onto the geodesic square with vertices $(\pm1/2,\pm1/2,1/\sqrt2)^{\TP}$. On the side $\lcl x_1=1$, they are
\begin{equation*}
    \lcl\phi(1,s)=\cos\frac{\pi s}{6}\,m+\sin\frac{\pi s}{6}\,e_2,
    \qquad m=(1/\sqrt3,0,\sqrt{2/3})^{\TP},\qquad -1\leq s\leq1,
\end{equation*}
and the remaining sides follow by rotations about $e_3$. Geodesic interpolation reproduces these constant-speed arcs exactly. We initialize the solver with an extension $\phi\in H^1\cap C$ into the closed cap of radius $\pi/4$ about $e_3$.

Starting from eight triangles subdividing $\Omega$, we uniformly refine the parameter mesh, with $h_l=h_{\mathrm{ini}}2^{-l}$, and interpolate $\Phi_1$ with degree $\aOrder$. In each refinement step each element is split into four triangles by connecting the edge midpoints. Since $\eta_1$ vanishes on $\partial\Omega$, the surface boundary is represented exactly. We compute solutions $u_{h_l}^{\lOrder,\aOrder}$ for $l=1,\ldots,6$, $\lOrder=1,2,3$ and $\aOrder=1,\ldots,5$.

We use a Riemannian trust-region method \citep{AbsilMohonySepulchre2008Optimization} with an inner monotone multigrid solver \citep{Sander2012Geodesic} and nested iteration, keeping the Dirichlet nodes fixed. The outer correction tolerance is $10^{-9}$ in the maximum norm, and the relative inner correction tolerance is $10^{-6}$ in the $H^1$-seminorm. The implementation uses \texttt{DUNE} \citep{BlattEtAl2025Dune210} with the modules \texttt{Dune-CurvedGrid} \citep{PraetoriusStenger2022DuneCurvedGrid}, \texttt{Dune-GFE} \citep{Sander2024DuneGFE} and \texttt{Dune-Solvers}. We use \texttt{ADOL-C} \citep{Walther2009AdolC} for automatic differentiation. Energy and error integrals are evaluated with high-order quadrature. Nearly all solves needed at most $4$ trust-region steps, and the remaining algebraic error was well below the discretization error on every level. The code for reproducing the numerical results is available on Zenodo \citep{NeumannGeometricSurfaceFiniteElementsCode}.

For each $\lOrder$, a reference solution $u_{\mathrm{ref}}$ is computed with degree $\lOrder+1$ on level $8$ of the exactly parameterized surface and compared with the lifted solutions on the common fine mesh of the nested parameter meshes. With the canonical embedding $\iota\colon\Scl^2\hookrightarrow\R^3$ and $e_l\colonequals\iota\circ u_{\mathrm{ref}}-\iota\circ(u_{h_l}^{\lOrder,\aOrder})^\Lfk$, we measure the $L^2$-error, the $H^1$-seminorm error and the experimental orders of convergence
\begin{equation*}
    E_{l,0}\colonequals\norm{e_l}_{L^2(\conDomain,\R^3)},\qquad
    E_{l,1}\colonequals\abs{e_l}_{H^1(\conDomain,\R^3)},\qquad
    \mathrm{EOC}_{l,j}\colonequals\log_2\frac{E_{l-1,j}}{E_{l,j}},\quad j\in\{0,1\}.
\end{equation*}

\begin{figure}[htbp]
    \centering
    {\footnotesize\def\svgwidth{0.97\textwidth}
    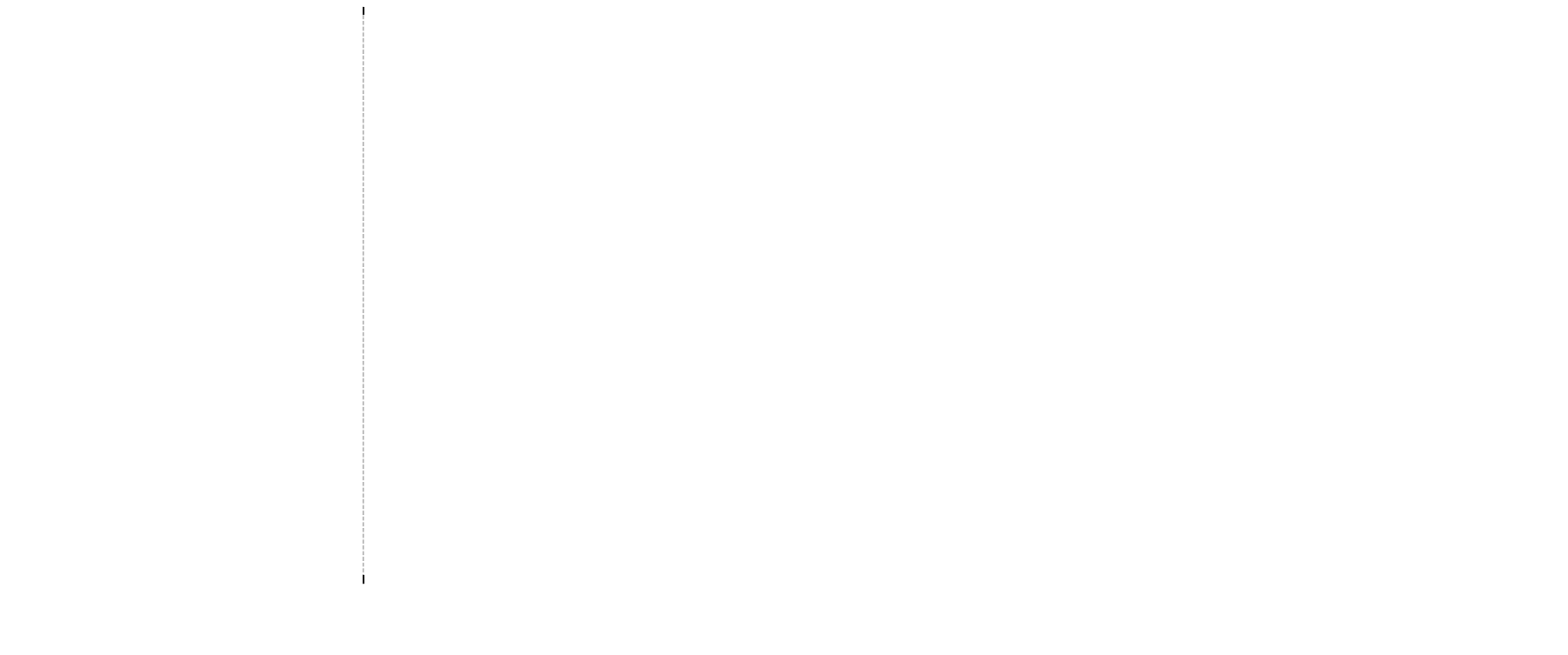}
    \caption{Embedded errors for $\lOrder=3$ and geometry degrees $\aOrder=1,\ldots,4$ for the first graph surface.}
    \label{fig:convergencePlotWithoutBoundaryDefect}
    \par\smallskip{\small\noindent\textbf{Alt text:} Two log--log plots show the embedded $L^2$ error and $H^1$ seminorm error against mesh size. The errors decay faster as the geometry degree increases from one to three. The curves for degrees three and four have the same asymptotic slopes.\par}
\end{figure}

\cref{tab:convergenceWithoutBoundaryDefect} reports the finest-level convergence orders, while~\cref{fig:convergencePlotWithoutBoundaryDefect} shows the errors for $\lOrder=3$. The geometry degree limits both rates for $\aOrder<\lOrder$, and the rates level off at $\aOrder=\lOrder$.

\begin{table}[ht]
    \centering
    \begin{tabular}{|c|p{0.7cm}|p{0.7cm}|p{0.7cm}|p{0.7cm}|p{0.7cm}||c|p{0.7cm}|p{0.7cm}|p{0.7cm}|p{0.7cm}|p{0.7cm}|}
        \hline
        \multicolumn{6}{|l||}{$ L^2\operatorname{-EOC}_6$} & \multicolumn{6}{l|}{$H^1\text{-seminorm}\operatorname{-EOC}_6$}\\
        \hline
        \backslashbox{$\lOrder$}{$\aOrder$}& 1 & 2 & 3 & 4 & 5 & \backslashbox{$\lOrder$}{$\aOrder$} & 1 & 2 & 3 & 4 & 5 \\
        \hline
        1 & 1.99 & 1.99 & 1.99 & 1.99 & 1.99        & 1 & 0.99 & 0.99 & 0.99 & 0.99 & 0.99 \\
        2 & 1.99 & 2.99 & 2.99 & 2.99 & 2.99        & 2 & 1.00 & 1.99 & 1.99 & 1.99 & 1.99 \\
        3 & 2.00 & 3.00 & 4.00 & 4.00 & 4.00        & 3 & 1.00 & 2.00 & 3.00 & 3.00 & 3.00 \\
        \hline
    \end{tabular}
    \caption{Experimental convergence orders on level $l=6$ for the embedded $L^2$-error and $H^1$-seminorm error for the first graph surface, whose boundary is represented exactly.}
    \label{tab:convergenceWithoutBoundaryDefect}
\end{table}

\begin{figure}[htbp]
    \centering
    \def\svgwidth{0.97\textwidth}
    %% Creator: Inkscape 1.2.2 (b0a8486541, 2022-12-01), www.inkscape.org
%% Accompanies image file 'surfacePlotsNew.pdf' (pdf, eps, ps)
\begingroup%
  \makeatletter%
  \providecommand\color[2][]{%
    \errmessage{(Inkscape) Color is used for the text in Inkscape, but the package 'color.sty' is not loaded}%
    \renewcommand\color[2][]{}%
  }%
  \providecommand\transparent[1]{%
    \errmessage{(Inkscape) Transparency is used (non-zero) for the text in Inkscape, but the package 'transparent.sty' is not loaded}%
    \renewcommand\transparent[1]{}%
  }%
  \providecommand\rotatebox[2]{#2}%
  \newcommand*\fsize{\dimexpr\f@size pt\relax}%
  \newcommand*\lineheight[1]{\fontsize{\fsize}{#1\fsize}\selectfont}%
  \ifx\svgwidth\undefined%
    \setlength{\unitlength}{864.75bp}%
    \ifx\svgscale\undefined%
      \relax%
    \else%
      \setlength{\unitlength}{\unitlength * \real{\svgscale}}%
    \fi%
  \else%
    \setlength{\unitlength}{\svgwidth}%
  \fi%
  \global\let\svgwidth\undefined%
  \global\let\svgscale\undefined%
  \makeatother%
  \begin{picture}(1,0.55594102)%
    \lineheight{1}%
    \setlength\tabcolsep{0pt}%
    \put(0,0){\includegraphics[width=\unitlength,page=1]{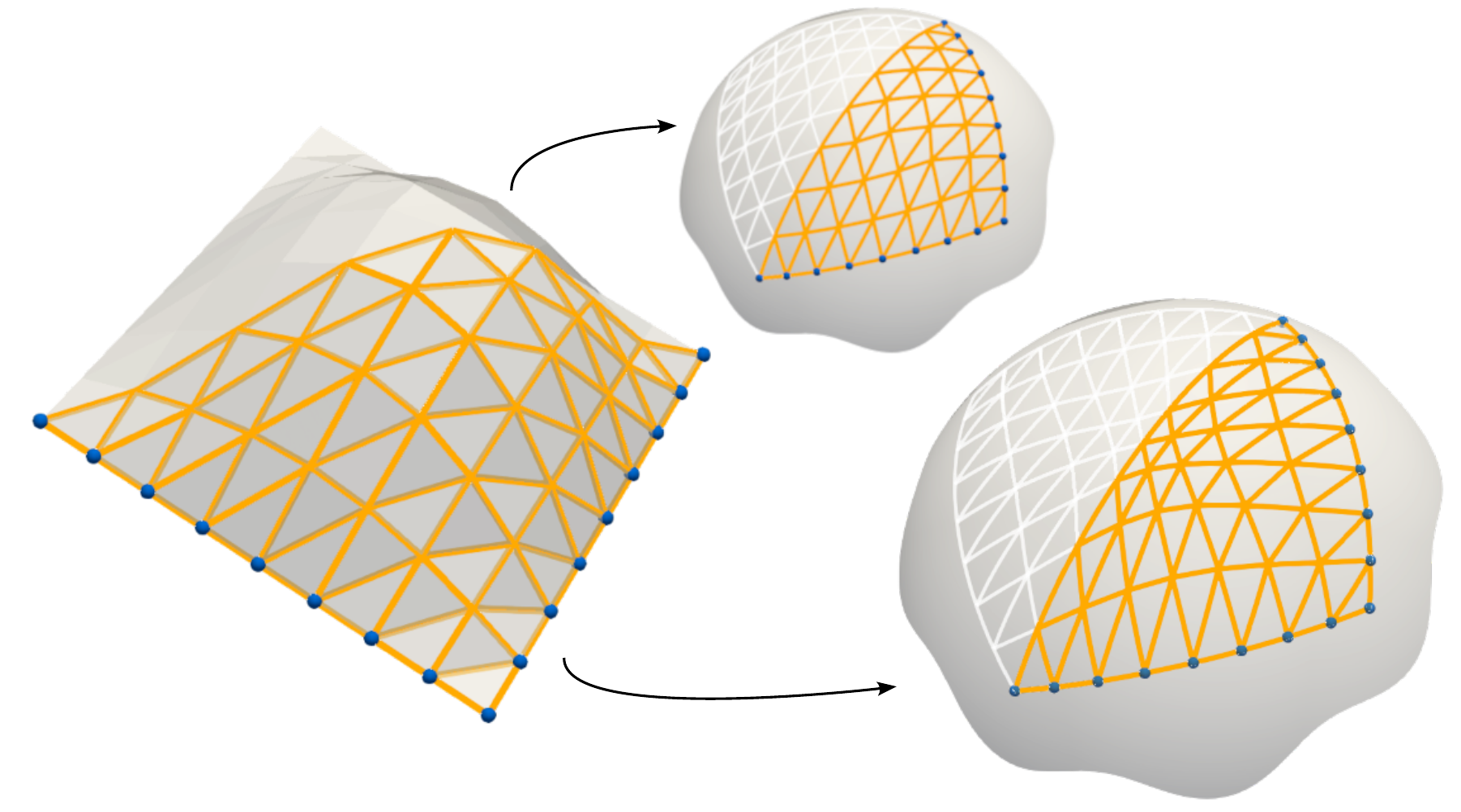}}%
    \put(0.04436287,0.18645776){\color[rgb]{0,0,0}\makebox(0,0)[lt]{\lineheight{1.25}\smash{\begin{tabular}[t]{l}$\conDomain_{h_2,\aOrder}^{(1)}$\end{tabular}}}}%
    \put(0.48722931,0.1003407){\color[rgb]{0,0,0}\makebox(0,0)[lt]{\lineheight{1.25}\smash{\begin{tabular}[t]{l}$u_{h_2}^{1,1}$\end{tabular}}}}%
    \put(0.39360805,0.49132651){\color[rgb]{0,0,0}\makebox(0,0)[lt]{\lineheight{1.25}\smash{\begin{tabular}[t]{l}$u_{h_2;0}^{1,1}$\end{tabular}}}}%
  \end{picture}%
\endgroup%

    \caption{(Colors online) Left: the first graph surface and its mesh after two refinements. Right: the initial map (top) and computed solution (bottom) for $\lOrder=\aOrder=1$. Orange edges visualize the mapped mesh. Blue boundary nodes remain fixed. The white sphere grid is only a visual aid: the target manifold is represented exactly.}
    \label{fig:exampleSurfaces}
    \par\smallskip{\small\noindent\textbf{Alt text:} Arrows connect a triangulated graph surface on the left to two views of the target sphere on the right. From the initial map above to the computed solution below, the interior edges shift while the boundary nodes remain fixed.\par}
\end{figure}

\cref{fig:exampleSurfaces} illustrates the initial map and the computed solution. The interior relaxes while the prescribed geodesic boundary remains fixed. By construction, all values lie on the exact sphere, also between nodes.

As a check with an approximated surface boundary, we also use the graph of height function $\eta_2=\eta_1+\tfrac14\cos(\pi\lcl x_1)\cos(\pi\lcl x_2)$. On each side of $\Omega$ its height is $-\tfrac14\cos(\pi s)$, $s\in[-1,1]$, which is not polynomial, so $\partial\disDomain$ only approximates $\partial\conDomain$. With the same boundary data and numerical parameters, the finest-level orders differ from those in~\cref{tab:convergenceWithoutBoundaryDefect} by at most $0.01$. The observed rates are thus not affected by the approximation of the surface boundary.

On both graphs, geodesic interpolation reproduces the prescribed boundary arcs, so~\cref{con:boundaryTrace} holds. The observed convergence orders for the embedded $L^2$ and $H^1$-seminorm errors are consistent with the rates in~\cref{cor:harmonicConvergence}.

\FloatBarrier
% Acknowledgement, funding and AI statement, shared by main.tex and main_ima.tex.
% \backmattersection{<title>} is defined in the respective main file.
\backmattersection{Acknowledgements}
We thank the Center for Information Services and High Performance Computing (ZIH) at TU Dresden for providing computing resources.

During successive manuscript revisions, the authors used Anthropic Claude Code (Claude 5-series Opus models) and OpenAI Codex (GPT models from GPT-5.6 through GPT-6.2). The tools reviewed drafts and suggested changes to wording, equation formatting and \LaTeX{} commands. They also helped consolidate lemmas that the authors had already written in order to shorten some proofs. The authors developed the mathematical ideas, results and original proofs. They directed each round of revision, reviewed the suggestions, incorporated selected changes by hand and rewrote proofs where needed. The authors take responsibility for the final manuscript.

\backmattersection{Funding}
This work was supported by the Deutsche Forschungsgemeinschaft (DFG, German Research Foundation) through the research unit FOR~3013, ``Vector- and Tensor-Valued Surface PDEs'' (project number 417223351), within the project TP06, ``Symmetry, length, and tangential constraints''.

\bibliographystyle{agsm}
\bibliography{bibliography-used}

\end{document}